\documentclass[11pt]{article}
\usepackage[margin=1in]{geometry}
\usepackage[T1]{fontenc}
\usepackage{lmodern}
\usepackage{amsmath,amssymb,amsthm,mathtools,bm}
\IfFileExists{bbm.sty}{%
	\usepackage{bbm}\newcommand{\ind}{\mathbbm 1}}{%
	\newcommand{\ind}{\boldsymbol 1}}
\usepackage[numbers,square,sort&compress]{natbib}
\usepackage[hidelinks]{hyperref}
\usepackage{enumitem,microtype}
\usepackage{booktabs,multirow,array}
\usepackage{placeins}
\usepackage{graphicx}
\usepackage{algorithm,algpseudocode}
\hypersetup{pdftitle={Limit laws and second-order asymptotics for the extent and mass of high excursion clusters of smooth Gaussian random fields},pdfauthor={Dan Cheng}}
\numberwithin{equation}{section}
\setlist{itemsep=2pt,topsep=4pt,leftmargin=2em}
\newtheorem{theorem}{Theorem}[section]
\newtheorem{proposition}[theorem]{Proposition}
\newtheorem{lemma}[theorem]{Lemma}
\newtheorem{corollary}[theorem]{Corollary}
\theoremstyle{definition}
\newtheorem{definition}[theorem]{Definition}
\newtheorem{assumption}[theorem]{Assumption}
\theoremstyle{remark}
\newtheorem{remark}[theorem]{Remark}
\newtheorem{example}[theorem]{Example}
\newcommand{\R}{\mathbb R}
\newcommand{\E}{\mathbb E}

\renewcommand{\P}{\mathbb P}

\newcommand{\Cov}{\operatorname{Cov}}
\newcommand{\Var}{\operatorname{Var}}
\newcommand{\tr}{\operatorname{tr}}

\newcommand{\N}{\mathcal{N}}
\newcommand{\norm}[1]{\lVert#1\rVert}
\DeclareMathOperator{\vech}{vech}
\newcommand{\one}{\ind}
\newcommand{\La}{\Lambda}
\newcommand{\la}{\lambda}
\newcommand{\De}{\Delta}
\newcommand{\Det}{\widetilde{\Delta}}
\newcommand{\GOE}{\mathrm{GOE}}
\newcommand{\GOI}{\mathrm{GOI}}
\newcommand{\Leb}{\operatorname{Leb}}
\newcommand{\St}{\widetilde{S}}
\newcommand{\Mt}{\widetilde{M}}
\newcommand{\Pu}{\P_u^{t_0}}
\newcommand{\Eu}{\E_u^{t_0}}
\newcommand{\dto}{\xrightarrow{\;d\;}}
\title{Distributions for the extent and mass of high excursion clusters of smooth Gaussian random fields}
\author{Dan Cheng\thanks{School of Mathematical and Statistical Sciences,
		Arizona State University, Tempe, Arizona, USA.}
	\thanks{Corresponding author. Email: \texttt{chengdan@asu.edu}.}
	\and Zhibing He\thanks{School of Statistics and Data Science, Southeast University.}
	\and Haoran Shi\footnotemark[3]}
\date{}
\begin{document}
	\maketitle
	
	\begin{abstract}
		For a smooth Gaussian random field $X$ on $\mathbb{R}^N$, every bounded cluster (connected component) of the excursion set $\{t:X(t)\ge u\}$ contains a local maximum, and at a high level $u$ typically exactly one. We therefore study a cluster through its peak: for a local maximum $t_0$ above $u$, we consider the extent (Lebesgue measure) and the mass (the integral of $X-u$) of the cluster containing it, under the peak-conditional (Palm) distribution, which we show, under additional regularity, to be the law given a local maximum at $t_0$. Replacing the cluster by the osculating ellipsoid at the peak, the Kac--Rice formula gives the exact peak-conditional law of the approximate extent and mass for general, possibly nonstationary, fields. We prove that, outside an event of probability $O(e^{-cu^2})$, the cluster is convex and contains no other local maximum, and that the true and approximate extent and mass agree to relative order $u^{-2}$; hence these Kac--Rice laws are the asymptotic distributions of the true extent and mass, with error $O(u^{-2+\delta})$ for every $\delta>0$. After rescaling they converge to Weibull limit laws. For stationary fields we obtain second-order expansions with remainder $O(u^{-3+\delta})$, whose coefficients depend only on the gradient covariance and the fourth spectral moments. They give the leading errors of the Weibull limit laws, which are of order $u^{-2}$, and a rigorous justification, with an explicit rate, of the widely used approximation of Friston et al.\ for the cluster extent, which had been derived only heuristically. A Slepian refinement, based on the conditional mean of the field given the height and Hessian at the peak, is accurate to order $u^{-3+\delta}$ for every field with $C^5$ sample paths. Simulations in one to three dimensions illustrate the theory.
	\end{abstract}
	
	
	
	\section{Introduction}\label{sec:intro}
	
	Let $X=\{X(t),\,t\in T\}$ be a smooth Gaussian random field on an open set $T\subset\R^N$ and let $u$ be a high level. The excursion set $\{t\in T:X(t)\ge u\}$ splits into connected components, or \emph{clusters}, and two functionals of a cluster $C$ are of particular interest: its \emph{extent} $\Leb(C)$ and its \emph{mass} $\int_C(X-u)$. Their distributions are basic objects in the geometry of random fields \citep{Adler1981,Adler2007,Azais2009}, and they are the null distributions behind cluster-based inference for random fields, notably cluster extent and cluster mass inference in brain imaging \citep{Friston1994,Worsley1996,Zhang2009,Goeman2023}. Similar questions arise for the duration and spatial extent of climate extremes and for hot spots of cosmological fields \citep{Bardeen1986}.
	
	The classical theory concerns the limit $u\to\infty$. For a stationary process on the line, Rice~\citep{Rice1958} found that the length of an excursion above $u$, multiplied by $u$, is asymptotically Rayleigh distributed; the Slepian model approach of Kac and Slepian~\citep{Kac1959}, Belyaev~\citep{Belyaev1967} and Belyaev and Nosko~\citep{Belyaev1969} makes this rigorous and describes the process near a high upcrossing. For stationary fields in $\R^N$, Nosko~\citep{Nosko1969,Nosko1970} and Adler~\citep[Chapter 6]{Adler1981} showed that the components of a high excursion set are asymptotically ellipsoids and derived the limit law of their volume; Lindgren~\citep{Lindgren1970,Lindgren1972} described Gaussian fields near a local maximum. Nosko~\citep{Nosko1987} constructed the Palm distribution of local maxima above a level for homogeneous fields and obtained the joint limit law of the height of a high excursion, the volume of its base and the volume between the excursion surface and the level, that is, of the extent and the mass; Nosko~\citep{Nosko1990} studied high-level excursions through their convexity. Friston et~al.~\citep{Friston1994} combined these results with Euler characteristic heuristics to obtain the approximation $\P(\text{extent}\ge s)\approx\exp(-\beta_{\rm F} s^{2/N})$ used in practice, Aronowich and Adler~\citep{Aronowich1986,Aronowich1988} and Cao~\citep{Cao1999} treated $\chi^2$, $t$ and $F$ fields, and Adler et~al.~\citep{Adler2014} studied, from the point of view of large deviations, when two points of a high excursion set lie in the same component. These results are first-order statements for stationary fields, and they give no rate of convergence. In particular, the finite-threshold approximation of Friston et~al.\ has been justified only heuristically.
	
	Clusters and local maxima are closely linked. A cluster whose closure is a compact subset of $T$ contains at least one local maximum of $X$, namely its highest point, and at a high level it typically contains exactly one: the cluster of a local maximum above $u$ contains no other local maximum, except on an event of probability $O(e^{-cu^2})$ (Theorem~\ref{thm:local}). Clusters can therefore be indexed by their peaks, and a cluster can be selected through its peak, as in the Palm formulation of Nosko~\citep{Nosko1987}.
	
	This motivates the peak-based theory of the extent and mass of high excursion clusters developed in this paper. Following Cheng and Schwartzman~\citep{Cheng2015}, who defined the height distribution of a local maximum through the Palm distribution of the point process of local maxima, we condition on a local maximum $t_0$ with $X(t_0)>u$ and study the cluster $C_u(t_0)$ containing it, without any stationarity assumption. Relative to the stationary first-order theory, our contributions are the local and nonstationary setting, uniform approximation bounds, explicit second-order coefficients and a Slepian refinement. Our main results are as follows.
	
	\begin{enumerate}[leftmargin=2em,itemsep=3pt]
		\item \emph{Peak conditioning and an exact representation.} We show that conditioning on $t_0$ being a local maximum above $u$ is well defined for the extent and mass of $C_u(t_0)$, in the sense of Cheng and Schwartzman~\citep{Cheng2015}, for fields with $C^3$ sample paths on bounded domains with $C^2$ boundary (Proposition~\ref{prop:palmcluster}). Approximating $C_u(t_0)$ by the osculating ellipsoid at the peak, the Kac--Rice formula gives the exact peak-conditional law of the approximate extent and mass (Theorem~\ref{thm:KR}); it rests on the representation $\nabla^2X(t_0)=-X(t_0)\La+\De$ given $\nabla X(t_0)=0$,
		with $\La=\Cov(\nabla X(t_0))$ and $\De$ a centred Gaussian matrix independent of the
		height, valid for any field with unit variance (Lemma~\ref{lem:hessian}).
		\item \emph{Localization.} With peak-conditional probability $1-O(e^{-cu^2})$, the field is strictly concave on a fixed ball around the peak and below $u$ on a surrounding annulus; consequently $C_u(t_0)$ is convex, lies in that ball and contains no other local maximum (Theorem~\ref{thm:local}). In particular, merging of peaks is exponentially rare in $u^2$, so that at high levels a cluster can be identified with its peak. This complements the convexity approach of Nosko~\citep{Nosko1990} for homogeneous fields (see the discussion before Theorem~\ref{thm:local}).
		\item \emph{Asymptotic distributions and Weibull limit laws.} The true and approximate extent and mass are asymptotically equivalent (Theorem~\ref{thm:equiv}), so the exact Kac--Rice laws of the osculating statistics are the asymptotic distributions of the true extent and mass (Theorem~\ref{thm:asydist}). These laws retain, at every finite level, the exact law of the overshoot and of the Hessian fluctuations, and all explicit calculations of Section~\ref{sec:explicit} are based on them. After rescaling they converge to Weibull laws (Theorem~\ref{thm:limit} and Remark~\ref{rem:weibull}), which extend the stationary limit laws of Rice~\citep{Rice1958}, Nosko~\citep{Nosko1969,Nosko1987} and Adler~\citep{Adler1981} to nonstationary fields (Remark~\ref{rem:classical}).
		\item \emph{Rates of convergence and second-order asymptotics} (Section~\ref{sec:rates}). (a) The exact peak-conditional law of the osculating statistics differs from the Weibull limit law by $O(u^{-2})$, with an explicit $u^{-2}$ coefficient and no terms of order $u^{-1}$ or $u^{-3}$ (Theorem~\ref{thm:rate}). (b) The true and osculating extent and mass agree to relative order $u^{-2}$ for any field with $C^4$ paths; for stationary fields the second-order coefficient is explicit and depends only on the averaged fourth spectral moment (Theorem~\ref{thm:geom}). (c) Consequently, the asymptotic distributions of Theorem~\ref{thm:asydist} and the Weibull limit laws hold with error $O(u^{-2+\delta})$ for every $\delta>0$, and for stationary fields the true peak-conditional laws admit a second-order expansion with remainder $O(u^{-3+\delta})$ (Theorem~\ref{thm:true}). It follows that the Weibull limit laws and the osculating ellipsoid law have errors of order $u^{-2}$ with explicit leading terms (Corollary~\ref{cor:true}); the leading term of the osculating ellipsoid law never vanishes, and that of the Weibull limit laws vanishes only in two explicit cases (Remark~\ref{rem:cancel}). For the finite-threshold approximation of Friston et~al.~\citep{Friston1994}, which had been justified only heuristically, we obtain, as a corollary of this second-order theory, a rigorous proof with an explicit rate: for stationary fields its error is $C^{\rm F}_Nu^{-2}+o(u^{-2})$ with an explicit constant $C^{\rm F}_N$, and it is second-order exact precisely when the true correction is linear in the standardized argument, for instance for processes on the line with Gaussian covariance (Corollary~\ref{cor:friston}).
		\item \emph{The Slepian refinement} (Section~\ref{sec:slepian}). Replacing the osculating ellipsoid by the superlevel set of the conditional mean of the field given the height and Hessian at the peak, that is, of the deterministic part of the Slepian model, gives refined extent and mass whose peak-conditional laws are again Kac--Rice integrals and are computed by the same Monte Carlo scheme (Theorem~\ref{thm:slepKR}). For every field with $C^5$ sample paths, including nonstationary fields, the refined and true statistics agree to relative order $u^{-3}$, so the refined laws approximate the true ones with error $O(u^{-3+\delta})$ (Theorem~\ref{thm:slepacc}). This is a full order better than the Kac--Rice laws of the osculating statistics and, unless their leading coefficients vanish, than the Weibull limit laws.
		\item \emph{Explicit evaluations and numerical illustration.} The representation is evaluated in closed form for processes on the line, through GOI and GOE random matrices for isotropic fields, through a trace approximation for stationary fields and through a closed form in terms of the incomplete gamma function at leading order for nonstationary fields (Section~\ref{sec:explicit}). Simulations in one to three dimensions, with uncertainty and resolution checks, illustrate the representation and the second-order theory and compare the approximations, including the finite-threshold approximation of Friston et~al. (Section~\ref{sec:sim}).
	\end{enumerate}
	
	The paper is organized as follows. Section~\ref{sec:prelim} introduces the setting and the peak-conditional distribution. Section~\ref{sec:general} contains the representation, the localization theorem and the first-order results. Section~\ref{sec:explicit} gives explicit formulas for four classes of Gaussian fields, and Section~\ref{sec:slepian} develops the Slepian refinement. Section~\ref{sec:rates} contains the second-order theory. Section~\ref{sec:sim} presents a numerical study, and Section~\ref{sec:disc} gives the conclusion.
	
	\section{Preliminaries}\label{sec:prelim}
	
	\subsection{Notation and assumptions}
	
	Let $X=\{X(t),\,t\in T\}$ be a real-valued random field on an open set $T\subset\R^N$. We write $\nabla X(t)$ and $\nabla^2X(t)$ for the gradient and Hessian, and $X_i,X_{ij},X_{ijk}$ for partial derivatives. For a symmetric $N\times N$ matrix $A$, $A\prec0$ ($A\succ0$) means that $A$ is negative (positive) definite, $|A|=|\det A|$, and $\vech A\in\R^{N(N+1)/2}$ denotes the vector of its entries $A_{ij}$, $1\le i\le j\le N$, in a fixed order. We write $\phi$, $\Phi$ and $\Psi=1-\Phi$ for the standard normal density, distribution function and tail function, $\omega_N=\pi^{N/2}/\Gamma(\frac N2+1)$ for the volume of the unit ball of $\R^N$, $\Gamma(a,z)=\int_z^\infty t^{a-1}e^{-t}\,dt$ for the upper incomplete gamma function and $\mathrm{Exp}(1)$ for the standard exponential distribution. $\|A\|$ denotes the operator norm of a matrix $A$, and for a symmetric $k$-linear form $A$ on $\R^N$, such as $\nabla^kX(t)$, $\|A\|=\sup_{\|e\|=1}|A[e,\dots,e]|$, which equals $\sup_{\|e_1\|=\dots=\|e_k\|=1}|A[e_1,\dots,e_k]|$ for symmetric forms. We write $\N(m,\Sigma)$ for the normal law with mean $m$ and covariance matrix $\Sigma$, $\zeta,\zeta_0,\zeta_1,\dots$ for standard normal variables, $E$ for a standard exponential variable and $\one$ for indicator functions.
	
	\begin{assumption}[Nondegeneracy]\label{ass:basic}
		$X=\{X(t),\,t\in T\}$ is a centred Gaussian field on an open set $T\subset\R^N$ with $\Var X(t)=1$ for all $t\in T$, and for all $t\ne t'$ in $T$ the Gaussian vector formed by $X(t)$, $\nabla X(t)$, $X_{ij}(t)$, $X(t')$, $\nabla X(t')$ and $X_{ij}(t')$, $1\le i\le j\le N$, is nondegenerate.
	\end{assumption}
	
	\begin{assumption}[Smoothness]\label{ass:smooth}
		The sample paths of $X$ are almost surely of class $C^2$ on $T$, and there is $\eta\in(0,1]$ such that the second derivatives satisfy the mean-square H\"older condition: for every compact $K\subset T$ there is $L_K>0$ with
		\[
		\E\big[\big(X_{ij}(t)-X_{ij}(t')\big)^2\big]\le L_K^2\norm{t-t'}^{2\eta},\qquad t,t'\in K,\ 1\le i\le j\le N.
		\]
	\end{assumption}
	
	Since a subvector of a nondegenerate Gaussian vector is nondegenerate, Assumption~\ref{ass:basic} contains the nondegeneracy of $(X(t),\nabla X(t),\nabla^2X(t))$ at every $t\in T$. With unit variance this gives $\La(t):=\Cov(\nabla X(t))\succ0$, and it excludes fields that satisfy a linear second-order relation $X+\tr(Q\nabla^2X)=0$, such as random plane waves. The two-point part of Assumption~\ref{ass:basic} is used only in Propositions~\ref{prop:palm} and \ref{prop:palmcluster}, which interpret the peak-conditional distribution. Assumption~\ref{ass:smooth} holds with $\eta=1$ when the sample paths are of class $C^3$. Since the increments of $\nabla^2X$ are Gaussian, their moments of all orders are controlled by their variances. By Kolmogorov's continuity criterion, $\nabla^2X$ is therefore almost surely locally H\"older continuous of every order $\eta'\in(0,\eta)$. By Fernique's theorem, the suprema over compact sets of $|X|$, $\norm{\nabla X}$ and $\norm{\nabla^2X}$, and the local H\"older seminorms of order $\eta'$ of $\nabla^2X$, have Gaussian tails. In particular, the covariances of the derivatives of $X$ of order at most two are continuous on $T\times T$. Moreover, the second-order Taylor expansion of $X$ at a peak has a remainder of order $\norm{t}^{2+\eta'}$, which is what the first-order results of Section~\ref{sec:general} require. Results that use expansions of higher order assume, in addition, that the sample paths are of class $C^p$ for some $p\in\{3,4,5\}$; this is stated where it is used.
	
	We write $|\La(t)|=\det\La(t)$. Unit variance is the usual standardization in random field theory and statistical applications. Differentiating $\E[X(t)^2]\equiv1$ twice gives
	\begin{equation}\label{eq:unitvar}
		\E[X(t)\nabla X(t)]=0,\qquad \E[X(t)\nabla^2X(t)]=-\La(t).
	\end{equation}
	
	The following representation of the Hessian at a critical point is the basic structural fact used throughout.
	
	\begin{lemma}\label{lem:hessian}
		Under Assumptions~\ref{ass:basic} and \ref{ass:smooth}, fix $t_0\in T$ and write $\La=\La(t_0)$. Conditional on $X(t_0)=x$ and $\nabla X(t_0)=0$, one has
		\begin{equation}\label{eq:hessrep}
			\nabla^2X(t_0)\overset{d}{=}-x\La+\De,
		\end{equation}
		where $\De=\De(t_0)$ is a centred Gaussian symmetric matrix whose law does not depend on $x$; its covariance is $\Sigma_\De(t_0)=\Cov\big(\nabla^2X(t_0)\,\big|\,X(t_0),\nabla X(t_0)\big)$. If $X$ is stationary, then $\nabla X(t_0)$ is independent of $(X(t_0),\nabla^2X(t_0))$ and
		\begin{equation}\label{eq:SigmaDelta}
			\Cov(\De_{ij},\De_{kl})=\E[X_{ij}X_{kl}]-\La_{ij}\La_{kl}.
		\end{equation}
	\end{lemma}
	
	\begin{proof}
		By \eqref{eq:unitvar}, $(X(t_0),\nabla X(t_0))$ has covariance $\mathrm{diag}(1,\La)$, which is invertible by Assumption~\ref{ass:basic}. By Gaussian regression, conditionally on $(X(t_0),\nabla X(t_0))=(x,y)$, $\nabla^2X(t_0)$ is Gaussian with mean $\Cov(\nabla^2X,X)\,x+\Cov(\nabla^2X,\nabla X)\La^{-1}y$ and covariance $\Sigma_\De(t_0)$ not depending on $(x,y)$. At $y=0$ the mean is $-x\La$ by \eqref{eq:unitvar}, which proves \eqref{eq:hessrep}. If $X$ is stationary with covariance $r$, then $\E[X_{ij}X_k]=-\partial_{ijk}r(0)=0$ because $r$ is even; hence $\nabla X(t_0)$ is independent of $(X(t_0),\nabla^2X(t_0))$ and $\Sigma_\De=\Cov(\nabla^2X)-\Cov(\nabla^2X,X)\Cov(X,\nabla^2X)$, which is \eqref{eq:SigmaDelta}.
	\end{proof}

	For later use we define the \emph{whitened} fluctuation $\Det=\La^{-1/2}\De\La^{-1/2}$, so that $-\nabla^2X(t_0)$ given $X(t_0)=x$, $\nabla X(t_0)=0$ has the law of $\La^{1/2}(xI_N-\Det)\La^{1/2}$ and $|\nabla^2X(t_0)|=|\La|\,|xI_N-\Det|$.

	\subsection{Clusters, extent and mass}\label{sec:clusters}
	
	For $u\in\R$ and $t_0\in T$ with $X(t_0)\ge u$, the \emph{cluster} $C_u(t_0)$ is the connected component of the excursion set $\{t\in T:X(t)\ge u\}$ containing $t_0$. Its \emph{extent} and \emph{mass} are
	\begin{equation}\label{eq:SM}
		S_u(t_0)=\Leb\big(C_u(t_0)\big),\qquad M_u(t_0)=\int_{C_u(t_0)}\big(X(t)-u\big)\,dt .
	\end{equation}
	In one dimension $S_u(t_0)$ is the length (duration) of the excursion and $M_u(t_0)$ its area.
	
	Every cluster $C$ whose closure is a compact subset of $T$ contains a local maximum. Indeed, $X$ attains its maximum over $C$ at some $\tau\in C$. Almost surely $X(\tau)>u$: by Bulinskaya's lemma \citep[Chapter 6]{Azais2009}, $u$ is almost surely a regular value of $X$, and if $X(\tau)=u$, then $X>u$ on a short segment starting at $\tau$ in the direction of $\nabla X(\tau)\neq0$, which lies in $C$ and contradicts the maximality of $\tau$. Hence a neighbourhood of $\tau$ lies in $\{t:X(t)>u\}$ and therefore in $C$, so $\tau$ is a local maximum of $X$ with height above $u$. Conversely, by Theorem~\ref{thm:local} below, at a high level the cluster of a local maximum contains no other local maximum, except on an event of peak-conditional probability $O(e^{-cu^2})$. We therefore study a cluster through its peak: for a local maximum $t_0$ above $u$ we consider $C_u(t_0)$ under the law given that $t_0$ is such a local maximum, defined next.
	
	\subsection{The peak-conditional (Palm) distribution}
	
	The event that a given point $t_0$ is a local maximum has probability zero, so the law of $X$ given this event must be defined through a limit. Following Cheng and Schwartzman~\citep{Cheng2015}, we condition on the existence of a local maximum above $u$ in a small ball $B(t_0,\varepsilon)$ and let $\varepsilon\to0$. For a statistic $\Upsilon_t$ attached to each point $t$, the Kac--Rice formula gives the expected number of local maxima above $u$ in $B(t_0,\varepsilon)$, each counted with weight $\Upsilon_t$, as
	\[
	\int_{B(t_0,\varepsilon)}\E\big[\,|\nabla^2X(t)|\,\one\{X(t)>u,\ \nabla^2X(t)\prec0\}\,\Upsilon_t\ \big|\ \nabla X(t)=0\big]\,p_{\nabla X(t)}(0)\,dt .
	\]
	Dividing by the same expression with $\Upsilon_t\equiv1$ and letting $\varepsilon\to0$, the gradient density $p_{\nabla X(t_0)}(0)$ cancels, and one obtains the ratio \eqref{eq:palm} below; Propositions~\ref{prop:palm} and \ref{prop:palmcluster} make this limit rigorous. 
	
	The weight $|\nabla^2X(t_0)|$ is the Jacobian of $t\mapsto\nabla X(t)$, whose zeros are the critical points, so the conditional law is size-biased by the curvature at the peak. Since the event $\{\nabla X(t_0)=0\}$ also has probability zero, conditioning on it is understood in the sense of Gaussian regression: given $\nabla X(t_0)=0$, $X$ has the law of
	\[
	X(\cdot)-\Cov\big(X(\cdot),\nabla X(t_0)\big)\La(t_0)^{-1}\nabla X(t_0),
	\]
	a Gaussian field independent of $\nabla X(t_0)$ with a critical point at $t_0$. This is the version, continuous in the conditioning value, for which the Kac--Rice formula holds. 
	
	\begin{definition}\label{def:palm}
		Let Assumptions~\ref{ass:basic} and \ref{ass:smooth} hold, let $t_0\in T$ and $u\in\R$, and let $\E[\,\cdot\mid\nabla X(t_0)=0]$ denote expectation under the Gaussian regression law above. For bounded measurable functionals $\Upsilon$ of the sample path, define
		\begin{equation}\label{eq:palm}
			\Eu[\Upsilon(X)]=\frac{\E\big[\,|\nabla^2X(t_0)|\,\one\{X(t_0)>u,\ \nabla^2X(t_0)\prec0\}\,\Upsilon(X)\ \big|\ \nabla X(t_0)=0\big]}{\E\big[\,|\nabla^2X(t_0)|\,\one\{X(t_0)>u,\ \nabla^2X(t_0)\prec0\}\ \big|\ \nabla X(t_0)=0\big]},
		\end{equation}
		and let $\Pu$ be the corresponding probability measure. We call $\Pu$ the \emph{peak-conditional} or \emph{Palm} distribution at $t_0$ above level $u$.
	\end{definition}
	
	The next proposition justifies the interpretation of $\Pu$ as ``the law of $X$ given that $t_0$ is a local maximum with height above $u$'' for all statistics that depend on the height and the Hessian at $t_0$, which covers the approximations studied below.
	
	\begin{proposition}\label{prop:palm}
		Let Assumptions~\ref{ass:basic} and \ref{ass:smooth} hold, fix $t_0\in T$ and $u\in\R$, and let $\mathcal O\subset\R\times\R^{N(N+1)/2}$ be an open set whose boundary has Lebesgue measure zero. For $\varepsilon>0$ with $B(t_0,\varepsilon)\subset T$, let
		\[
		\begin{split}
			\mathcal M_u(\varepsilon)&=\big\{t\in B(t_0,\varepsilon):\nabla X(t)=0,\ \nabla^2X(t)\prec0,\ X(t)>u\big\},\\
			\mathcal M_u^{\mathcal O}(\varepsilon)&=\big\{t\in\mathcal M_u(\varepsilon):(X(t),\vech\nabla^2X(t))\in\mathcal O\big\}
		\end{split}
		\]
		be the sets of local maxima of $X$ in $B(t_0,\varepsilon)$ above $u$, without and with the constraint $\mathcal O$. Then
		\begin{equation}\label{eq:palmlim}
			\lim_{\varepsilon\to0}\P\big(\mathcal M_u^{\mathcal O}(\varepsilon)\neq\emptyset\ \big|\ \mathcal M_u(\varepsilon)\neq\emptyset\big)
			=\lim_{\varepsilon\to0}\frac{\E\,\#\mathcal M_u^{\mathcal O}(\varepsilon)}{\E\,\#\mathcal M_u(\varepsilon)}
			=\Pu\big((X(t_0),\vech\nabla^2X(t_0))\in\mathcal O\big).
		\end{equation}
		Moreover, $\P\big(\#\mathcal M_u(\varepsilon)\ge2\mid\mathcal M_u(\varepsilon)\neq\emptyset\big)\to0$ as $\varepsilon\to0$: the local maximum above $u$ near $t_0$ is asymptotically unique.
	\end{proposition}
	
	\begin{proof}
		Let $\mathcal O_u=\{(x,\vech H):x>u,\ H\prec0\}$, an open set whose boundary has Lebesgue measure zero, so that
		\[
		\mathcal M_u^{\mathcal O}(\varepsilon)=\big\{t\in B(t_0,\varepsilon):\nabla X(t)=0,\ (X(t),\vech\nabla^2X(t))\in\mathcal O\cap\mathcal O_u\big\},
		\]
		and $\mathcal M_u(\varepsilon)$ is the same set with $\mathcal O\cap\mathcal O_u$ replaced by $\mathcal O_u$. Let $\mathcal C(\varepsilon)=\{t\in B(t_0,\varepsilon):\nabla X(t)=0\}$ be the set of all critical points in the ball, so that $\mathcal M_u^{\mathcal O}(\varepsilon)\subset\mathcal M_u(\varepsilon)\subset\mathcal C(\varepsilon)$.
		
		\emph{Step 1: the second equality in \eqref{eq:palmlim}.} The field $\nabla X$ has $C^1$ paths, its derivative $\nabla^2X$ satisfies the H\"older condition of Assumption~\ref{ass:smooth}, which implies the condition on the modulus of continuity in the Kac--Rice formula, and the vector $(\nabla X(t),X(t),\vech\nabla^2X(t))$ is nondegenerate by Assumption~\ref{ass:basic}. Hence, for every open set $\mathcal O'\subset\R\times\R^{N(N+1)/2}$ whose boundary has Lebesgue measure zero, the Kac--Rice formula \citep[Theorem~11.2.1 and Corollary~11.2.2]{Adler2007} gives
		\[
		\E\,\#\big\{t\in B(t_0,\varepsilon):\nabla X(t)=0,\ (X(t),\vech\nabla^2X(t))\in\mathcal O'\big\}=\int_{B(t_0,\varepsilon)}\varphi_{\mathcal O'}(t)\,dt,
		\]
		where
		\[
		\varphi_{\mathcal O'}(t)=\E\Big[\,|\nabla^2X(t)|\,\one\{(X(t),\vech\nabla^2X(t))\in\mathcal O'\}\ \Big|\ \nabla X(t)=0\Big]\,p_{\nabla X(t)}(0).
		\]
		We apply this with $\mathcal O'=\mathcal O\cap\mathcal O_u$ and $\mathcal O'=\mathcal O_u$. Given $\nabla X(t)=0$, the vector $(X(t),\vech\nabla^2X(t))$ is centred Gaussian with a covariance matrix that is positive definite and continuous in $t$; hence its density converges pointwise as $t\to t_0$, and for $t$ near $t_0$ it is dominated by a fixed Gaussian envelope. Since $|\nabla^2X(t)|\le\|\nabla^2X(t)\|^N$, dominated convergence shows that $\varphi_{\mathcal O'}$ is continuous at $t_0$; so is $p_{\nabla X(t)}(0)=(2\pi)^{-N/2}|\La(t)|^{-1/2}$. Moreover $\varphi_{\mathcal O_u}(t_0)>0$, because the nondegenerate Gaussian law gives positive probability to the open set $\mathcal O_u$, on which $|\nabla^2X(t_0)|>0$. Consequently
		\[
		\begin{split}
			\E\,\#\mathcal M_u(\varepsilon)&=\Leb\big(B(t_0,\varepsilon)\big)\big(\varphi_{\mathcal O_u}(t_0)+o(1)\big),\\
			\frac{\E\,\#\mathcal M_u^{\mathcal O}(\varepsilon)}{\E\,\#\mathcal M_u(\varepsilon)}&=\frac{\int_{B(t_0,\varepsilon)}\varphi_{\mathcal O\cap\mathcal O_u}(t)\,dt}{\int_{B(t_0,\varepsilon)}\varphi_{\mathcal O_u}(t)\,dt}\longrightarrow\frac{\varphi_{\mathcal O\cap\mathcal O_u}(t_0)}{\varphi_{\mathcal O_u}(t_0)} .
		\end{split}
		\]
		In this ratio $p_{\nabla X(t_0)}(0)$ cancels, and since $\one\{(X(t_0),\vech\nabla^2X(t_0))\in\mathcal O\cap\mathcal O_u\}=\one\{X(t_0)>u,\ \nabla^2X(t_0)\prec0\}\,\one\{(X(t_0),\vech\nabla^2X(t_0))\in\mathcal O\}$, it equals the right-hand side of \eqref{eq:palm} with $\Upsilon=\one\{(X(t_0),\vech\nabla^2X(t_0))\in\mathcal O\}$. This proves the second equality. In particular, $\E\,\#\mathcal M_u(\varepsilon)\ge c\,\varepsilon^N$ for some $c>0$ and all small $\varepsilon$.
		
		\emph{Step 2: the first equality in \eqref{eq:palmlim} and uniqueness.} Every nonnegative integer $n$ satisfies
		\[
		n-\tfrac12n(n-1)\le\one\{n\ge1\}\le n,\qquad \one\{n\ge2\}\le\tfrac12n(n-1).
		\]
		Since $n\mapsto n(n-1)$ is nondecreasing on the nonnegative integers and $\#\mathcal M_u^{\mathcal O}(\varepsilon)\le\#\mathcal M_u(\varepsilon)\le\#\mathcal C(\varepsilon)$, all second factorial moments are bounded by
		\[
		\delta_\varepsilon=\tfrac12\E\big[\#\mathcal C(\varepsilon)\big(\#\mathcal C(\varepsilon)-1\big)\big].
		\]
		By Lemma~4.1 of Cheng and Schwartzman~\citep{Cheng2015}, which uses exactly Assumptions~\ref{ass:basic} and \ref{ass:smooth}, $\delta_\varepsilon=o(\varepsilon^N)$; the lemma is stated for cubes, and it applies here because $B(t_0,\varepsilon)$ is contained in the cube of side $2\varepsilon$ centred at $t_0$. Hence
		\[
		\P\big(\mathcal M_u^{\mathcal O}(\varepsilon)\neq\emptyset\big)=\E\,\#\mathcal M_u^{\mathcal O}(\varepsilon)-a_\varepsilon,\qquad
		\P\big(\mathcal M_u(\varepsilon)\neq\emptyset\big)=\E\,\#\mathcal M_u(\varepsilon)-b_\varepsilon,\qquad 0\le a_\varepsilon,b_\varepsilon\le\delta_\varepsilon .
		\]
		Write $A=\E\,\#\mathcal M_u^{\mathcal O}(\varepsilon)$ and $D=\E\,\#\mathcal M_u(\varepsilon)$, so that $A\le D$ and, by Step~1, $D\ge c\,\varepsilon^N$. Then $\P(\mathcal M_u(\varepsilon)\neq\emptyset)\ge D-\delta_\varepsilon>0$ for small $\varepsilon$, and
		\[
		\Big|\frac{A-a_\varepsilon}{D-b_\varepsilon}-\frac AD\Big|=\frac{|Ab_\varepsilon-Da_\varepsilon|}{D(D-b_\varepsilon)}\le\frac{2\delta_\varepsilon}{D-\delta_\varepsilon}\le\frac{2\delta_\varepsilon}{c\,\varepsilon^N-\delta_\varepsilon}\longrightarrow0 .
		\]
		The first term is the conditional probability in \eqref{eq:palmlim} and the second is the ratio of expectations; since their difference tends to zero and the ratio converges by Step~1, the first equality in \eqref{eq:palmlim} follows. Finally,
		\[
		\P\big(\#\mathcal M_u(\varepsilon)\ge2\mid\mathcal M_u(\varepsilon)\neq\emptyset\big)\le\frac{\delta_\varepsilon}{c\,\varepsilon^N-\delta_\varepsilon}\longrightarrow0 .
		\qedhere
		\]
	\end{proof}

	\subsection{Peak conditioning for cluster functionals}\label{sec:palmcluster}
	
	Proposition~\ref{prop:palm} concerns statistics of the height and Hessian at $t_0$. The extent and mass of $C_u(t_0)$ depend on the whole path, and we now show that for them, too, Definition~\ref{def:palm} is the law ``given that $t_0$ is a local maximum above $u$'', in the sense in which Cheng and Schwartzman~\citep{Cheng2015} defined the height distribution of a local maximum: one conditions on the existence of a local maximum in a shrinking neighbourhood of $t_0$ and evaluates the statistic at $t_0$. To avoid boundary effects in this subsection we take clusters in $\overline T$: we assume that $T$ is bounded with $C^2$ boundary, that $X$ satisfies Assumptions~\ref{ass:basic} and \ref{ass:smooth} on an open neighbourhood of $\overline T$ and has sample paths of class $C^3$ there, and that $C_u(t_0)$ is the connected component of $\{t\in\overline T:X(t)\ge u\}$ containing $t_0$. By Theorem~\ref{thm:local} below, for large $u$ this convention affects $C_u(t_0)$ only on an event of peak-conditional probability $O(e^{-cu^2})$.
	
	\begin{lemma}\label{lem:cont}
		Let $f$ be a $C^2$ function on a neighbourhood of $\overline T$ such that $u$ is a regular value of $f$ and of $f|_{\partial T}$, and let $t_0\in T$ with $f(t_0)>u$. Denote by $C(f)$ the component of $\{t\in\overline T:f(t)\ge u\}$ containing $t_0$. If $f_n\to f$ in $C^1(\overline T)$ and $t_n\to t_0$, and $C_n$ denotes the component of $\{t\in\overline T:f_n(t)\ge u\}$ containing $t_n$, then $\Leb(C_n\,\triangle\,C(f))\to0$; consequently $\Leb (C_n)\to\Leb (C(f))$ and $\int_{C_n}(f_n-u)\to\int_{C(f)}(f-u)$.
	\end{lemma}
	
	\begin{proof}
		Let $K=\{t\in\overline T:f(t)\ge u\}$. Since $u$ is a regular value of $f$ and of $f|_{\partial T}$, $K$ is a compact topological manifold with boundary, so it has finitely many components at positive mutual distance; let $K_0=C(f)$ and let $d>0$ be its distance to $K\setminus K_0$. Since $f<u$ on the compact set $\overline T\setminus K^{(d/3)}$, where $A^{(r)}$ denotes the open $r$-neighbourhood of a set $A$, there is $\nu_0>0$ such that $\{t\in\overline T:f(t)\ge u-\nu_0\}\subset K^{(d/3)}$. For $0<\nu<\nu_0$ let $K_0^\nu=\{t\in K_0:f(t)\ge u+\nu\}$. Because $|\nabla f|$ and the tangential gradient of $f|_{\partial T}$ are bounded away from zero on $\{t\in\overline T:|f(t)-u|\le\nu_0\}$ (after decreasing $\nu_0$), there is a $C^1$ vector field $W$ on a neighbourhood of $\{t\in\overline T:|f(t)-u|\le\nu_0\}$ with $df(W)=1$ that is tangent to $\partial T$ on $\partial T$: glue $\nabla f/|\nabla f|^2$ away from $\partial T$ and the tangential gradient of $f|_{\partial T}$, extended to a collar of $\partial T$ and normalized, by a partition of unity, and divide by $df(W)>0$. Moving each $t\in K_0$ with $f(t)<u+\nu$ along the flow of $W$ for the time $u+\nu-f(t)$ raises $f$ at unit rate, keeps the trajectory in $\overline T$ and in $K_0$, and ends in $K_0^\nu$; this defines a retraction of $K_0$ onto $K_0^\nu$ (the excursion set may have corners where $\{f=u\}$ meets $\partial T$, which does not affect the argument). Hence $K_0^\nu$ is connected, and it contains $t_0$ for small $\nu$. Since $f>u+\nu$ on a ball around $t_0$, which is contained in $K_0$, we have $t_n\in K_0^\nu$ for large $n$. If $\|f_n-f\|_\infty<\nu$, then $K_0^\nu\subset\{t\in\overline T:f_n(t)\ge u\}$, so $K_0^\nu\subset C_n$; and $C_n\subset\{t\in\overline T:f(t)\ge u-\nu\}\cap K^{(d/3)}$ is connected and meets $K_0$, so $C_n\subset K_0^{(d/3)}\cap\{t\in\overline T:f(t)\ge u-\nu\}$. Hence $C_n\triangle K_0\subset\{t\in\overline T:|f(t)-u|\le\nu\}$, whose Lebesgue measure tends to $\Leb\{t\in\overline T:f(t)=u\}=0$ as $\nu\to0$. The statement on the mass follows from this and the uniform convergence $f_n\to f$.
	\end{proof}
	
	\begin{proposition}\label{prop:palmcluster}
		Assume the setting of this subsection, fix $u\in\R$, and for $\varepsilon>0$ with $B(t_0,\varepsilon)\subset T$ let $\mathcal M(\varepsilon)=\big\{t\in B(t_0,\varepsilon):\nabla X(t)=0,\ \nabla^2X(t)\prec0\big\}$
		be the set of local maxima of $X$ in $B(t_0,\varepsilon)$. Let $s,m>0$ be such that $s$ is not an atom of the law of $S_u(t_0)$ and $m$ is not an atom of the law of $M_u(t_0)$ under $\Pu$. Then
		\begin{align}
			\lim_{\varepsilon\to0}\P\big(S_u(t_0)>s\ \big|\ X(t_0)>u,\ \mathcal M(\varepsilon)\neq\emptyset\big)&=\Pu\big(S_u(t_0)>s\big),\label{eq:palmclusterS}\\
			\lim_{\varepsilon\to0}\P\big(M_u(t_0)>m\ \big|\ X(t_0)>u,\ \mathcal M(\varepsilon)\neq\emptyset\big)&=\Pu\big(M_u(t_0)>m\big).\label{eq:palmclusterM}
		\end{align}
	\end{proposition}
	
	\begin{proof}
		We prove \eqref{eq:palmclusterS} first. Write $B_\varepsilon=B(t_0,\varepsilon)$. For a local maximum $t'\in B_\varepsilon$ with $X(t')>u$, let $S_u(t')=\Leb(C_u(t'))$ be the extent of its cluster, and let
		\[
		\mathcal M_u(\varepsilon)=\{t'\in\mathcal M(\varepsilon):X(t')>u\},\qquad
		\mathcal M_u^S(\varepsilon)=\{t'\in\mathcal M_u(\varepsilon):S_u(t')>s\}
		\]
		be the sets of local maxima in $B_\varepsilon$ above $u$, without and with the constraint on the extent. These sets are contained in the set $\mathcal C(\varepsilon)$ of critical points in $B_\varepsilon$, so Step~2 of the proof of Proposition~\ref{prop:palm} gives
		\begin{equation}\label{eq:factmom}
			\big|\P\big(\mathcal M_u^S(\varepsilon)\neq\emptyset\big)-\E\,\#\mathcal M_u^S(\varepsilon)\big|\le\delta_\varepsilon,\qquad
			\P\big(\#\mathcal M(\varepsilon)\ge2\big)\le\delta_\varepsilon,\qquad\delta_\varepsilon=o(\varepsilon^N).
		\end{equation}
		
		\emph{Step 1: from $t_0$ to the local maximum.} We show that
		\begin{equation}\label{eq:step1pc}
			\Big|\P\big(X(t_0)>u,\ S_u(t_0)>s,\ \mathcal M(\varepsilon)\neq\emptyset\big)-\P\big(\mathcal M_u^S(\varepsilon)\neq\emptyset\big)\Big|=o(\varepsilon^N).
		\end{equation}
		Neither event occurs on $\{\mathcal M(\varepsilon)=\emptyset\}$. On $\{\#\mathcal M(\varepsilon)=1\}$, let $t'$ be the local maximum and $[t_0,t']$ the segment joining $t_0$ and $t'$; one of three cases occurs.
		\begin{enumerate}[label=(\alph*),leftmargin=2em]
			\item $\min_{[t_0,t']}X>u$. Then $t_0$ and $t'$ lie in the same cluster, so $X(t_0)>u$, $X(t')>u$ and $S_u(t_0)=S_u(t')$, and the two events coincide.
			\item $\max(X(t_0),X(t'))\le u$. Then neither event occurs.
			\item $\min_{[t_0,t']}X\le u<\max(X(t_0),X(t'))$. Then $t'$ belongs to
			\[
			\mathcal D_\varepsilon=\big\{t'\in\mathcal M(\varepsilon):\min_{[t_0,t']}X\le u<\max(X(t_0),X(t'))\big\}.
			\]
		\end{enumerate}
		Hence the difference in \eqref{eq:step1pc} is at most $\P(\#\mathcal M(\varepsilon)\ge2)+\E\,\#\mathcal D_\varepsilon$. The first term is at most $\delta_\varepsilon$ by \eqref{eq:factmom}. For the second we use the Rice formula with weights of Aza\"is and Wschebor~\citep[Theorem 6.4]{Azais2009}, applied to the field $\nabla X$, which has $C^2$ paths, with marks given by the continuous Gaussian field $Y=(X,\nabla X,\nabla^2X)$ on a fixed compact neighbourhood $\mathcal K$ of $\overline T$; the formula holds for weights $\chi(t,Y)$ that are bounded and jointly continuous in $(t,Y)$. For $\iota>0$ choose such a $\chi_\iota$ with values in $[0,1]$, equal to $1$ when $\min_{[t_0,t]}X\le u<\max(X(t_0),X(t))$ and equal to $0$ unless $\min_{[t_0,t]}X\le u+\iota$ and $\max(X(t_0),X(t))\ge u-\iota$. Then
		\[
		\E\,\#\mathcal D_\varepsilon\le\int_{B_\varepsilon}\E\big[|\nabla^2X(t)|\,\chi_\iota(t,Y)\,\big|\,\nabla X(t)=0\big]\,p_{\nabla X(t)}(0)\,dt .
		\]
		The regression law of $Y$ given $\nabla X(t)=0$ depends continuously on $t$, $\chi_\iota$ is bounded and continuous, and $|\nabla^2X(t)|$ is uniformly integrable, so the integrand is continuous in $t$. At $t=t_0$ the segment reduces to a point and $\chi_\iota(t_0,Y)\le\one\{|X(t_0)-u|\le\iota\}$, so by the Cauchy--Schwarz inequality the integrand at $t_0$ is at most $C\,\P\{|X(t_0)-u|\le\iota\}^{1/2}\le C'\iota^{1/2}$. Hence $\limsup_{\varepsilon\to0}\Leb(B_\varepsilon)^{-1}\E\,\#\mathcal D_\varepsilon\le C'\iota^{1/2}$ for every $\iota>0$, that is, $\E\,\#\mathcal D_\varepsilon=o(\varepsilon^N)$. This proves \eqref{eq:step1pc}.
		
		\emph{Step 2: Kac--Rice formula with a path-dependent mark.} We show that
		\begin{equation}\label{eq:step2pc}
			\begin{split}
				&\lim_{\varepsilon\to0}\frac{\P\big(\mathcal M_u^S(\varepsilon)\neq\emptyset\big)}{\Leb(B_\varepsilon)}\\
				&\qquad=\E\big[|\nabla^2X(t_0)|\,\one\{X(t_0)>u,\ \nabla^2X(t_0)\prec0,\ S_u(t_0)>s\}\,\big|\,\nabla X(t_0)=0\big]\,p_{\nabla X(t_0)}(0).
			\end{split}
		\end{equation}
		By \eqref{eq:factmom}, the probability may be replaced by $\E\,\#\mathcal M_u^S(\varepsilon)=\E\sum_{t\in\mathcal C(\varepsilon)}\chi(t,Y)$, where $\chi(t,Y)=\one\{X(t)>u,\ \nabla^2X(t)\prec0,\ S_u(t)>s\}$ and $S_u(t)$ is the extent of the cluster of $t$. The weight $\chi$ is bounded and measurable; choose bounded jointly continuous $\chi_j^-\le \chi\le \chi_j^+$ with $\chi_j^\pm\to \chi$ at every continuity point of $\chi$ (for instance the Lipschitz regularizations of the lower and upper semicontinuous envelopes of $\chi$). By Aza\"is and Wschebor~\citep[Theorem 6.4]{Azais2009} applied to $\chi_j^\pm$,
		\begin{align*}
			\E\,\#\mathcal M_u^S(\varepsilon)&\ge\int_{B_\varepsilon}\E\big[|\nabla^2X(t)|\chi_j^-(t,Y)\,\big|\,\nabla X(t)=0\big]p_{\nabla X(t)}(0)\,dt,\\
			\E\,\#\mathcal M_u^S(\varepsilon)&\le\int_{B_\varepsilon}\E\big[|\nabla^2X(t)|\chi_j^+(t,Y)\,\big|\,\nabla X(t)=0\big]p_{\nabla X(t)}(0)\,dt .
		\end{align*}
		As in Step~1 the integrands are continuous in $t$, so after division by $\Leb(B_\varepsilon)$ the integrals converge to their values at $t_0$ as $\varepsilon\to0$. Under the regression law at $t_0$, almost surely $X(t_0)\ne u$, $\nabla^2X(t_0)$ is nonsingular, and $u$ is a regular value of $X$ on $\overline T\setminus\{t_0\}$ and of $X|_{\partial T}$. Indeed, by Assumption~\ref{ass:basic} the vector $(X(t),\nabla X(t))$ has a bounded density under this law for $t\neq t_0$, so Bulinskaya's lemma applies \citep[Chapter 6]{Azais2009}. By Lemma~\ref{lem:cont}, applied with points $t_n\to t_0$ and paths converging in $C^1(\overline T)$, and since $s$ is not an atom of the law of $S_u(t_0)$ under $\Pu$, the weight $\chi$ is continuous at $(t_0,Y)$ for almost every path $Y$ carrying positive weight $|\nabla^2X(t_0)|\one\{X(t_0)>u,\ \nabla^2X(t_0)\prec0\}$. Letting $j\to\infty$ and using dominated convergence gives \eqref{eq:step2pc}.
		
		\emph{Step 3: conclusion.} Steps~1 and~2 hold equally without the constraint $S_u>s$; this is the case $s=0$, since every cluster of a local maximum above $u$ has positive extent. They give
		\begin{align*}
			&\lim_{\varepsilon\to0}\frac{\P\big(X(t_0)>u,\ \mathcal M(\varepsilon)\neq\emptyset\big)}{\Leb(B_\varepsilon)}\\
			&\qquad=\E\big[|\nabla^2X(t_0)|\,\one\{X(t_0)>u,\ \nabla^2X(t_0)\prec0\}\,\big|\,\nabla X(t_0)=0\big]\,p_{\nabla X(t_0)}(0),
		\end{align*}
		which is positive; this is Theorem~2.1 of Cheng and Schwartzman~\citep{Cheng2015}. By \eqref{eq:step1pc} and \eqref{eq:step2pc}, the numerator of
		\[
		\P\big(S_u(t_0)>s\ \big|\ X(t_0)>u,\ \mathcal M(\varepsilon)\neq\emptyset\big)=\frac{\P\big(X(t_0)>u,\ S_u(t_0)>s,\ \mathcal M(\varepsilon)\neq\emptyset\big)}{\P\big(X(t_0)>u,\ \mathcal M(\varepsilon)\neq\emptyset\big)},
		\]
		divided by $\Leb(B_\varepsilon)$, converges to the right-hand side of \eqref{eq:step2pc}. Taking the ratio of the two limits, $p_{\nabla X(t_0)}(0)$ cancels, and Definition~\ref{def:palm} gives $\Pu(S_u(t_0)>s)$. This proves \eqref{eq:palmclusterS}.
		
		The proof of \eqref{eq:palmclusterM} is the same, with $S_u$ and $s$ replaced by $M_u$ and $m$. The extent entered only through two properties. In Step~1, $S_u(t')=S_u(t_0)$ whenever $t_0$ and $t'$ lie in the same cluster. In Step~2, the extent of the cluster is continuous under $C^1$ perturbations of the path (Lemma~\ref{lem:cont}) and $s$ is not an atom. The mass $M_u(t')=\int_{C_u(t')}(X-u)$ has the same two properties, by its definition and by the last statement of Lemma~\ref{lem:cont}, and the assumption on $m$ replaces that on $s$.
	\end{proof}
	
	In simulations, the peak-conditional law of a cluster statistic is estimated by recording, for \emph{every} local maximum above $u$, the statistic of the cluster containing it; a cluster containing $k$ local maxima therefore contributes $k$ times. Since clusters with more than one local maximum are exponentially rare at high levels (Theorem~\ref{thm:local}), this differs from recording each cluster once only through such clusters.

	\section{General theory}\label{sec:general}
	
	\subsection{The osculating ellipsoid approximation}
	
	At a local maximum $t_0$ with height $X(t_0)>u$ and $\nabla^2X(t_0)\prec0$, Taylor's formula gives $X(t)=X(t_0)+\frac12(t-t_0)^\top\nabla^2X(t_0)(t-t_0)+O(\|t-t_0\|^{2+\eta'})$ for every $\eta'\in(0,\eta)$ (Section~\ref{sec:prelim}). Replacing $X$ by its quadratic part, $C_u(t_0)$ is replaced by the \emph{osculating ellipsoid}
	\begin{equation}\label{eq:ellipsoid}
		\mathcal E_u(t_0)=\Big\{t\in\R^N:\ -\tfrac12(t-t_0)^\top\nabla^2X(t_0)(t-t_0)\le X(t_0)-u\Big\}.
	\end{equation}
	The volume and mass of a paraboloid cap are elementary.
	
\begin{figure}[t]
		\centering
		\includegraphics[width=\textwidth]{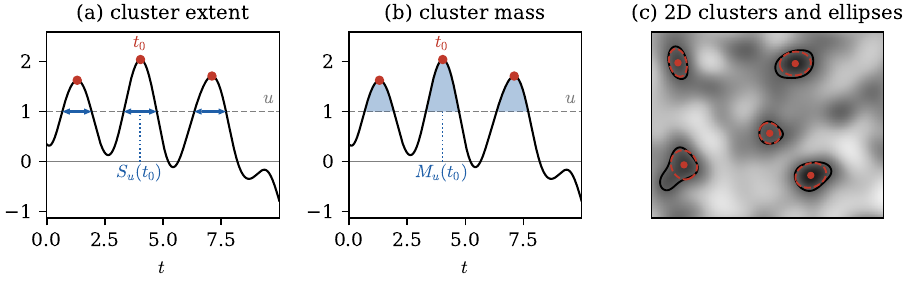}
		\caption{(a)--(b) A sample path of the one-dimensional process with covariance $e^{-t^2}$, the threshold $u=1$ (dashed) and the local maxima above $u$ (red). (a) Cluster extents: the excursion intervals, marked on the threshold line with arrowheads at their endpoints. (b) Cluster masses (shaded). The labels refer to the cluster of the local maximum $t_0$. (c) A $150\times120$ window of the 2D isotropic field with $u=1.5$: cluster boundaries (black) and osculating ellipses $\mathcal E_u(t_0)$ of the local maxima above $u$ (red, dashed). All clusters lie entirely inside the window and each contains a single local maximum; the cluster at the lower left is visibly larger than its osculating ellipse.}
		\label{fig:illustr}
	\end{figure}

	Figure~\ref{fig:illustr} illustrates a cluster, its osculating ellipsoid and the quantities involved.
	
	\begin{lemma}\label{lem:cap}
		Let $A$ be a positive definite $N\times N$ matrix and $h>0$. Then
		\[
		\Leb\{t:\tfrac12t^\top At\le h\}=\frac{\omega_N(2h)^{N/2}}{\sqrt{\det A}},\qquad
		\int_{\{\frac12t^\top At\le h\}}\Big(h-\tfrac12t^\top At\Big)dt=\frac{\omega_N(2h)^{N/2+1}}{(N+2)\sqrt{\det A}}.
		\]
	\end{lemma}
	
	\begin{proof}
		Substituting $w=A^{1/2}t$ gives $dt=(\det A)^{-1/2}dw$ and transforms the region into the ball of radius $\sqrt{2h}$. Its volume is $\omega_N(2h)^{N/2}$, and since $\int_{\|w\|\le{R}}\|w\|^2dw=N\omega_N{R}^{N+2}/(N+2)$,
		\[
		\int_{\|w\|^2\le2h}\Big(h-\frac{\|w\|^2}2\Big)dw=\omega_N(2h)^{N/2}\Big(h-\frac{N\,h}{N+2}\Big)=\frac{\omega_N(2h)^{N/2+1}}{N+2}.\qedhere
		\]
	\end{proof}

	Applying Lemma~\ref{lem:cap} with $A=-\nabla^2X(t_0)$ and $h=X(t_0)-u$ we define the \emph{approximate extent} and \emph{approximate mass}
	\begin{align}
		\St_u(t_0)&=\frac{\omega_N\big(2(X(t_0)-u)\big)^{N/2}}{\sqrt{|\nabla^2X(t_0)|}}=\frac{\big(2\pi(X(t_0)-u)\big)^{N/2}}{\Gamma(\frac N2+1)\sqrt{|\nabla^2X(t_0)|}},\label{eq:St}\\
		\Mt_u(t_0)&=\frac{\omega_N\big(2(X(t_0)-u)\big)^{N/2+1}}{(N+2)\sqrt{|\nabla^2X(t_0)|}}=\frac{2\,(X(t_0)-u)}{N+2}\,\St_u(t_0).\label{eq:Mt}
	\end{align}
	In one dimension ($\omega_1=2$) the formulas read $\St_u=2\sqrt{2(X(t_0)-u)/|X''(t_0)|}$ and $\Mt_u=\frac{4\sqrt2}{3}(X(t_0)-u)^{3/2}/\sqrt{|X''(t_0)|}$.
	
	\subsection{Kac--Rice representation}
	
	Write
	\[
	F_u(s)=\Pu\big(\St_u(t_0)>s\big),\qquad G_u(m)=\Pu\big(\Mt_u(t_0)>m\big),\qquad s,m>0,
	\]
	for the peak-conditional tail functions of the approximate extent and mass. By Proposition~\ref{prop:palm}, $F_u(s)$ is the limit of the probability that the cluster of a local maximum in a small neighbourhood of $t_0$ has approximate extent exceeding $s$, given that such a local maximum above $u$ exists.
	
	\begin{theorem}\label{thm:KR}
		Let Assumptions~\ref{ass:basic} and \ref{ass:smooth} hold, fix $t_0\in T$, and let $\La=\La(t_0)$, $\xi\sim \N(0,1)$ and $\De\sim \N(0,\Sigma_\De(t_0))$ independent (Lemma~\ref{lem:hessian}). Define
		\[
		D(x,\De)=\det(x\La-\De)\,\one\{x\La-\De\succ0\}.
		\]
		Then for all $s,m>0$,
		\begin{align}
			F_u(s)&=\frac{\E\Big[D(\xi,\De)\,\one\{\xi>u\}\,\one\big\{\omega_N(2(\xi-u))^{N/2}>s\,D(\xi,\De)^{1/2}\big\}\Big]}{\E\big[D(\xi,\De)\,\one\{\xi>u\}\big]},\label{eq:KRS}\\
			G_u(m)&=\frac{\E\Big[D(\xi,\De)\,\one\{\xi>u\}\,\one\big\{\omega_N(2(\xi-u))^{N/2+1}>(N+2)\,m\,D(\xi,\De)^{1/2}\big\}\Big]}{\E\big[D(\xi,\De)\,\one\{\xi>u\}\big]}.\label{eq:KRM}
		\end{align}
		Equivalently, with $\Det=\La^{-1/2}\De\La^{-1/2}$, one may replace $D(\xi,\De)$ by $|\La|\det(\xi I_N-\Det)\one\{\xi I_N-\Det\succ0\}$; the factor $|\La|$ cancels in the ratio and enters only through the scaling $\St_u\propto|\La|^{-1/2}$, $\Mt_u\propto|\La|^{-1/2}$.
	\end{theorem}
	
	\begin{proof}
		Under the regression law given $\nabla X(t_0)=0$, $X(t_0)\sim \N(0,1)$ because $X(t_0)$ and $\nabla X(t_0)$ are uncorrelated, and by Lemma~\ref{lem:hessian} the pair $(X(t_0),\nabla^2X(t_0))$ has the law of $(\xi,-\xi\La+\De)$. Hence $|\nabla^2X(t_0)|\one\{\nabla^2X(t_0)\prec0\}$ has the law of $D(\xi,\De)$, and $\St_u(t_0)>s$ is equivalent to $\omega_N(2(\xi-u))^{N/2}>s\,D(\xi,\De)^{1/2}$ on $\{\xi>u,\ D>0\}$. Inserting $\Upsilon=\one\{\St_u(t_0)>s\}$ in \eqref{eq:palm} gives \eqref{eq:KRS}; \eqref{eq:KRM} is identical. Finally $\det(x\La-\De)=|\La|\det(xI_N-\Det)$ and $x\La-\De\succ0$ if and only if $xI_N-\Det\succ0$.
	\end{proof}

	Theorem~\ref{thm:KR} reduces the problem to the joint law of a standard normal height and an independent Gaussian matrix, weighted by the Kac--Rice factor $|\nabla^2X(t_0)|$. The same argument gives the joint peak-conditional law of the height and the approximate extent or mass; for example $\Pu(X(t_0)>u+v,\,\St_u(t_0)>s)$ is obtained by replacing $\one\{\xi>u\}$ by $\one\{\xi>u+v\}$ in the numerator of \eqref{eq:KRS}. Such joint laws are the basis of tests combining height and extent \citep{Poline1997}. Note that $\Pu(X(t_0)>u+v)$ is the height distribution of local maxima of Cheng and Schwartzman~\citep{Cheng2015} conditioned on exceeding $u$.
	
	The expectations in \eqref{eq:KRS}--\eqref{eq:KRM} are low-dimensional and can be evaluated by deterministic quadrature in special cases (Section~\ref{sec:explicit}) or, in general, by the following importance sampling scheme, which we use for all two- and three-dimensional computations below.
	
	\begin{algorithm}[h]
		\caption{Monte Carlo evaluation of Theorem~\ref{thm:KR}}\label{alg:KR}
		\begin{algorithmic}[1]
			\Require level $u$; $\La$; a sampler for $\Det$; sample size $n$
			\For{$i=1,\dots,n$}
			\State draw $\xi_i\sim \N(0,1)$ conditioned on $\xi_i>u$ (by inverting the tail function: $\xi_i=\Psi^{-1}(\mathsf u_i\Psi(u))$, $\mathsf u_i\sim\mathrm{Unif}(0,1)$)
			\State draw $\Det_i$; compute the eigenvalues $\varpi_{i1},\dots,\varpi_{iN}$ of $\xi_iI_N-\Det_i$
			\If{$\min_k\varpi_{ik}\le0$} \State $w_i\gets0$ and skip to the next draw \EndIf
			\State $w_i\gets\prod_k\varpi_{ik}$;\quad $\St_i\gets\omega_N(2(\xi_i-u))^{N/2}\big/\big(|\La|^{1/2}\prod_k\varpi_{ik}^{1/2}\big)$;\quad $\Mt_i\gets\frac{2(\xi_i-u)}{N+2}\St_i$
			\EndFor
			\State \Return $\widehat F_u(s)=\sum_iw_i\one\{\St_i>s\}/\sum_iw_i$ and $\widehat G_u(m)=\sum_iw_i\one\{\Mt_i>m\}/\sum_iw_i$
		\end{algorithmic}
	\end{algorithm}
	
	\subsection{Asymptotic equivalence and asymptotic distributions}\label{sec:asydist}
	
	The quadratic approximation is justified asymptotically: under the Palm distribution the overshoot $X(t_0)-u$ is of order $u^{-1}$ and the Hessian of order $u$, so the cluster has diameter of order $u^{-1}$, a scale on which the Taylor remainder beyond second order is negligible. The next theorem makes this precise for the \emph{true} extent and mass \eqref{eq:SM}; combined with Theorem~\ref{thm:KR}, it identifies their asymptotic distributions (Theorem~\ref{thm:asydist}).
	
	\begin{theorem}\label{thm:equiv}
		Let Assumptions~\ref{ass:basic} and \ref{ass:smooth} hold and fix $t_0\in T$. Let $\La=\La(t_0)$ and $\De=\nabla^2X(t_0)+X(t_0)\La$. As $u\to\infty$:
		\begin{enumerate}[label=(\roman*),leftmargin=2em]
			\item under $\Pu$, the pair $\big(u(X(t_0)-u),\,\De\big)$ converges in total variation to $\mathrm{Exp}(1)\otimes \N(0,\Sigma_\De(t_0))$;
			\item under $\Pu$, for every $\eta'\in(0,\eta)$, with $\eta$ as in Assumption~\ref{ass:smooth},
			\[
			\frac{S_u(t_0)}{\St_u(t_0)}=1+O_{P}(u^{-\eta'}),\qquad\frac{M_u(t_0)}{\Mt_u(t_0)}=1+O_{P}(u^{-\eta'});
			\]
			if the sample paths of $X$ are of class $C^3$, the same holds with $u^{-\eta'}$ replaced by $u^{-1}$.
		\end{enumerate}
	\end{theorem}
	
	\begin{proof}
		The idea is to sandwich $C_u(t_0)$ between two concentric ellipsoids: on a small ball around $t_0$ the Taylor remainder of order $2+\eta'$ is dominated by a fraction $\nu$ of the quadratic term, and since the field lies below $u$ on the boundary sphere of the ball, the cluster cannot leave it. No stationarity is needed.
		
		\emph{(i)} By Theorem~\ref{thm:KR}, under $\Pu$ the pair $(X(t_0),\De)$ has a density proportional to $D(x,\mathbf d)\phi(x)p_\De(\mathbf d)$ for $x>u$, where $p_\De$ is the $\N(0,\Sigma_\De)$ density. Put $y=u(x-u)$. The density of $(y,\De)$ is proportional to
		\begin{align*}
			p_u(y,\mathbf d)={}&|\La|^{-1}\det\big((1+y/u^2)\La-\mathbf d/u\big)\,\one\big\{(1+y/u^2)\La-\mathbf d/u\succ0\big\}\\
			&\times e^{-y-y^2/(2u^2)}\,p_\De(\mathbf d),\qquad y>0,
		\end{align*}
		because $D(u+y/u,\mathbf d)=u^N\det((1+y/u^2)\La-\mathbf d/u)\one\{\cdots\}$ and $\phi(u+y/u)/\phi(u)=e^{-y-y^2/(2u^2)}$. As $u\to\infty$, $p_u(y,\mathbf d)\to e^{-y}p_\De(\mathbf d)$ pointwise, and for $u\ge1$, $p_u(y,\mathbf d)\le|\La|^{-1}(\|\La\|(1+y)+\|\mathbf d\|)^Ne^{-y}p_\De(\mathbf d)$, which is integrable. By dominated convergence $\int p_u\to1$, and by Scheff\'e's lemma the normalized densities converge in $L^1$, i.e.\ in total variation.
		
		\emph{(ii)} Fix ${R_0}>0$ with $\overline{B(t_0,{R_0})}\subset T$, and fix $\eta'\in(0,\eta)$. Under the regression law given $\nabla X(t_0)=0$, write, for $\|t\|\le{R_0}$,
		\[
		X(t_0+t)=a(t)X(t_0)+\sum_{i\le j}b_{ij}(t)X_{ij}(t_0)+X^\circ(t),
		\]
		where $a,b_{ij}$ are the (deterministic) regression coefficients and $X^\circ$ is a centred Gaussian field independent of $(X(t_0),\nabla^2X(t_0))$. The coefficients are linear combinations of covariances between $X(t_0+t)$ and $(X(t_0),\nabla X(t_0),\nabla^2X(t_0))$. By Assumption~\ref{ass:smooth} and the Cauchy--Schwarz inequality, their second derivatives are H\"older continuous of order $\eta$ on $\overline{B(0,{R_0})}$, and the second derivatives of $X^\circ$ satisfy the mean-square H\"older condition of order $\eta$. Hence, as in Section~\ref{sec:prelim}, $\nabla^2X^\circ$ is a.s.\ H\"older continuous of order $\eta'$ on $\overline{B(0,{R_0})}$, and its H\"older seminorm $\Theta^\circ$ of order $\eta'$ is an a.s.\ finite variable whose law does not depend on $u$. Since $\Pu$ reweights the regression law by a function of $(X(t_0),\nabla^2X(t_0))$, under $\Pu$ the field $X^\circ$ keeps its law and its independence. Therefore the H\"older seminorm of order $\eta'$ of $\nabla^2X$ on $\overline{B(t_0,{R_0})}$ satisfies
		\[
		\Theta:=\sup_{\|s\|,\|s'\|\le{R_0},\ s\ne s'}\frac{\|\nabla^2X(t_0+s)-\nabla^2X(t_0+s')\|}{\|s-s'\|^{\eta'}}\le c_0\big(|X(t_0)|+\|\nabla^2X(t_0)\|\big)+\Theta^\circ,
		\]
		with $c_0<\infty$. By (i), $X(t_0)/u\to1$ and $\nabla^2X(t_0)/u\to-\La$ in $\Pu$-probability, so $\Theta=O_P(u)$, and the smallest eigenvalue $\varpi_{\min}$ of $-\nabla^2X(t_0)$ satisfies $\varpi_{\min}/u\to\la_{\min}(\La)>0$.
		
		Let $h=X(t_0)-u$ and $\mathcal Q(t)=-\frac12t^\top\nabla^2X(t_0)t\ge\frac12\varpi_{\min}\|t\|^2$. Since $\nabla X(t_0)=0$, Taylor's formula with integral remainder gives
		\[
		X(t_0+t)-X(t_0)+\mathcal Q(t)=\int_0^1(1-w)\,t^\top\big(\nabla^2X(t_0+wt)-\nabla^2X(t_0)\big)t\,dw,
		\]
		so that $|X(t_0+t)-X(t_0)+\mathcal Q(t)|\le\frac12\Theta\|t\|^{2+\eta'}$ for $\|t\|\le{R_0}$. Fix $\nu\in(0,\frac12]$ and let ${R_*}=\min\{{R_0},(\nu\varpi_{\min}/\Theta)^{1/\eta'}\}$. For $\|t\|\le{R_*}$ we have $\frac12\Theta\|t\|^{2+\eta'}\le\frac12\nu\varpi_{\min}\|t\|^2\le\nu\mathcal Q(t)$, hence
		\begin{equation}\label{eq:sandwich}
			X(t_0)-(1+\nu)\mathcal Q(t)\le X(t_0+t)\le X(t_0)-(1-\nu)\mathcal Q(t),\qquad\|t\|\le{R_*}.
		\end{equation}
		Let $\mathcal E^\pm=\{t:\mathcal Q(t)\le h/(1\mp\nu)\}$ and $R_+=\sqrt{2h/((1-\nu)\varpi_{\min})}$, so that $\mathcal E^-\subset\mathcal E^+\subset\overline{B(0,R_+)}$. We claim that on the event $\Omega_\nu=\{R_+<{R_*}\}$,
		\begin{equation}\label{eq:inclusion}
			t_0+\mathcal E^-\subset C_u(t_0)\subset t_0+\mathcal E^+.
		\end{equation}
		On the sphere $\|t\|={R_*}$ we have $\mathcal Q(t)\ge\frac12\varpi_{\min}{R_*}^2>h/(1-\nu)$, so by \eqref{eq:sandwich} $X(t_0+t)<X(t_0)-h=u$. A connected subset of $\{t\in T:X(t)\ge u\}$ containing $t_0$ and a point outside the open ball $B(t_0,{R_*})$ would intersect its boundary sphere; hence $C_u(t_0)\subset B(t_0,{R_*})$, and for $t_0+t\in C_u(t_0)$, \eqref{eq:sandwich} gives $u\le X(t_0)-(1-\nu)\mathcal Q(t)$, i.e.\ $t\in\mathcal E^+$. Conversely, for $t\in\mathcal E^-$ (so $\|t\|<{R_*}$), \eqref{eq:sandwich} gives $X(t_0+t)\ge X(t_0)-(1+\nu)\mathcal Q(t)\ge u$; since $t_0+\mathcal E^-$ is convex, hence connected, and contains $t_0$, it lies in $C_u(t_0)$. This proves \eqref{eq:inclusion}.
		
		By Lemma~\ref{lem:cap}, $\Leb(\mathcal E^\pm)=(1\mp\nu)^{-N/2}\St_u(t_0)$, so on $\Omega_\nu$, $(1+\nu)^{-N/2}\le S_u(t_0)/\St_u(t_0)\le(1-\nu)^{-N/2}$. For the mass, on $\Omega_\nu$ we have $0\le X(t_0+t)-u\le h-(1-\nu)\mathcal Q(t)$ on $C_u(t_0)-t_0\subset\mathcal E^+$ and $X(t_0+t)-u\ge h-(1+\nu)\mathcal Q(t)\ge0$ on $\mathcal E^-$; applying Lemma~\ref{lem:cap} with $A=-(1\mp\nu)\nabla^2X(t_0)$ yields $(1+\nu)^{-N/2}\le M_u(t_0)/\Mt_u(t_0)\le(1-\nu)^{-N/2}$.
		
		It remains to choose $\nu=\nu_u=Ku^{-\eta'}$. By (i), $uR_+=\{2uh/((1-\nu)\varpi_{\min}/u)\}^{1/2}=O_P(1)$, while $u(\nu_u\varpi_{\min}/\Theta)^{1/\eta'}=\{K(\varpi_{\min}/u)/(\Theta/u)\}^{1/\eta'}$ with $\varpi_{\min}/u\to\la_{\min}(\La)$ and $\Theta/u=O_P(1)$. Given $\alpha\in(0,1)$ we can therefore choose $K$ so that $\Pu(\Omega_{\nu_u}^c)<\alpha$ for all large $u$. On $\Omega_{\nu_u}$ both ratios lie in $[(1+Ku^{-\eta'})^{-N/2},(1-Ku^{-\eta'})^{-N/2}]$, which proves (ii). If the sample paths are of class $C^3$, the same argument with $\Theta$ replaced by $\sup_{\|t\|\le{R_0}}\|\nabla^3X(t_0+t)\|=O_P(u)$, and with the remainder bound $\Theta\|t\|^3/6$, gives the rate $u^{-1}$.
	\end{proof}

	\begin{theorem}[Asymptotic distributions of the extent and mass]\label{thm:asydist}
		Let Assumptions~\ref{ass:basic} and \ref{ass:smooth} hold and fix $t_0\in T$. Then, with $F_u$ and $G_u$ the Kac--Rice laws \eqref{eq:KRS}--\eqref{eq:KRM} of Theorem~\ref{thm:KR}, as $u\to\infty$,
		\begin{equation}\label{eq:asydist}
			\sup_{s>0}\big|\Pu\big(S_u(t_0)>s\big)-F_u(s)\big|\to0,\qquad\sup_{m>0}\big|\Pu\big(M_u(t_0)>m\big)-G_u(m)\big|\to0 .
		\end{equation}
		If, in addition, the sample paths of $X$ are of class $C^4$, both suprema are $O(u^{-2+\delta})$ for every $\delta>0$.
	\end{theorem}
	
	\begin{proof}
		With $y=u(X(t_0)-u)$, \eqref{eq:St} and Lemma~\ref{lem:hessian} give $u^N\St_u(t_0)=\omega_N(2y)^{N/2}\det\big((1+y/u^2)\La-\De/u\big)^{-1/2}$. By Theorem~\ref{thm:equiv}(i), $(y,\De/u)\dto(E,0)$ with $E\sim\mathrm{Exp}(1)$, and the maps $(y,A)\mapsto\omega_N(2y)^{N/2}\det((1+y/u^2)\La-A)^{-1/2}$ converge to $(y,A)\mapsto\omega_N(2y)^{N/2}\det(\La-A)^{-1/2}$ uniformly on compact subsets of $[0,\infty)\times\{A:\|A\|<\la_{\min}(\La)/2\}$. The extended continuous mapping theorem gives $u^N\St_u(t_0)\dto\omega_N2^{N/2}|\La|^{-1/2}E^{N/2}$, and Theorem~\ref{thm:equiv}(ii) and Slutsky's lemma give the same limit for $u^NS_u(t_0)$. The limit has a continuous distribution function, so by P\'olya's theorem both distribution functions converge to it uniformly; hence
		\[
		\sup_{s>0}\big|\Pu(S_u>s)-F_u(s)\big|=\sup_{s'>0}\big|\Pu(u^NS_u>s')-\Pu(u^N\St_u>s')\big|\to0 .
		\]
		The mass is handled identically, with $u^{N+1}\Mt_u(t_0)$ and $u^{N+1}M_u(t_0)$. The rate for $C^4$ sample paths is Theorem~\ref{thm:true}(i).
	\end{proof}

	Theorems~\ref{thm:KR}, \ref{thm:equiv} and \ref{thm:asydist} are the main first-order results of the paper. Theorem~\ref{thm:KR} gives, for every field and every level, the exact peak-conditional laws $F_u$ and $G_u$ of the osculating extent and mass as low-dimensional Gaussian expectations. Theorem~\ref{thm:equiv} shows that the osculating and true statistics are asymptotically equivalent, and Theorem~\ref{thm:asydist} combines the two: $F_u$ and $G_u$ are the asymptotic distributions of the true extent and mass. Unlike the Weibull limit laws of Theorem~\ref{thm:limit} below, which depend on the field only through $\La(t_0)$, the laws $F_u$ and $G_u$ retain at every finite level the exact law of the overshoot, the dependence of the curvature on the height, and the Hessian fluctuation $\De$ with its covariance $\Sigma_\De(t_0)$. They are therefore the laws used in practice. Section~\ref{sec:explicit} evaluates them in closed or semi-closed form for processes on the line and for isotropic, stationary and nonstationary fields, Algorithm~\ref{alg:KR} computes them in general, and Section~\ref{sec:rates} quantifies their accuracy and compares them with the Weibull limit laws. The Slepian refinement of Section~\ref{sec:slepian} improves them further, to third order.

	\subsection{Localization}\label{sec:local}
	
	The next result shows that, given a high peak, the field is concave around the peak and the cluster is a single convex ``cap'', outside an event whose probability is exponentially small in $u^2$. It removes, up to such an event, the possibility that the cluster contains other local maxima, which makes precise the correspondence between clusters and peaks (Section~\ref{sec:clusters}) that motivates conditioning on a peak, and it is the starting point of the second-order analysis of Section~\ref{sec:rates}. Nosko~\citep{Nosko1990} studied high-level excursions of homogeneous fields through their convexity; Theorem~\ref{thm:local} gives an explicit exponential bound on the exceptional probability, in a local and possibly nonstationary setting and without ergodicity or mixing assumptions.
	
	\begin{theorem}[Localization]\label{thm:local}
		Let Assumptions~\ref{ass:basic} and \ref{ass:smooth} hold and fix $t_0\in T$. There exist ${R_1}>0$ and $c>0$ such that, as $u\to\infty$, the event
		\[
		\mathcal L_u=\Big\{\nabla^2X(t_0+t)\prec0\ \text{for all }\|t\|\le2{R_1},\quad X(t_0+t)<u\ \text{for all }{R_1}\le\|t\|\le2{R_1}\Big\}
		\]
		satisfies $\Pu(\mathcal L_u^c)=O(e^{-cu^2})$. On $\mathcal L_u$, the cluster $C_u(t_0)$ is a convex subset of $B(t_0,{R_1})$, $t_0$ is the only local maximum of $X$ in $C_u(t_0)$, and every ray from $t_0$ meets $\partial C_u(t_0)$ exactly once. In particular
		\[
		\Pu\big(C_u(t_0)\text{ contains a local maximum other than }t_0\big)=O(e^{-cu^2}).
		\]
	\end{theorem}
	
	\begin{proof}
		Choose ${R_1}>0$ with $\overline{B(t_0,2{R_1})}\subset T$, write $r(t,t')=\E[X(t)X(t')]$, $\La=\La(t_0)$, $\De=\nabla^2X(t_0)+X(t_0)\La$, and let $\la_{\min}>0$ be the smallest eigenvalue of $\La$.
		
		\emph{Slepian decomposition.} Under the regression law given $\nabla X(t_0)=0$, Gaussian regression on $(X(t_0),\De)$ gives, for $\|t\|\le2{R_1}$,
		\begin{equation}\label{eq:slepdec}
			X(t_0+t)=X(t_0)\,r(t_0+t,t_0)+\mathbf B(t)[\De]+X^\circ(t),
		\end{equation}
		where $\mathbf B(t)$ is a deterministic linear map and $X^\circ$ is a centred Gaussian field independent of $(X(t_0),\De)$. The coefficient of $X(t_0)$ is identified by conditioning on $X(t_0)=x$ alone: since $\E[\nabla X(t_0)\mid X(t_0)]=0$ and, by Lemma~\ref{lem:hessian}, $\De$ is centred and independent of $X(t_0)$, we have $\E[X(t_0+t)\mid X(t_0)=x,\nabla X(t_0)=0]=\E[X(t_0+t)\mid X(t_0)=x]=x\,r(t_0+t,t_0)$. By Assumption~\ref{ass:smooth}, $r(t_0+\cdot,t_0)$ and $\mathbf B(\cdot)$ have continuous second derivatives, so $X^\circ$ has $C^2$ paths. The measure $\Pu$ reweights the regression law by a function of $(X(t_0),\De)$; hence under $\Pu$ the field $X^\circ$ keeps its law and its independence of $(X(t_0),\De)$.
		
		\emph{Concavity.} Since $\nabla_t^2r(t_0+t,t_0)|_{t=0}=\E[\nabla^2X(t_0)X(t_0)]=-\La$, we may decrease ${R_1}$ so that $\nabla^2_tr(t_0+t,t_0)\preceq-\frac12\La$ for $\|t\|\le2{R_1}$. With $K_2=\sup_{\|t\|\le2{R_1}}\|\nabla^2\mathbf B(t)\|$ and $\Theta_2=\sup_{\|t\|\le2{R_1}}\|\nabla^2X^\circ(t)\|$, \eqref{eq:slepdec} gives, on $\{X(t_0)>u\}$,
		\[
		\nabla^2X(t_0+t)\preceq\Big(-\frac{u\la_{\min}}2+K_2\|\De\|+\Theta_2\Big)I_N,\qquad\|t\|\le2{R_1} .
		\]
		\emph{The annulus.} Since $r(t_0,t_0)=1$ and $\nabla_tr(t_0+t,t_0)|_{t=0}=\E[\nabla X(t_0)X(t_0)]=0$, Taylor's formula gives $r(t_0+t,t_0)\le1-\frac{\la_{\min}}4\|t\|^2$ for $\|t\|\le2{R_1}$, so $r(t_0+t,t_0)\le r_*:=1-\frac14\la_{\min}{R_1}^2<1$ on the annulus ${R_1}\le\|t\|\le2{R_1}$. Let $K_0=\sup\|\mathbf B(t)\|$ and $\Theta_0=\sup|X^\circ(t)|$ over $\|t\|\le2{R_1}$, and fix $\nu>0$ with $(1+\nu)r_*\le\frac12(1+r_*)$. On the event
		\[
		\mathcal U_u=\Big\{X(t_0)\le(1+\nu)u,\ \ K_0\|\De\|+\Theta_0<\tfrac14(1-r_*)u,\ \ K_2\|\De\|+\Theta_2<\tfrac14\la_{\min}u\Big\}
		\]
		we have $\nabla^2X(t_0+t)\prec0$ for $\|t\|\le2{R_1}$, and $X(t_0+t)\le(1+\nu)ur_*+\frac14(1-r_*)u<u$ on the annulus; that is, $\mathcal U_u\subset \mathcal L_u$.
		
		\emph{Probability bounds.} By the proof of Theorem~\ref{thm:equiv}(i), under $\Pu$ the pair $(X(t_0),\De)$ has density $\mathcal Z_u^{-1}D(x,\mathbf d)\phi(x)p_\De(\mathbf d)$ on $\{x>u\}$ with $\mathcal Z_u\ge c_1u^{N-1}\phi(u)$ for large $u$ and $D(x,\mathbf d)\le(\|\La\|x+\|\mathbf d\|)^N$. Since $p_\De$ is a nondegenerate Gaussian density on its support, it follows that $\Pu(X(t_0)>(1+\nu)u)+\Pu(\|\De\|>\epsilon u)=O(e^{-c_2u^2})$ for every fixed $\epsilon>0$. The variables $\Theta_0$ and $\Theta_2$ are suprema of finitely many centred Gaussian fields with continuous paths on a compact set, independent of $(X(t_0),\De)$ under $\Pu$, so by the Borell--TIS inequality \citep[Section 2.1]{Adler2007} $\P(\Theta_0+\Theta_2>\epsilon u)=O(e^{-c_3u^2})$. Hence $\Pu(\mathcal L_u^c)\le\Pu(\mathcal U_u^c)=O(e^{-cu^2})$.
		
		\emph{Geometry on $\mathcal L_u$.} On $\mathcal L_u$ the function $X$ is strictly concave on the convex set $B(t_0,2{R_1})$, so $L=\{t\in B(t_0,2{R_1}):X(t)\ge u\}$ is convex and, since $X<u$ on the annulus, $L\subset B(t_0,{R_1})$. Because $X<u$ on the sphere $\|t-t_0\|={R_1}$, the connected set $C_u(t_0)$ cannot leave $B(t_0,{R_1})$, so $C_u(t_0)\subset L$; conversely $L$ is connected and contains $t_0$, so $L\subset C_u(t_0)$. Thus $C_u(t_0)=L$ is convex. A strictly concave function has at most one critical point, so $t_0$ is the only local maximum in $C_u(t_0)$. Finally, along a ray $r\mapsto X(t_0+r\theta)$ is strictly concave with zero derivative at $r=0$, hence strictly decreasing on $(0,2{R_1})$, and it is below $u$ at $r={R_1}$; it therefore crosses $u$ exactly once.
	\end{proof}
	
	\subsection{Weibull limit laws}
	
	After rescaling, the Kac--Rice laws of Theorem~\ref{thm:asydist} converge to explicit laws that depend on the field only through $\La(t_0)$.
	
	\begin{theorem}[Weibull limit laws]\label{thm:limit}
		Under the assumptions of Theorem~\ref{thm:equiv}, let $E\sim\mathrm{Exp}(1)$. Under $\Pu$, as $u\to\infty$,
		\[
		u^NS_u(t_0)\dto\frac{\omega_N2^{N/2}}{|\La|^{1/2}}E^{N/2},\qquad u^{N+1}M_u(t_0)\dto\frac{\omega_N2^{N/2+1}}{(N+2)|\La|^{1/2}}E^{N/2+1},
		\]
		and the same limits hold for $\St_u(t_0)$ and $\Mt_u(t_0)$. Consequently, uniformly in $s,m>0$,
		\begin{align}
			\Pu\big(S_u(t_0)>s\big)&=\exp\Big(-\frac{u^2|\La|^{1/N}s^{2/N}}{2\,\omega_N^{2/N}}\Big)+o(1),\label{eq:limS}\\
			\Pu\big(M_u(t_0)>m\big)&=\exp\Big(-\Big[\frac{(N+2)\,u^{N+1}|\La|^{1/2}\,m}{\omega_N2^{N/2+1}}\Big]^{2/(N+2)}\Big)+o(1).\label{eq:limM}
		\end{align}
	\end{theorem}
	
	\begin{proof}
		The convergence of $u^N\St_u(t_0)$ and $u^NS_u(t_0)$ to $\omega_N2^{N/2}|\La|^{-1/2}E^{N/2}$ was shown in the proof of Theorem~\ref{thm:asydist}, and the mass is handled identically. The limit laws are continuous, so by P\'olya's theorem the distribution functions converge uniformly. Since $\sup_{s>0}|\Pu(S_u>s)-\bar F(u^Ns)|=\sup_{s'>0}|\Pu(u^NS_u>s')-\bar F(s')|$, where $\bar F(s')=\P(\omega_N2^{N/2}|\La|^{-1/2}E^{N/2}>s')=\exp\{-(s'|\La|^{1/2}/(\omega_N2^{N/2}))^{2/N}\}$, we obtain \eqref{eq:limS}. The proof of \eqref{eq:limM} is the same.
	\end{proof}

	\begin{remark}[Weibull limit laws]\label{rem:weibull}
		A random variable $W>0$ has the Weibull distribution with shape $a>0$ and scale $b>0$, written $W\sim\mathrm{Weibull}(a,b)$, if $\P(W>w)=\exp\{-(w/b)^a\}$ for $w>0$. If $E\sim\mathrm{Exp}(1)$, then $\P(bE^{1/a}>w)=\P(E>(w/b)^a)=\exp\{-(w/b)^a\}$, so $bE^{1/a}\sim\mathrm{Weibull}(a,b)$. Theorem~\ref{thm:limit} therefore states that, under $\Pu$, the extent and the mass are asymptotically Weibull distributed:
		\[
		S_u(t_0)\approx\mathrm{Weibull}\Big(\frac2N,\ \frac{\omega_N2^{N/2}}{|\La|^{1/2}\,u^N}\Big),\qquad
		M_u(t_0)\approx\mathrm{Weibull}\Big(\frac2{N+2},\ \frac{\omega_N2^{N/2+1}}{(N+2)\,|\La|^{1/2}\,u^{N+1}}\Big),
		\]
		We call these the \emph{Weibull limit laws}. The Weibull form comes from the geometry of a high peak. The scaled overshoot $u(X(t_0)-u)$ is asymptotically exponential (Theorem~\ref{thm:equiv}(i)), and the curvature at the peak is asymptotically deterministic, $-\nabla^2X(t_0)\approx u\La$. By Lemma~\ref{lem:cap}, a paraboloid cap of height $h$ has volume proportional to $h^{N/2}$ and mass proportional to $h^{N/2+1}$, so the extent and the mass are, asymptotically, powers $E^{N/2}$ and $E^{N/2+1}$ of an exponential variable, that is, Weibull with shapes $2/N$ and $2/(N+2)$. The shapes depend only on the dimension, and the scales only on the local roughness $\La(t_0)$ and the level $u$. For $N=1$ the extent law is the Rayleigh law (shape $2$), and for $N=2$ it is the exponential law (shape $1$); these are the classical results discussed in Remark~\ref{rem:classical}. Since a Weibull law with shape smaller than one has a heavier tail than the exponential law, the extent has heavier than exponential tails for $N\ge3$, and the mass has them in every dimension. The transformation $w\mapsto(w/b)^a$ maps $\mathrm{Weibull}(a,b)$ onto $\mathrm{Exp}(1)$; it is the standardization \eqref{eq:Vk} used in Section~\ref{sec:rates}.
	\end{remark}
	
	\begin{remark}[Relation to classical results]\label{rem:classical}
		For $N=1$, \eqref{eq:limS} reads $\Pu(S_u>\ell)\approx\exp(-\la_1u^2\ell^2/8)$ with $\la_1=\Var X'(t_0)$: the excursion length times $u$ is asymptotically Rayleigh, as found by Rice~\citep{Rice1958} and, via the Slepian model, by Kac and Slepian~\citep{Kac1959} and Belyaev and Nosko~\citep{Belyaev1969}. For $N=2$, \eqref{eq:limS} becomes the exponential law $\exp(-|\La|^{1/2}u^2s/(2\pi))$ of Nosko~\citep{Nosko1969} and Adler~\citep{Adler1981}. For general $N$, \eqref{eq:limS} can be written as $\exp(-\beta_0 s^{2/N})$, the Weibull law of Remark~\ref{rem:weibull}, with
		\[
		\beta_0=\frac{u^2|\La|^{1/N}\Gamma(\frac N2+1)^{2/N}}{2\pi}=\Big[\Gamma\big(\tfrac N2+1\big)\frac{u^N|\La|^{1/2}}{(2\pi)^{N/2}}\Big]^{2/N},
		\]
		which is the leading-order form of the cluster extent approximation of Friston et~al.~\citep{Friston1994}. Their constant $\beta_{\rm F}$ in $\exp(-\beta_{\rm F}s^{2/N})$, $\beta_{\rm F}=[\Gamma(\frac N2+1)\E[\#\text{clusters}]/\E[\Leb\{t:X(t)\ge u\}]]^{2/N}$, uses the ratio of the expected number of clusters to the expected excursion volume $\E[\Leb\{t:X(t)\ge u\}]$, both per unit volume, and at high levels
		\[
		\frac{\E[\#\text{clusters}]}{\E[\Leb\{t:X(t)\ge u\}]}\approx\frac{\rho^{\rm EC}_N(u)}{\Psi(u)}\sim\frac{u^N|\La|^{1/2}}{(2\pi)^{N/2}},
		\]
		with $\rho^{\rm EC}_N(u)=|\La|^{1/2}(2\pi)^{-(N+1)/2}He_{N-1}(u)e^{-u^2/2}$ the Euler characteristic density, where $He_n(x)=(-1)^ne^{x^2/2}\frac{d^n}{dx^n}e^{-x^2/2}$ is the (probabilists') Hermite polynomial of degree $n$. In particular, the mean of the limiting Weibull law of the extent is $(2\pi)^{N/2}u^{-N}|\La|^{-1/2}$. At a finite level, Friston et~al.\ use the ratio itself rather than its leading equivalent; the two scales differ at relative order $u^{-2}$, which is the order studied in Section~\ref{sec:rates}, and this finite-threshold approximation, which was obtained heuristically, is justified rigorously, with an explicit rate, as a consequence of our results in Corollary~\ref{cor:friston}.
		
		Theorem~\ref{thm:limit} extends these stationary first-order results in the following respects. (i) It holds for nonstationary fields, the limit depending only on the local roughness $\La(t_0)$. (ii) For the mass, Nosko~\citep{Nosko1987} obtained the joint limit law of the height, the base volume and the excess volume of a high excursion of a homogeneous field; \eqref{eq:limM} gives the mass limit for nonstationary fields. (iii) It concerns the cluster of a local maximum under the peak-conditional law, as in the Palm formulation of Nosko~\citep{Nosko1987} for homogeneous fields; Proposition~\ref{prop:palmcluster} identifies this law with conditioning on a local maximum at $t_0$ in the local, nonstationary setting, for fields with $C^3$ sample paths on bounded domains, and the convergence is uniform in $s$ and $m$. (iv) It comes with rates: the error is $O(u^{-2+\delta})$ for every $\delta>0$ for fields with $C^4$ sample paths (Theorem~\ref{thm:true}), and for stationary fields the leading $u^{-2}$ term is explicit (Corollary~\ref{cor:true}); it vanishes only in the cancellation cases of Remark~\ref{rem:cancel}.
	\end{remark}

	\section{Explicit formulas for Gaussian fields}\label{sec:explicit}
	
	Theorem~\ref{thm:KR} expresses the peak-conditional laws $F_u$ and $G_u$ of the osculating extent and mass through the joint law of the height and the Hessian fluctuation $\De$ at the peak. By Theorem~\ref{thm:asydist}, these laws are the asymptotic distributions of the true extent and mass, with error $O(u^{-2+\delta})$ for fields with $C^4$ sample paths, so their evaluation gives the distributions of the cluster extent and mass at high levels. This section evaluates these laws for four classes of Gaussian fields: processes on the real line, for which they are explicit (Section~\ref{sec:1D}); isotropic fields, for which they reduce to expectations over the GOI and GOE random matrix ensembles (Section~\ref{sec:iso}); stationary fields, through an affine reduction to the isotropic case and a trace approximation (Section~\ref{sec:stat}); and nonstationary fields, through a closed form at leading order (Section~\ref{sec:nonstat}). The corresponding Slepian profiles are given in Section~\ref{sec:slepexplicit}.
	
	\subsection{Gaussian processes on $\R$}\label{sec:1D}
	
	Let $N=1$. At $t_0$ write $\la_1=\Var X'(t_0)$, $\sigma^2=\Var(X''(t_0)\mid X(t_0),X'(t_0))>0$ and $\la_2=\sigma^2+\la_1^2$. If $X$ is stationary, $\la_2=\Var X''(t_0)$ and $\sigma^2=\la_2-\la_1^2$; for nonstationary processes the formulas below hold with these local parameters. By Lemma~\ref{lem:hessian}, $X''(t_0)\mid\{X(t_0)=x,X'(t_0)=0\}\sim \N(-\la_1x,\sigma^2)$. Define
	\begin{equation}\label{eq:D1}
		\mathcal J_u=\frac{\sqrt{\la_2}}{\sqrt{2\pi}}\,\Psi\Big(\frac{\sqrt{\la_2}\,u}{\sigma}\Big)+\la_1\phi(u)\,\Psi\Big(-\frac{\la_1u}{\sigma}\Big),
	\end{equation}
	the denominator of Theorem~\ref{thm:KR}; $\mathcal J_u/\mathcal J_{-\infty}$ is the classical height distribution of local maxima \citep{Cramer1967,Schwartzman2011}.
	
	\begin{proposition}[Extent]\label{prop:1Dext}
		For $a>0$ let $\sigma_a=\sqrt{\la_2-2a\la_1+a^2}=\sqrt{(a-\la_1)^2+\sigma^2}$ and
		\[
		I_u(a)=\frac{\sqrt{\la_2}}{\sqrt{2\pi}}\Psi\Big(\frac{\sqrt{\la_2}\,u}{\sigma}\Big)-\frac{\la_2-a\la_1}{\sigma_a}\,\phi\Big(\frac{au}{\sigma_a}\Big)\Psi\Big(\frac{(\la_2-a\la_1)u}{\sigma \sigma_a}\Big).
		\]
		Then $F_u(\ell)=I_u(8/\ell^2)/\mathcal J_u$ for $\ell>0$, i.e.
		\begin{equation}\label{eq:1Dtail}
			F_u(\ell)=\frac1{\mathcal J_u}\bigg[\frac{\sqrt{\la_2}}{\sqrt{2\pi}}\Psi\Big(\frac{\sqrt{\la_2}\,u}{\sigma}\Big)-\frac{\la_2\ell^2-8\la_1}{\sqrt{Q_\ell}}\,\phi\Big(\frac{8u}{\sqrt{Q_\ell}}\Big)\Psi\Big(\frac{(\la_2\ell^2-8\la_1)u}{\sigma\sqrt{Q_\ell}}\Big)\bigg],
		\end{equation}
		where $Q_\ell=\la_2\ell^4-16\la_1\ell^2+64$. The density $f^S_u=-F_u'$ is
		\begin{equation}\label{eq:1Ddens}
			f^S_u(\ell)=\frac{128\,\sigma^2\ell}{\mathcal J_u\,Q_\ell^{3/2}}\,\phi\Big(\frac{8u}{\sqrt{Q_\ell}}\Big)\Big[(1+z_\ell^2)\Psi(z_\ell)-z_\ell\phi(z_\ell)\Big],\qquad z_\ell=\frac{(\la_2\ell^2-8\la_1)u}{\sigma\sqrt{Q_\ell}}.
		\end{equation}
	\end{proposition}
	
	\begin{proof}
		For $N=1$, Theorem~\ref{thm:KR} involves $H=-\la_1\xi+\De\sim \N(-\la_1x,\sigma^2)$ given $\xi=x$, with $D=-H\one\{H<0\}$, and $\St_u>\ell$ if and only if $-H<a(x-u)$ with $a=8/\ell^2$. The truncated first moment of a Gaussian variable gives $\E[-H\one\{-b<H<0\}]=\psi(x,b)$, with $\psi$ as in Proposition~\ref{prop:1Dmass}. Hence the numerator of \eqref{eq:KRS} equals $I_u(a):=\int_u^\infty\psi(x,a(x-u))\phi(x)dx$. Write $z_0(x)=\la_1x/\sigma$ and $z_1(x)=((\la_1-a)x+au)/\sigma$. We use the identities, valid for constants $c,d$,
		\begin{align*}
			\int_u^\infty\phi(cx+d)\phi(x)dx&=\frac{1}{\sqrt{1+c^2}}\phi\Big(\frac{d}{\sqrt{1+c^2}}\Big)\Psi\Big(\sqrt{1+c^2}\,u+\frac{cd}{\sqrt{1+c^2}}\Big),\\
			\int_u^\infty\Phi(cx+d)\,x\phi(x)dx&=\Phi(cu+d)\phi(u)+c\int_u^\infty\phi(cx+d)\phi(x)dx,
		\end{align*}
		the second by integration by parts. Since $z_0(u)=z_1(u)$, the boundary terms cancel and
		\[
		I_u(a)=\frac{\la_1^2+\sigma^2}{\sigma}J_0-\frac{\la_1(\la_1-a)+\sigma^2}{\sigma}J_1=\frac{\la_2}{\sigma}J_0-\frac{\la_2-a\la_1}{\sigma}J_1,\qquad J_k=\int_u^\infty\phi(z_k(x))\phi(x)dx.
		\]
		For $J_0$ take $c=\la_1/\sigma$, $d=0$, so $1+c^2=\la_2/\sigma^2$; for $J_1$ take $c=(\la_1-a)/\sigma$, $d=au/\sigma$, so $1+c^2=\sigma_a^2/\sigma^2$ and $\sqrt{1+c^2}\,u+cd/\sqrt{1+c^2}=(\la_2-a\la_1)u/(\sigma \sigma_a)$. This gives the stated formula for $I_u(a)$; letting $a\to\infty$ gives $\mathcal J_u$, and $a=8/\ell^2$ gives \eqref{eq:1Dtail} with $\sigma_a=\sqrt{Q_\ell}/\ell^2$. For the density, differentiating under the integral, $\partial_a\psi(x,a(x-u))=a(x-u)^2\sigma^{-1}\phi(z_1(x))$, and completing the square in $\phi(z_1(x))\phi(x)$ gives
		\[
		I_u'(a)=\frac{a}{\sigma}\int_u^\infty(x-u)^2\phi(z_1(x))\phi(x)dx=\frac{a\sigma^2}{\sigma_a^3}\phi\Big(\frac{au}{\sigma_a}\Big)\big[(1+z^2)\Psi(z)-z\phi(z)\big],\quad z=\frac{(\la_2-a\la_1)u}{\sigma \sigma_a}.
		\]
		Since $f^S_u(\ell)=I_u'(a)\cdot(16/\ell^3)/\mathcal J_u$ with $a=8/\ell^2$, \eqref{eq:1Ddens} follows.
	\end{proof}

	The bracket in \eqref{eq:1Ddens} equals $\E[(\zeta-z_\ell)^2\one\{\zeta>z_\ell\}]$ for $\zeta\sim \N(0,1)$ and is therefore positive.
	
	\begin{proposition}[Mass]\label{prop:1Dmass}
		For $x\in\R$ and $b\ge0$ let
		\[
		\psi(x,b)=\la_1x\Big[\Phi\Big(\frac{\la_1x}{\sigma}\Big)-\Phi\Big(\frac{\la_1x-b}{\sigma}\Big)\Big]+\sigma\Big[\phi\Big(\frac{\la_1x}{\sigma}\Big)-\phi\Big(\frac{\la_1x-b}{\sigma}\Big)\Big].
		\]
		Then, for $m>0$,
		\begin{align}
			G_u(m)&=\frac1{\mathcal J_u}\int_u^\infty\psi\Big(x,\frac{32(x-u)^3}{9m^2}\Big)\phi(x)\,dx,\label{eq:1DGm}\\
			f^M_u(m)=-G_u'(m)&=\frac{2048}{81\sqrt{2\pi}\,\sigma\,\mathcal J_u\,m^5}\int_0^\infty w^6\exp\Big\{-\frac{\big(\la_1(w+u)-\frac{32w^3}{9m^2}\big)^2}{2\sigma^2}\Big\}\phi(w+u)\,dw.\label{eq:1Dgm}
		\end{align}
	\end{proposition}
	
	\begin{proof}
		For $N=1$, $\Mt_u>m$ if and only if $-H<b(x):=32(x-u)^3/(9m^2)$, so \eqref{eq:1DGm} follows as above. Since $\partial_b\psi(x,b)=b\,\sigma^{-1}\phi((\la_1x-b)/\sigma)$ and $\partial_mb=-2b/m$, we get $f^M_u(m)=\mathcal J_u^{-1}\int_u^\infty(2b(x)^2/m)\,\sigma^{-1}\phi((\la_1x-b(x))/\sigma)\phi(x)dx$, which is \eqref{eq:1Dgm} after substituting $w=x-u$.
	\end{proof}

	By Theorem~\ref{thm:asydist}, Propositions~\ref{prop:1Dext} and \ref{prop:1Dmass} give the asymptotic distributions of the length and the area of an excursion above a high level, for stationary processes and, with local parameters, for nonstationary ones.
	
	\begin{example}[Gaussian covariance]\label{ex:gauss1d}
		For $r(t)=\exp(-t^2/(4\gamma^2))$, the covariance of white noise smoothed by a Gaussian kernel with standard deviation $\gamma$, one has $\la_1=1/(2\gamma^2)$, $\la_2=3/(4\gamma^4)$ and $\sigma^2=1/(2\gamma^4)$. With $\gamma=1/2$, $r(t)=e^{-t^2}$, $\la_1=2$ and $\la_2=12$; this process is used in Section~\ref{sec:sim}.
	\end{example}
	
	\begin{example}[Cosine process: an exact benchmark]\label{ex:cosine}
		Let $X(t)=\xi\cos t+\xi'\sin t$ with $\xi,\xi'$ independent $\N(0,1)$, so $\la_1=\la_2=1$ and $\sigma=0$ (a degenerate case excluded by Assumption~\ref{ass:basic}, but Definition~\ref{def:palm} still applies). Conditionally on $X'(t_0)=0$, the path is $X(t_0)\cos(t-t_0)$ with $X(t_0)\sim \N(0,1)$, the Kac--Rice weight is $|X''(t_0)|=X(t_0)$, and hence under $\Pu$ the height has density proportional to $x\phi(x)$ on $(u,\infty)$. The cluster is $\{|t-t_0|\le\arccos(u/X(t_0))\}$, and for $u>0$ a direct computation gives the \emph{exact} law
		\[
		\Pu(S_u>\ell)=\exp\Big(-\frac{u^2}{2}\tan^2\frac{\ell}{2}\Big),\qquad0<\ell<\pi,
		\]
		whereas the osculating approximation ($\sigma\to0$ in \eqref{eq:1Dtail}) gives $F_u(\ell)=\exp(-\frac{u^2}2[(1-\ell^2/8)^{-2}-1])$ for $\ell<2\sqrt2$. Since $\tan^2(\ell/2)=\frac{\ell^2}4+\frac{\ell^4}{24}+O(\ell^6)$ while $(1-\ell^2/8)^{-2}-1=\frac{\ell^2}4+\frac{3\ell^4}{64}+O(\ell^6)$, both agree with the Rayleigh limit $\exp(-u^2\ell^2/8)$ to first order, and the osculating approximation slightly \emph{underestimates} the tail, by a relative amount that grows with $\ell$. This is the geometric bias observed in Section~\ref{sec:sim}: a cosine (or Gaussian) peak is flatter than its osculating parabola.
	\end{example}
	
	\subsection{Isotropic Gaussian fields}\label{sec:iso}
	
	Suppose $\Cov(X(t),X(t'))=\rho(\|t-t'\|^2)$ with $\rho(0)=1$. Then $\La=-2\rho'(0)I_N$, $\E[X_{ij}X_{kl}]=4\rho''(0)(\delta_{ij}\delta_{kl}+\delta_{ik}\delta_{jl}+\delta_{il}\delta_{jk})$, and we set $\kappa=-\rho'(0)/\sqrt{\rho''(0)}$. Nondegeneracy of $(X,\nabla^2X)$ is equivalent to $\kappa^2<(N+2)/N$, and $\kappa\le1$ whenever $\rho$ is a valid isotropic covariance on every $\R^N$ \citep{Cheng2018}.
	
	Following Cheng and Schwartzman~\citep{Cheng2018}, an $N\times N$ real symmetric Gaussian matrix $\mathbf M$ is said to be $\GOI(c)$, $c>-1/N$, if $\E\mathbf M_{ij}=0$ and $\E[\mathbf M_{ij}\mathbf M_{kl}]=\frac12(\delta_{ik}\delta_{jl}+\delta_{il}\delta_{jk})+c\,\delta_{ij}\delta_{kl}$. $\GOI(0)$ is the Gaussian orthogonal ensemble $\GOE_N$ (diagonal variance $1$, off-diagonal variance $1/2$). The ordered eigenvalues $\mu_1\le\dots\le\mu_N$ of $\GOI(c)$ have density
	\begin{equation}\label{eq:GOIdens}
		f_c(\mu)=\frac{1}{K_N\sqrt{1+Nc}}\exp\Big\{-\frac12\sum_{i=1}^N\mu_i^2+\frac{c}{2(1+Nc)}\Big(\sum_{i=1}^N\mu_i\Big)^2\Big\}\prod_{i<j}|\mu_i-\mu_j|\,\one\{\mu_1\le\dots\le\mu_N\},
	\end{equation}
	with $K_N=2^{N/2}\prod_{i=1}^N\Gamma(i/2)$; we write $\E_{\GOI(c)}$ for expectations with respect to \eqref{eq:GOIdens}.
	
	\begin{lemma}[\citep{Cheng2018}]\label{lem:GOI}
		If $X$ is isotropic with $\kappa^2<(N+2)/N$, then conditionally on $X(t_0)=x$ and $\nabla X(t_0)=0$,
		\[
		\nabla^2X(t_0)\overset{d}{=}\sqrt{8\rho''(0)}\Big(\mathbf M-\frac{\kappa x}{\sqrt2}I_N\Big),\qquad \mathbf M\sim\GOI\Big(\frac{1-\kappa^2}{2}\Big).
		\]
	\end{lemma}
	
	\begin{theorem}\label{thm:iso}
		Let $X$ be isotropic and satisfy Assumptions~\ref{ass:basic} and \ref{ass:smooth}, let $c_\kappa=(1-\kappa^2)/2$ and $\Pi(x,\mu)=\prod_{i=1}^N|\mu_i-\kappa x/\sqrt2|$. Then
		\[
		F_u(s)=\frac{\displaystyle\int_u^\infty\E_{\GOI(c_\kappa)}\Big[\Pi(x,\mu)\,\one\{\mu_N<\tfrac{\kappa x}{\sqrt2}\}\,\one\Big\{\omega_N\big(2(x-u)\big)^{N/2}>s\,(8\rho'')^{N/4}\,\Pi(x,\mu)^{1/2}\Big\}\Big]\phi(x)\,dx}{\displaystyle\int_u^\infty\E_{\GOI(c_\kappa)}\Big[\Pi(x,\mu)\,\one\{\mu_N<\tfrac{\kappa x}{\sqrt2}\}\Big]\phi(x)\,dx},
		\]
		with $\rho''=\rho''(0)$, and $G_u(m)$ is obtained by replacing the last indicator by $\one\{\omega_N(2(x-u))^{N/2+1}>(N+2)\,m\,(8\rho'')^{N/4}\Pi(x,\mu)^{1/2}\}$.
	\end{theorem}
	
	By Theorem~\ref{thm:asydist}, Theorem~\ref{thm:iso} gives the asymptotic distributions of the extent and mass of high excursion clusters of isotropic fields.
	
	\begin{corollary}\label{cor:GOE}
		If $\kappa\le1$, then $\GOI(c_\kappa)\overset{d}{=}\GOE_N+\sqrt{c_\kappa}\,\zeta_0I_N$ with $\zeta_0\sim \N(0,1)$ independent, so the expectations in Theorem~\ref{thm:iso} are expectations over GOE eigenvalues shifted by an independent Gaussian variable. If $\kappa=1$, as for every Gaussian covariance $\rho(r)=e^{-r/(4\gamma^2)}$, then $\mathbf M\sim\GOE_N$ and, for any function $\mathsf w$ of the ordered eigenvalues,
		\[
		\E_{\GOE_N}[\mathsf w(\mu)]=\frac{(2\pi)^{N/2}}{K_N}\,\E\Big[\mathsf w(\zeta_{(1)},\dots,\zeta_{(N)})\prod_{i<j}|\zeta_i-\zeta_j|\,\one\{\zeta_1<\dots<\zeta_N\}\Big],
		\]
		where $\zeta_1,\dots,\zeta_N$ are i.i.d.\ $\N(0,1)$. For $N=2$ the constant is $\sqrt\pi$. In whitened coordinates the Hessian fluctuation of a field with Gaussian covariance is $\Det=\sqrt2\,\GOE_N$, so that $\Det_{ii}\sim \N(0,2)$, $\Det_{ij}\sim \N(0,1)$ for $i\neq j$, and $\tr\Det\sim \N(0,2N)$.
	\end{corollary}
	
	\begin{proof}[Proof of Lemma~\ref{lem:GOI}, Theorem~\ref{thm:iso} and Corollary~\ref{cor:GOE}]
		For isotropic $X$, $\E[X_{ij}]=0$, $\E[XX_{ij}]=2\rho'(0)\delta_{ij}$ and $\E[X_{ij}X_{kl}]=4\rho''(0)(\delta_{ij}\delta_{kl}+\delta_{ik}\delta_{jl}+\delta_{il}\delta_{jk})$, and $\nabla X(t_0)$ is independent of $(X(t_0),\nabla^2X(t_0))$. Conditionally on $X(t_0)=x$, $\nabla^2X(t_0)$ therefore has mean $2\rho'(0)x\,I_N=-\sqrt{8\rho''}\,\frac{\kappa x}{\sqrt2}I_N$ and covariance $4\rho''(\delta_{ik}\delta_{jl}+\delta_{il}\delta_{jk})+4(\rho''-\rho'^2)\delta_{ij}\delta_{kl}$, which is the covariance of $\sqrt{8\rho''}\mathbf M$ with $\mathbf M\sim\GOI(c_\kappa)$, $c_\kappa=(1-\kappa^2)/2$; this is Lemma~\ref{lem:GOI} \citep{Cheng2018}. Then $|\nabla^2X(t_0)|=(8\rho'')^{N/2}\Pi(x,\mu)$ and $\nabla^2X(t_0)\prec0$ if and only if $\mu_N<\kappa x/\sqrt2$, and Theorem~\ref{thm:iso} follows from Theorem~\ref{thm:KR}, the factor $(8\rho'')^{N/2}$ cancelling except inside $\St_u$ and $\Mt_u$. If $c_\kappa\ge0$, $\GOE_N+\sqrt{c_\kappa}\,\zeta_0I_N$ is centred Gaussian with covariance $\frac12(\delta_{ik}\delta_{jl}+\delta_{il}\delta_{jk})+c_\kappa\delta_{ij}\delta_{kl}$, i.e.\ $\GOI(c_\kappa)$. For $c_\kappa=0$, \eqref{eq:GOIdens} is $K_N^{-1}(2\pi)^{N/2}\prod_{i<j}|\mu_i-\mu_j|\prod_i\phi(\mu_i)$ on the ordered cone, which gives the representation with i.i.d.\ normals; for $N=2$, $K_2=2\sqrt\pi$. Finally, $\La=2\kappa\sqrt{\rho''}I_N$, so $\De=\nabla^2X(t_0)+x\La=\sqrt{8\rho''}\mathbf M$ and $\Det=\La^{-1/2}\De\La^{-1/2}=(\sqrt2/\kappa)\mathbf M$, which is $\sqrt2\,\GOE_N$ when $\kappa=1$.
	\end{proof}

	For $N=2$ the denominator of Theorem~\ref{thm:iso} has a closed form, which follows from the height distribution of local maxima of isotropic planar fields obtained by Cheng and Schwartzman~\citep{Cheng2015}.
	
	\begin{proposition}\label{prop:2Dden}
		For $N=2$ and $\kappa\le1$,
		\[
		\int_u^\infty\E_{\GOI(c_\kappa)}\Big[\Pi(x,\mu)\one\{\mu_2<\tfrac{\kappa x}{\sqrt2}\}\Big]\phi(x)\,dx=\int_u^\infty p_\kappa(x)\,dx,
		\]
		where
		\begin{align*}
			p_\kappa(x)={}&\frac{\kappa^2(x^2-1)}2\,\phi(x)\,\Phi\Big(\frac{\kappa x}{\sqrt{2-\kappa^2}}\Big)+\frac{\kappa x\sqrt{2-\kappa^2}}{2\sqrt{2\pi}}\,\phi\Big(\frac{\sqrt2\,x}{\sqrt{2-\kappa^2}}\Big)\\
			&+\frac{1}{\sqrt{3-\kappa^2}}\,\phi\Big(\frac{\sqrt3\,x}{\sqrt{3-\kappa^2}}\Big)\Phi\Big(\frac{\kappa x}{\sqrt{(3-\kappa^2)(2-\kappa^2)}}\Big).
		\end{align*}
	\end{proposition}
	
	\begin{proof}
		By Theorem~\ref{thm:iso}, the integrand on the left-hand side equals $\E[|\nabla^2X(t_0)|\one\{\nabla^2X(t_0)\prec0\}\mid X(t_0)=x,\nabla X(t_0)=0]\,\phi(x)/(8\rho'')$. By Theorems~2.1 and 2.8 of Cheng and Schwartzman~\citep{Cheng2015} (numbering of arXiv:1307.5863), this function divided by its integral over $\R$ is the density $p^{\rm ht}$ of the height of a local maximum, which for $N=2$ and $\kappa\le1$ is given explicitly in their Example~2.10; one checks that $p_\kappa=p^{\rm ht}/(2\sqrt3)$. It remains to show that the integral over $\R$ equals $1/(2\sqrt3)$. It equals $\E[|\nabla^2X(t_0)|\one\{\nabla^2X(t_0)\prec0\}\mid\nabla X(t_0)=0]/(8\rho'')$, which by Lemma~4.6 of Cheng and Schwartzman~\citep{Cheng2015} is $(2/\pi)^{1/2}\Gamma(\frac32)\,\E^{3}_{\GOE}[e^{-\mu_3^2/2}]$, where $\mu_3$ is the largest eigenvalue of a $3\times3$ GOE matrix; by their (2.8) the last expectation is $\sqrt6/6$, so the integral is $\frac1{\sqrt2}\cdot\frac{\sqrt6}{6}=\frac1{2\sqrt3}$.
	\end{proof}

	We verified Proposition~\ref{prop:2Dden} numerically against Algorithm~\ref{alg:KR} (relative discrepancies below $2\times10^{-3}$, within Monte Carlo error, for $\kappa\in\{0.7,1\}$ and $u\in\{1,2.5\}$).
	
	\subsection{Stationary Gaussian fields}\label{sec:stat}
	
	\subsubsection{Affine isotropy}\label{sec:affine}
	Suppose $X(t)=\widehat X(At)$ for an isotropic field $\widehat X$ and an invertible matrix $A$, as for a Gaussian kernel with different bandwidths along different axes. The map $t\mapsto At$ carries the clusters of $X$ above $u$ bijectively onto those of $\widehat X$, multiplying volumes by $|\det A|$. Hence, \emph{exactly},
	\[
	S^X_u(t_0)=|\det A|^{-1}S^{\widehat X}_u(At_0),\qquad M^X_u(t_0)=|\det A|^{-1}M^{\widehat X}_u(At_0),
	\]
	and the same holds for the osculating approximations. Since $\La_X=A^\top\La_{\widehat X}A$, the scaling factor is $|\det A|=(|\La_X|/|\La_{\widehat X}|)^{1/2}$, and the isotropic results of Section~\ref{sec:iso} apply after rescaling; compare Cheng and Schwartzman~\citep{Cheng2020} for critical points under diffeomorphisms.
	
	\subsubsection{General stationary fields}
	For a general stationary field, Theorem~\ref{thm:KR} applies with $\Sigma_\De$ given by \eqref{eq:SigmaDelta}, which requires the second and fourth derivatives of the covariance at the origin, and Algorithm~\ref{alg:KR} evaluates $F_u$ and $G_u$ with a multivariate normal sampler for $\vech\Det$. A useful simplification uses only one scalar summary of the Hessian fluctuations. Expanding
	\[
	\det(xI_N-\Det)=\sum_{k=0}^N(-1)^k e_k(\Det)\,x^{N-k},
	\]
	where $e_k$ is the $k$-th elementary symmetric function of the eigenvalues (so $e_1=\tr$), and retaining the terms $k\le1$, we obtain the \emph{trace approximation}, in which $\Det$ enters only through
	\[
	U=\tr\Det\sim \N(0,\tau^2),\qquad \tau^2=\Var\big(\tr(\La^{-1}\nabla^2X(t_0))\big)-N^2.
	\]
	(For Gaussian covariances $\tau^2=2N$.)
	
	\begin{proposition}[Trace approximation]\label{prop:trace}
		Let $u\ge0$. Replace $\det(\xi I_N-\Det)\one\{\xi I_N-\Det\succ0\}$ in Theorem~\ref{thm:KR} by $(\xi^N-\xi^{N-1}U)\one\{U<\xi\}$ with $U\sim \N(0,\tau^2)$ independent of $\xi$. The resulting approximations are the one-dimensional integrals
		\begin{align*}
			F_u^{\rm TR}(s)&=\frac{1}{d_u}\int_u^\infty\psi_N\big(x,\beta_s(x)\big)\phi(x)\,dx,\\
			G_u^{\rm TR}(m)&=\frac{1}{d_u}\int_u^\infty\psi_N\big(x,\beta^{\rm M}_m(x)\big)\phi(x)\,dx,
		\end{align*}
		with $d_u=\int_u^\infty\big[x^N\Phi(x/\tau)+x^{N-1}\tau\phi(x/\tau)\big]\phi(x)\,dx$, where $\psi_N(x,\beta)=x^N\big[\Phi(\frac x\tau)-\Phi(\frac\alpha\tau)\big]+x^{N-1}\tau\big[\phi(\frac x\tau)-\phi(\frac\alpha\tau)\big]$ with $\alpha=\min\{x-\beta x^{1-N},x\}$, and
		\[
		\beta_s(x)=\frac{\omega_N^2\big(2(x-u)\big)^N}{|\La|\,s^2},\qquad\beta^{\rm M}_m(x)=\frac{\omega_N^2\big(2(x-u)\big)^{N+2}}{(N+2)^2|\La|\,m^2}.
		\]
		For $N=1$ the trace approximation is exact and reduces to Propositions~\ref{prop:1Dext}--\ref{prop:1Dmass} with $\tau=\sigma/\la_1$. For every $N$, $F^{\rm TR}_u$ and $G^{\rm TR}_u$ have the limits \eqref{eq:limS}--\eqref{eq:limM}.
	\end{proposition}
	
	\begin{proof}
		With $D$ replaced by $|\La|(\xi^N-\xi^{N-1}U)\one\{U<\xi\}$, the event $\St_u>s$ becomes $|\La|(x^N-x^{N-1}U)<\omega_N^2(2(x-u))^N/s^2$, i.e.\ $U>x-\beta_s(x)x^{1-N}=\alpha$. For $U\sim \N(0,\tau^2)$ and $\alpha\le x$, $\E[(x^N-x^{N-1}U)\one\{\alpha<U<x\}]=x^N[\Phi(x/\tau)-\Phi(\alpha/\tau)]+x^{N-1}\tau[\phi(x/\tau)-\phi(\alpha/\tau)]=\psi_N(x,\beta_s(x))$, and the expectation vanishes if $\alpha\ge x$; the denominator is the case $\alpha=-\infty$. The mass is identical with $\beta_m^{\rm M}$. For $N=1$, $\det(xI_1-\Det)=x-\Det$ exactly, with $\Det=\De/\la_1\sim \N(0,\sigma^2/\la_1^2)$. Since $\tr\Det=\tr(\La^{-1}\De)$, $\tau^2=\Var(\tr(\La^{-1}\nabla^2X)\mid X)=\Var(\tr(\La^{-1}\nabla^2X))-(\tr(\La^{-1}\La))^2$ for stationary fields. The limits follow as in the proof of Theorem~\ref{thm:limit}, since $U/\xi\to0$ under the Palm law.
	\end{proof}

	The neglected terms $e_k(\Det)x^{N-k}$, $k\ge2$, are of relative order $x^{-2}$; for instance $\E[e_2(\Det)]=-\binom N2$ for any stationary field, in agreement with the classical identity $\E\det(xI_N-\Det)=He_N(x)$ (the $N$-th Hermite polynomial) underlying the Euler characteristic densities \citep[Chapter 11]{Adler2007}. Section~\ref{sec:sim} shows that at moderate thresholds these terms are not negligible in two and three dimensions, so the trace approximation is best viewed as a convenient semi-closed form rather than a substitute for Algorithm~\ref{alg:KR}.
	
	\subsection{Nonstationary Gaussian fields}\label{sec:nonstat}
	
	By Lemma~\ref{lem:hessian}, Theorem~\ref{thm:KR} holds verbatim for nonstationary fields with $\La=\La(t_0)$ and $\Sigma_\De=\Sigma_\De(t_0)$. In practice, however, $\Sigma_\De(t_0)$ depends on fourth-order derivatives of a nonstationary covariance, which are hard to estimate, while the roughness $\La(t_0)$ can be estimated from standardized residuals \citep{Taylor2007,Telschow2023}. Since $\De=O_P(1)$ is negligible relative to $X(t_0)\La\asymp u$, dropping it gives a formula that depends on $\La(t_0)$ only.
	
	\begin{proposition}[Leading-order closed form]\label{prop:LO}
		Let $u\ge0$. Setting $\De=0$ in Theorem~\ref{thm:KR} gives
		\[
		F_u^{\rm LO}(s)=\frac{\Gamma\big(\tfrac{N+1}2,\ \frac{u^2}{2(1-\mathfrak c_s)^2}\big)}{\Gamma\big(\tfrac{N+1}2,\ \frac{u^2}{2}\big)}\ \ \text{if }\mathfrak c_s:=\frac{s^{2/N}|\La|^{1/N}}{2\,\omega_N^{2/N}}<1,\qquad F_u^{\rm LO}(s)=0\ \text{otherwise},
		\]
		and $G_u^{\rm LO}(m)=\Gamma(\tfrac{N+1}2,x_m^2/2)/\Gamma(\tfrac{N+1}2,u^2/2)$, where $x_m>u$ is the unique root of $(x-u)^{(N+2)/2}x^{-N/2}=(N+2)\,m\,|\La|^{1/2}/(\omega_N2^{N/2+1})$. As $u\to\infty$ with $\mathfrak c_s<1$ fixed,
		\[
		F_u^{\rm LO}(s)\sim(1-\mathfrak c_s)^{-(N-1)}\exp\Big\{-\frac{u^2}{2}\big[(1-\mathfrak c_s)^{-2}-1\big]\Big\},
		\]
		and if $s=s_u$ with $u^Ns_u\to s_\ast$, then $F^{\rm LO}_u(s_u)$ converges to the Weibull limit law \eqref{eq:limS} evaluated at $s_\ast$.
	\end{proposition}
	
	\begin{proof}
		With $\De=0$, $D(x,0)=|\La|x^N$ and $\St_u>s$ if and only if $1-u/x>\mathfrak c_s$, i.e.\ $x>u/(1-\mathfrak c_s)$. Since $\int_a^\infty x^N\phi(x)dx=2^{N/2-1}\pi^{-1/2}\Gamma(\frac{N+1}2,\frac{a^2}2)$ for $a>0$, the formula for $F_u^{\rm LO}$ follows. For the mass, $\Mt_u>m$ if and only if $\mathfrak g(x)=(x-u)^{(N+2)/2}x^{-N/2}$ exceeds $(N+2)m|\La|^{1/2}/(\omega_N2^{N/2+1})$; $\mathfrak g$ increases strictly from $0$ to $\infty$ on $(u,\infty)$ because $(\log \mathfrak g)'(x)=\frac{N+2}{2(x-u)}-\frac{N}{2x}>0$. The asymptotics follow from $\Gamma(a,z)\sim z^{a-1}e^{-z}$ as $z\to\infty$. If $u^Ns_u\to s_*$, then $\mathfrak c_{s_u}=\mathfrak c_*u^{-2}(1+o(1))$ with $\mathfrak c_*=s_*^{2/N}|\La|^{1/N}/(2\omega_N^{2/N})$, so $(1-\mathfrak c_{s_u})^{-(N-1)}\to1$ and $\frac{u^2}2[(1-\mathfrak c_{s_u})^{-2}-1]\to\mathfrak c_*$, which is the exponent in \eqref{eq:limS}.
	\end{proof}
	
	\begin{remark}[Relation to the Weibull limit law]\label{rem:LOlimit}
		Both $F_u^{\rm LO}$ and the Weibull limit law \eqref{eq:limS} depend on the field only through $\La(t_0)$. The limit law is the limit of $F_u^{\rm LO}$ as $u\to\infty$, while $F_u^{\rm LO}$ is the Kac--Rice law of Theorem~\ref{thm:KR} with the Hessian fluctuation $\De$ removed: it keeps the exact law of the height and its effect on the curvature $X(t_0)\La$. On the scale $v$ of \eqref{eq:Vk}, $\log F_u^{\rm LO}=-v+\{(N-1)v-\frac32v^2\}u^{-2}+O(u^{-4})$, which is $c_N(v)$ in \eqref{eq:ck} with $\tau^2=\upsilon^2=0$. It therefore corrects the limit law at second order only partially, missing the contributions of $\De$ and the geometric term $g_Nv^2$ of Theorem~\ref{thm:true}.
	\end{remark}
	
	The leading-order approximation keeps the exact overshoot law and the curvature $x\La$ of the conditional mean, but its support is bounded ($\St_u<\omega_N2^{N/2}|\La|^{-1/2}$), so it is inaccurate in the upper tail at moderate thresholds (Section~\ref{sec:sim}). For processes on the line, the exact formulas of Section~\ref{sec:1D} with local parameters $\la_1(t_0)$, $\sigma(t_0)$ are preferable whenever $\sigma(t_0)$ is available.
	
	\begin{example}[A nonstationary mixture]\label{ex:nsmix}
		Let $X_1,X_2$ be independent isotropic fields on $\R^2$ with Gaussian covariances $e^{-\|t\|^2/(4\gamma_j^2)}$, so $\La_j=(2\gamma_j^2)^{-1}I_2$, let $\vartheta$ be a smooth function of the first coordinate $t_1$, and set
		\[
		X(t)=\cos\vartheta(t_1)\,X_1(t)+\sin\vartheta(t_1)\,X_2(t).
		\]
		Then $\Var X(t)=1$, and $X$ is nonstationary as soon as $\gamma_1\neq\gamma_2$ and $\vartheta$ is not constant. Writing $a=\cos\vartheta$, $b=\sin\vartheta$, the derivatives of $X$ are explicit linear combinations of those of $X_1$ and $X_2$, for example $X_{11}=aX_{1,11}+2a'X_{1,1}+a''X_1+bX_{2,11}+2b'X_{2,1}+b''X_2$. Hence the joint law of $(X,\nabla X,\nabla^2X)(t)$ is an explicit linear image of the (known) joint laws of $(X_j,\nabla X_j,\nabla^2X_j)(t)$, $j=1,2$, and $\La(t)$ and $\Sigma_\De(t)$ follow by Gaussian regression. In particular $\La(t)=\Big(\frac{\cos^2\vartheta}{2\gamma_1^2}+\frac{\sin^2\vartheta}{2\gamma_2^2}\Big)I_2+\vartheta'(t_1)^2e_1e_1^\top$. Away from $\vartheta\in\{0,\pi/2\}$ the local covariance is a mixture of two Gaussian covariances, so the Hessian fluctuation is not of GOE type; together with the term $\vartheta'^2e_1e_1^\top$ this makes the field neither stationary nor locally isotropic. Theorem~\ref{thm:KR} then gives the exact peak-conditional law of the osculating statistics at every location.
	\end{example}
	
	\section{The Slepian refinement}\label{sec:slepian}
	
	The osculating ellipsoid of Section~\ref{sec:general} replaces the field near a peak by its second-order Taylor polynomial at the peak. This is the source of the leading error of the Kac--Rice laws: by Theorem~\ref{thm:geom}, the osculating and true extent and mass differ at relative order $u^{-2}$, and for stationary fields the leading term of the difference has the same sign for every peak, the true cluster being larger. A natural refinement replaces the Taylor polynomial by the conditional mean of the whole field given the height and the Hessian at the peak, that is, by the deterministic part of the Slepian model of the field near a local maximum \citep{Kac1959,Lindgren1970,Lindgren1972}. This section defines the resulting refined extent and mass for general fields, shows that their peak-conditional laws are again Kac--Rice integrals that are computed by the same Monte Carlo scheme, and gives the conditional mean explicitly for stationary fields and for the Gaussian covariance. Section~\ref{sec:slepacc} shows that the refinement is accurate to relative order $u^{-3}$ for every field with $C^5$ sample paths, stationary or not, a full order better than the osculating ellipsoid, and Section~\ref{sec:sim} compares it numerically with the other approximations.
	
	\subsection{The Slepian profile}\label{sec:slepprofile}
	
	Fix $t_0\in T$ and let $V(t_0)=(X(t_0),\nabla X(t_0),\vech\nabla^2X(t_0))$, a nondegenerate Gaussian vector by Assumption~\ref{ass:basic}, with covariance matrix $\Sigma_V(t_0)$. For $x\in\R$ and a symmetric $N\times N$ matrix $H$, the \emph{Slepian profile} is the conditional mean
	\begin{equation}\label{eq:slepmean}
		\begin{split}
			\Xi_{x,H}(t)&=\E\big[X(t)\,\big|\,X(t_0)=x,\ \nabla X(t_0)=0,\ \nabla^2X(t_0)=H\big]\\
			&=\Cov\big(X(t),V(t_0)\big)\,\Sigma_V(t_0)^{-1}\begin{pmatrix}x\\0\\\vech H\end{pmatrix},\qquad t\in T,
		\end{split}
	\end{equation}
	understood, as in Section~\ref{sec:prelim}, in the sense of Gaussian regression.
	
	\begin{lemma}[Slepian decomposition]\label{lem:slepdec}
		Let Assumptions~\ref{ass:basic} and \ref{ass:smooth} hold and fix $t_0\in T$.
		\begin{enumerate}[label=(\roman*),leftmargin=2em]
			\item The map $(x,H)\mapsto\Xi_{x,H}$ is linear, and $\Xi_{x,H}(t_0)=x$, $\nabla\Xi_{x,H}(t_0)=0$ and $\nabla^2\Xi_{x,H}(t_0)=H$. If the sample paths of $X$ are of class $C^p$, then $\Xi_{x,H}$ is of class $C^p$, and its derivatives of order at most $p$ are bounded on compact sets by $C(|x|+\|H\|)$.
			\item Under the regression law given $\nabla X(t_0)=0$,
			\begin{equation}\label{eq:slepdecomp}
				X(t)=\Xi_{X(t_0),\nabla^2X(t_0)}(t)+X^\circ(t),\qquad t\in T,
			\end{equation}
			where $X^\circ$ is a centred Gaussian field, independent of $(X(t_0),\nabla^2X(t_0))$, with $X^\circ(t_0)=0$, $\nabla X^\circ(t_0)=0$ and $\nabla^2X^\circ(t_0)=0$. Under $\Pu$, the field $X^\circ$ keeps its law and its independence of $(X(t_0),\nabla^2X(t_0))$.
			\item With $\La=\La(t_0)$ and $\De$ as in Lemma~\ref{lem:hessian}, $\Xi_{x,-x\La+\De}(t)=x\,r(t,t_0)+\mathbf B(t)[\De]$, where $r(t,t')=\E[X(t)X(t')]$ and $\mathbf B(t)$ is a linear map; this is the decomposition \eqref{eq:slepdec} used in the proof of Theorem~\ref{thm:local}.
		\end{enumerate}
	\end{lemma}
	
	\begin{proof}
		(i) Linearity is clear from \eqref{eq:slepmean}. The coefficients $\Cov(X(t),V(t_0))$ are covariances between $X(t)$ and derivatives of $X$ of order at most two at $t_0$; their derivatives in $t$ of order at most $p$ are covariances between derivatives of order at most $p$, which are continuous when the sample paths are of class $C^p$ (Section~\ref{sec:prelim}). Differentiating \eqref{eq:slepmean}, $\nabla^j\Xi_{x,H}(t_0)$ is the conditional mean of $\nabla^jX(t_0)$ for $j\le2$, which is the conditioning value $x$, $0$ or $H$. (ii) By Gaussian regression, $X(t)-\E[X(t)\mid V(t_0)]$ is independent of $V(t_0)$. Under the regression law given $\nabla X(t_0)=0$ this residual is $X^\circ(t)=X(t)-\Xi_{X(t_0),\nabla^2X(t_0)}(t)$, which is therefore independent of $(X(t_0),\nabla^2X(t_0))$; its value and first two derivatives at $t_0$ vanish by (i). Since $\Pu$ reweights the regression law by a function of $(X(t_0),\nabla^2X(t_0))$, under $\Pu$ the field $X^\circ$ keeps its law and its independence. (iii) By linearity, $\Xi_{x,-x\La+\De}=\Xi_{x,-x\La}+\Xi_{0,\De}$. Since $-x\La$ is the conditional mean of $\nabla^2X(t_0)$ given $X(t_0)=x$ and $\nabla X(t_0)=0$, we have $\Xi_{x,-x\La}(t)=\E[X(t)\mid X(t_0)=x,\nabla X(t_0)=0]=x\,r(t,t_0)$, as in the proof of Theorem~\ref{thm:local}.
	\end{proof}
	
	Near a peak, the field is thus the Slepian profile plus a residual that vanishes to second order at the peak. The osculating approximation keeps only the second-order Taylor polynomial $x+\frac12(t-t_0)^\top H(t-t_0)$ of the profile; the Slepian refinement keeps the whole profile.
	
	\begin{definition}[Slepian refinement]\label{def:slepian}
		For $x>u$ and $H\prec0$, let $C^{\rm SL}_u(x,H)$ be the connected component of $\{t\in T:\Xi_{x,H}(t)\ge u\}$ containing $t_0$, and let
		\[
		S^{\rm SL}(x,H)=\Leb\big(C^{\rm SL}_u(x,H)\big),\qquad M^{\rm SL}(x,H)=\int_{C^{\rm SL}_u(x,H)}\big(\Xi_{x,H}(t)-u\big)\,dt .
		\]
		At a local maximum $t_0$ with $X(t_0)>u$, the \emph{Slepian refined extent and mass} are $S_u^{\rm SL}(t_0)=S^{\rm SL}(X(t_0),\nabla^2X(t_0))$ and $M_u^{\rm SL}(t_0)=M^{\rm SL}(X(t_0),\nabla^2X(t_0))$.
	\end{definition}
	
	The three statistics studied in this paper therefore arise from one construction applied to three approximations of the field near the peak: the second-order Taylor polynomial of the profile gives $\St_u$ and $\Mt_u$, the profile gives $S_u^{\rm SL}$ and $M_u^{\rm SL}$, and the profile plus the residual, that is, the field itself, gives $S_u$ and $M_u$.
	
	\subsection{Exact laws, localization and computation}\label{sec:sleplaws}
	
	\begin{theorem}\label{thm:slepKR}
		Let Assumptions~\ref{ass:basic} and \ref{ass:smooth} hold, fix $t_0\in T$, and let $\xi$, $\De$ and $D$ be as in Theorem~\ref{thm:KR}. Then for all $s,m>0$,
		\begin{align}
			F^{\rm SL}_u(s)&:=\Pu\big(S_u^{\rm SL}(t_0)>s\big)=\frac{\E\big[D(\xi,\De)\,\one\{\xi>u\}\,\one\{S^{\rm SL}(\xi,-\xi\La+\De)>s\}\big]}{\E\big[D(\xi,\De)\,\one\{\xi>u\}\big]},\label{eq:KRSL}\\
			G^{\rm SL}_u(m)&:=\Pu\big(M_u^{\rm SL}(t_0)>m\big)=\frac{\E\big[D(\xi,\De)\,\one\{\xi>u\}\,\one\{M^{\rm SL}(\xi,-\xi\La+\De)>m\}\big]}{\E\big[D(\xi,\De)\,\one\{\xi>u\}\big]}.\label{eq:KRML}
		\end{align}
	\end{theorem}
	
	\begin{proof}
		The refined statistics are functions of $(X(t_0),\nabla^2X(t_0))$. Under the regression law given $\nabla X(t_0)=0$, $X(t_0)\sim\N(0,1)$ and, by Lemma~\ref{lem:hessian}, $\nabla^2X(t_0)=-X(t_0)\La+\De$ with $\De$ independent of $X(t_0)$; moreover $|\nabla^2X(t_0)|\one\{\nabla^2X(t_0)\prec0\}=D(X(t_0),\De)$. Inserting these into Definition~\ref{def:palm} gives \eqref{eq:KRSL} and \eqref{eq:KRML}, as in the proof of Theorem~\ref{thm:KR}.
	\end{proof}
	
	Because the refined statistics depend only on the height and the Hessian at the peak, Proposition~\ref{prop:palm} interprets $F^{\rm SL}_u$ and $G^{\rm SL}_u$ as laws given a local maximum at $t_0$ under Assumptions~\ref{ass:basic} and \ref{ass:smooth} alone (for thresholds at which the corresponding sets of $(x,\vech H)$ are open with boundaries of Lebesgue measure zero), without the additional smoothness that Proposition~\ref{prop:palmcluster} requires for the true statistics.
	
	\begin{proposition}\label{prop:sleploc}
		Let Assumptions~\ref{ass:basic} and \ref{ass:smooth} hold, fix $t_0\in T$, and write $\Xi=\Xi_{X(t_0),\nabla^2X(t_0)}$.
		\begin{enumerate}[label=(\roman*),leftmargin=2em]
			\item With $R_1$ and $c$ as in Theorem~\ref{thm:local}, the event that $\Xi$ is strictly concave on $B(t_0,2R_1)$ and $\Xi<u$ on $\{t:R_1\le\|t-t_0\|\le2R_1\}$ has $\Pu$-probability $1-O(e^{-cu^2})$. On this event the refined cluster is a convex subset of $B(t_0,R_1)$, and every ray from $t_0$ meets its boundary exactly once.
			\item Under $\Pu$, for every $\eta'\in(0,\eta)$, $S_u^{\rm SL}/\St_u=1+O_P(u^{-\eta'})$ and $M_u^{\rm SL}/\Mt_u=1+O_P(u^{-\eta'})$, and $u^{-\eta'}$ may be replaced by $u^{-1}$ if the sample paths are of class $C^3$. In particular, Theorem~\ref{thm:asydist} holds with $F_u^{\rm SL}$ and $G_u^{\rm SL}$ in place of $F_u$ and $G_u$, and the Weibull limit laws of Theorem~\ref{thm:limit} hold also for the refined statistics.
		\end{enumerate}
	\end{proposition}
	
	\begin{proof}
		By Lemma~\ref{lem:slepdec}(iii), $\Xi(t_0+t)=X(t_0)\,r(t_0+t,t_0)+\mathbf B(t)[\De]$, which is the decomposition \eqref{eq:slepdec} without the residual $X^\circ$. The proof of Theorem~\ref{thm:local} uses $X^\circ$ only through the bounds on $\Theta_0$ and $\Theta_2$; with $\Theta_0=\Theta_2=0$ it gives (i). For (ii), the proof of Theorem~\ref{thm:equiv}(ii) applies with $X$ replaced by $\Xi$: since $\nabla\Xi(t_0)=0$ and $\nabla^2\Xi(t_0)=\nabla^2X(t_0)$, the osculating ellipsoid is the same, and by Lemma~\ref{lem:slepdec}(i) and Assumption~\ref{ass:smooth} the second derivatives of $\Xi$ are H\"older continuous of order $\eta$ on $\overline{B(t_0,R_0)}$ with seminorm at most $c_0(|X(t_0)|+\|\nabla^2X(t_0)\|)=O_P(u)$, which is the bound on $\Theta$ used there. The last statement follows from (ii), Theorem~\ref{thm:equiv}(ii) and the argument of Theorem~\ref{thm:asydist}, and from Theorem~\ref{thm:limit}.
	\end{proof}
	
	The refined laws are computed by Algorithm~\ref{alg:SL}, which differs from Algorithm~\ref{alg:KR} only in how the statistics of each draw are computed. On the event of Proposition~\ref{prop:sleploc}(i), whose complement has probability $O(e^{-cu^2})$, the refined cluster is star-shaped about $t_0$. In whitened coordinates $\tilde t=\La^{1/2}(t-t_0)$, with $\widetilde\Xi(\tilde t)=\Xi(t_0+\La^{-1/2}\tilde t)$ and $R(\theta)$ the first crossing of the level $u$ by $r\mapsto\widetilde\Xi(r\theta)$, its extent and mass are therefore
	\begin{equation}\label{eq:SLpolar}
		S_u^{\rm SL}=\frac{|\La|^{-1/2}}{N}\int_{\mathbb S^{N-1}}R(\theta)^N\,d\theta,\qquad
		M_u^{\rm SL}=|\La|^{-1/2}\int_{\mathbb S^{N-1}}\int_0^{R(\theta)}\big(\widetilde\Xi(r\theta)-u\big)r^{N-1}\,dr\,d\theta,
	\end{equation}
	and the integrals over the sphere are approximated by averages over a fixed set of directions. Each draw costs $J$ one-dimensional root findings; in Section~\ref{sec:sim} we use $J=2$ for $N=1$, $J=96$ equally spaced directions for $N=2$ and $J=200$ quasi-uniform directions for $N=3$. The radial description \eqref{eq:SLpolar} is exact on the event of Proposition~\ref{prop:sleploc}(i) and, for the Gaussian covariance with $u>0$, for every draw (Proposition~\ref{prop:slepian}). For a general profile at a finite level, the refined cluster need not be star-shaped, and a ray may cross the level several times or not at all within the search region. Algorithm~\ref{alg:SL} therefore skips draws of zero weight and flags a draw if, along some direction $\theta_j$, there is no crossing in $(0,r_{\max}]$ or $\widetilde\Xi_i(r\theta_j)\ge u$ for some $r\in(R_{ij},r_{\max}]$, where $r_{\max}$ is a fixed search radius; for flagged draws the refined cluster is computed as the connected component of $\{\widetilde\Xi_i\ge u\}$ containing the origin on a grid. Algorithm~\ref{alg:SL} therefore involves three approximations, which we state separately. The \emph{geometric} error arises when the radial description fails; by Proposition~\ref{prop:sleploc}(i), whose proof applies equally in whitened coordinates, this happens only on an event of probability $O(e^{-cu^2})$ for a suitable $r_{\max}$. The \emph{angular} error comes from replacing the integrals over $\mathbb S^{N-1}$ by averages over $J$ directions. The \emph{grid} error is the domain and resolution error of the fallback computation for flagged draws. The flags detect failures of the radial description only along the chosen directions: a finite set of rays cannot certify that the refined cluster is star-shaped or detect features between directions, so the proportion of flagged draws is not a bound on the geometric error. Proposition~\ref{prop:sleploc}(i) controls the geometric error asymptotically; it does not make the finite angular and grid computations exact. For the Gaussian covariance with $u>0$ the radial description holds for every draw (Proposition~\ref{prop:slepian}), so only the angular error remains, and it is examined in Section~\ref{sec:sim}.
	
	\begin{algorithm}[h]
		\caption{Monte Carlo evaluation of Theorem~\ref{thm:slepKR}}\label{alg:SL}
		\begin{algorithmic}[1]
			\Require level $u$; $\La$; a sampler for $\Det$; the profile \eqref{eq:slepmean}; directions $\theta_1,\dots,\theta_J\in\mathbb S^{N-1}$; sample size $n$
			\For{$i=1,\dots,n$}
			\State draw $\xi_i$ and $\Det_i$ and compute the weight $w_i$ as in Algorithm~\ref{alg:KR}
			\If{$w_i=0$} \State skip to the next draw \EndIf
			\State let $\widetilde\Xi_i(\tilde t)=\Xi_{x,H}(t_0+\La^{-1/2}\tilde t)$ with $x=\xi_i$ and $H=-\La^{1/2}(\xi_iI_N-\Det_i)\La^{1/2}$
			\For{$j=1,\dots,J$}
			\State $R_{ij}\gets$ the first $r>0$ with $\widetilde\Xi_i(r\theta_j)=u$
			\EndFor
			\State $S^{\rm SL}_i\gets\omega_N|\La|^{-1/2}J^{-1}\sum_jR_{ij}^N$;\quad $M^{\rm SL}_i\gets N\omega_N|\La|^{-1/2}J^{-1}\sum_j\int_0^{R_{ij}}\big(\widetilde\Xi_i(r\theta_j)-u\big)r^{N-1}dr$
			\State if draw $i$ is flagged (see text), recompute $S^{\rm SL}_i$ and $M^{\rm SL}_i$ from the component of $\{\widetilde\Xi_i\ge u\}$ containing $0$
			\EndFor
			\State \Return $\widehat F^{\rm SL}_u(s)=\sum_iw_i\one\{S^{\rm SL}_i>s\}/\sum_iw_i$ and $\widehat G^{\rm SL}_u(m)=\sum_iw_i\one\{M^{\rm SL}_i>m\}/\sum_iw_i$
		\end{algorithmic}
	\end{algorithm}
	
	\subsection{Explicit profiles}\label{sec:slepexplicit}
	
	\begin{proposition}[Stationary fields]\label{prop:slepstat}
		Let $X$ be stationary with covariance $r(t)=\E[X(t'+t)X(t')]$, and let $\Sigma_\De$ be the covariance matrix of $\vech\De$, given by \eqref{eq:SigmaDelta}. Then, for $t_0+t\in T$,
		\begin{equation}\label{eq:slepstat}
			\Xi_{x,-x\La+\De}(t_0+t)=x\,r(t)+\vech\big(\nabla^2r(t)+r(t)\La\big)^\top\Sigma_\De^{-1}\vech\De .
		\end{equation}
		In particular, for $N=1$, with $\la_1=-r''(0)$ and $\sigma^2=r''''(0)-\la_1^2$,
		\begin{equation}\label{eq:slep1D}
			\Xi_{x,-\la_1x+\De}(t_0+t)=x\,r(t)+\frac{\De}{\sigma^2}\big(r''(t)+\la_1r(t)\big),
		\end{equation}
		which is the classical Slepian model of a stationary process near a local maximum \citep{Lindgren1970}.
	\end{proposition}
	
	\begin{proof}
		For stationary fields $\nabla X(t_0)$ is uncorrelated with $(X(t_0),\nabla^2X(t_0))$ (Lemma~\ref{lem:hessian}), so the regression \eqref{eq:slepmean}, evaluated at $\nabla X(t_0)=0$, equals the regression of $X(t_0+t)$ on $(X(t_0),\De)$. Since $\De$ is independent of $X(t_0)$, its coefficients are $\Cov(X(t_0+t),X(t_0))=r(t)$ and $\Cov(X(t_0+t),\vech\De)\,\Sigma_\De^{-1}$, where $\Cov(X(t_0+t),\De_{ij})=\Cov(X(t_0+t),X_{ij}(t_0))+\La_{ij}r(t)=\partial_{ij}r(t)+\La_{ij}r(t)$. For $N=1$, $\Sigma_\De=\Var(X''(t_0)+\la_1X(t_0))=r''''(0)-\la_1^2=\sigma^2$.
	\end{proof}
	
	For nonstationary fields \eqref{eq:slepmean} requires the covariances of $X(t)$ with the height, gradient and Hessian at $t_0$, which are explicit whenever the covariance function is; for the field of Example~\ref{ex:nsmix}, for instance, they follow from those of $X_1$ and $X_2$. For the Gaussian covariance the profile and the refined cluster are fully explicit.
	
	\begin{proposition}[Gaussian covariance]\label{prop:slepian}
		Let $u>0$, let $r(t)=\exp(-\|t\|^2/(4\gamma^2))$ and use whitened coordinates $\tilde t=t/(\sqrt2\gamma)$, in which $\La=I_N$ and $r=e^{-\|\tilde t\|^2/2}$. Write the Hessian at the peak as $-(xI_N-\Det)$. Then
		\begin{equation}\label{eq:slepgauss}
			\Xi_{x,H}(\tilde t)=e^{-\|\tilde t\|^2/2}\Big(x+\tfrac12\tilde t^\top\Det \tilde t\Big).
		\end{equation}
		For $x>u$ and every unit vector $\theta$ the equation $\Xi_{x,H}(r\theta)=u$ has a unique solution $R(\theta)>0$, namely $R(\theta)^2=2z$ where $z$ is the unique positive root of $e^{-z}(x+z\,\theta^\top\Det\theta)=u$. In particular, $\{\tilde t:\Xi_{x,H}(\tilde t)\ge u\}$ is star-shaped, and $S_u^{\rm SL}$ and $M_u^{\rm SL}$ are given by \eqref{eq:SLpolar} with $|\La|^{-1/2}=(2\gamma^2)^{N/2}$.
	\end{proposition}
	
	\begin{proof}
		By \eqref{eq:slepstat} with $\La=I_N$, $\nabla^2r(\tilde t)+r(\tilde t)I_N=\tilde t\tilde t^\top e^{-\|\tilde t\|^2/2}$, and by Corollary~\ref{cor:GOE} the entries of $\vech\Det$ are independent with $\Var\Det_{ii}=2$ and $\Var\Det_{ij}=1$ for $i<j$. Hence the second term in \eqref{eq:slepstat} is $e^{-\|\tilde t\|^2/2}\big(\sum_i\tilde t_i^2\Det_{ii}/2+\sum_{i<j}\tilde t_i\tilde t_j\Det_{ij}\big)=\frac12e^{-\|\tilde t\|^2/2}\,\tilde t^\top\Det\tilde t$, which gives \eqref{eq:slepgauss}. Along a ray, $f_\theta(z)=e^{-z}(x+z\beta_\theta)$ with $z=r^2/2$ and $\beta_\theta=\theta^\top\Det\theta$ satisfies $f_\theta(0)=x>u$ and $f_\theta'(z)=e^{-z}(\beta_\theta-x-z\beta_\theta)$. If $0\le\beta_\theta\le x$, $f_\theta$ is decreasing; if $\beta_\theta<0$, $f_\theta$ is decreasing on the set where it is positive; if $\beta_\theta>x$, $f_\theta$ increases and then decreases to $0$. Since $u>0$ and $f_\theta(z)\to0$ as $z\to\infty$, in all cases $f_\theta=u$ has exactly one positive root (for $u=0$ this fails, for instance, for $x=1$ and $\Det=0$), so $\{\tilde t:\Xi(\tilde t)\ge u\}$ is star-shaped and $R(\theta)$ is well defined.
	\end{proof}
	
	By Proposition~\ref{prop:sleploc}, the refined and osculating statistics coincide to first order. They differ at second order: for stationary fields $S_u^{\rm SL}/\St_u=1+N\bar\varkappa_4y/(12u^2)+O_P(u^{-3})$, so the refinement enlarges the osculating ellipsoid by exactly the amount by which the true cluster exceeds it, and the refined and true statistics agree to relative order $u^{-3}$ (Theorem~\ref{thm:slepacc}). The refinement thus improves the Kac--Rice laws of Theorem~\ref{thm:KR} by a full order, at the cost of $J$ one-dimensional root findings per Monte Carlo draw. It does not capture the random residual $X^\circ$ of the Slepian model, whose effect is of order $u^{-3}$, nor neighbouring peaks that merge with the cluster, whose effect is exponentially small in $u^2$ but visible at moderate thresholds (Section~\ref{sec:sim}).
	
	\section{Second-order asymptotics}\label{sec:rates}
	
	This section contains the main contributions of the paper. Theorems~\ref{thm:asydist} and \ref{thm:limit} are first-order statements: the Kac--Rice laws $F_u$, $G_u$, the Weibull limit laws and the true peak-conditional laws all agree as $u\to\infty$. We now derive the next order of each difference. Section~\ref{sec:rate91} compares the exact law of the osculating statistics with the Weibull limit law, Section~\ref{sec:geom} compares the true and osculating statistics, and Section~\ref{sec:truerate} combines the two for the true laws and analyses the finite-threshold approximation of Friston et~al.~\citep{Friston1994}; Section~\ref{sec:slepacc} shows that the Slepian refinement of Section~\ref{sec:slepian} is accurate to third order.
	
	It is convenient to measure extent and mass on the scale on which the Weibull limit laws are standard exponential, that is, to apply the transformation $w\mapsto(w/b)^a$ of Remark~\ref{rem:weibull}. Let
	\begin{equation}\label{eq:Vk}
		V^{(N)}=\Big(\frac{u^N\St_u(t_0)\,|\La|^{1/2}}{\omega_N2^{N/2}}\Big)^{2/N},\qquad
		V^{(N+2)}=\Big(\frac{(N+2)\,u^{N+1}\Mt_u(t_0)\,|\La|^{1/2}}{\omega_N2^{N/2+1}}\Big)^{2/(N+2)},
	\end{equation}
	and, for $k\in\{N,N+2\}$, define $V^{(k)}_{\rm SL}$ and $V^{(k)}_{\rm true}$ by the same
	formulas with $(\St_u,\Mt_u)$ replaced by $(S_u^{\rm SL},M_u^{\rm SL})$ and $(S_u,M_u)$,
	respectively. By Theorem~\ref{thm:limit}, under $\Pu$ each of these converges in distribution to $\mathrm{Exp}(1)$, and the Weibull limit laws \eqref{eq:limS}--\eqref{eq:limM} read $\Pu(V>v)\approx e^{-v}$; moreover $\Pu(V^{(N)}>v)=F_u(s)$ and $\Pu(V^{(N+2)}>v)=G_u(m)$ when $s$, $m$ and $v$ are related by \eqref{eq:Vk}. Throughout, $y=u(X(t_0)-u)$ is the scaled overshoot and $\Det=\La^{-1/2}\De\La^{-1/2}$.
	
	\subsection{The exact Palm law versus the Weibull limit law}\label{sec:rate91}
	
	\begin{theorem}\label{thm:rate}
		Let Assumptions~\ref{ass:basic} and \ref{ass:smooth} hold, fix $t_0\in T$, and let $\tau^2=\Var(\tr\Det)$ and ${\upsilon^2}=\E\tr(\Det^2)$. For $k\in\{N,N+2\}$ and every compact $K\subset[0,\infty)$,
		\[
		\sup_{v\in K}\Big|\log\Pu\big(V^{(k)}>v\big)+v-\frac{c_k(v)}{u^2}\Big|=O(u^{-4}),
		\]
		where
		\begin{equation}\label{eq:ck}
			c_k(v)=v^2\Big(\frac{\tau^2}{2k^2}-\frac Nk-\frac12\Big)+v\Big(N-1+\frac{{\upsilon^2}}{2k}-\frac{\tau^2}{k}-\frac{\tau^2}{2k^2}\Big).
		\end{equation}
		In particular the Kac--Rice laws and the Weibull limit laws differ by $O(u^{-2})$, with leading term $e^{-v}c_k(v)u^{-2}$ whenever $c_k\not\equiv0$; the expansion has no term of order $u^{-1}$, and none of order $u^{-3}$.
	\end{theorem}
	
	\begin{proof}
		\emph{Palm density.} As in the proof of Theorem~\ref{thm:equiv}(i), under $\Pu$ the pair $(y,\Det)$, $y>0$, has a density proportional to
		\[
		p_u(y,\Det)=\det(I_N+A)\,\one\{I_N+A\succ0\}\,e^{-y-y^2/(2u^2)}\,p_{\Det}(\Det),\qquad A=\frac{y}{u^2}I_N-\frac{\Det}{u},
		\]
		where $p$ is the centred Gaussian density of $\Det$; this uses $X(t_0)=u+y/u$, $\det(X(t_0)I_N-\Det)=u^N\det(I_N+A)$ and $\phi(u+y/u)=\phi(u)e^{-y-y^2/(2u^2)}$. Substituting $X(t_0)-u=y/u$ in \eqref{eq:St}--\eqref{eq:Mt} gives $V^{(k)}=y\det(I_N+A)^{-1/k}$ for both $k=N$ and $k=N+2$.
		
		\emph{Truncation.} Let $\Omega_u=\{\|\Det\|\le u^{1/4},\ y\le u^{1/2}\}$. Because $\Det$ is Gaussian, $y$ has an exponential tail under $p_u$ and the weight is polynomial, the $p_u$-mass of $\Omega_u^c$ is $O(e^{-cu^{1/2}})$, which is negligible. On $\Omega_u$, $\|A\|\le2u^{-3/4}$, so $I_N+A\succ0$ and all expansions below converge.
		
		\emph{Expansion.} Write $U=\tr\Det$, $U_2=\tr(\Det^2)$ and $e_2=(U^2-U_2)/2$. On $\Omega_u$,
		\begin{align*}
			\det(I_N+A)\,e^{-y^2/(2u^2)}&=1-\frac Uu+\frac{Ny+e_2-y^2/2}{u^2}+\varrho_1,\\
			-\frac1k\log\det(I_N+A)&=\frac{U}{ku}+\frac{U_2/2-Ny}{ku^2}+\varrho_2 .
		\end{align*}
		Both expansions are power series in $\Det/u$ and $y/u^2$. A monomial $(\Det/u)^i(y/u^2)^j$ has order $u^{-i-2j}$, so every term of order $u^{-3}$ has odd degree $i\in\{1,3\}$ in $\Det$. Hence each $\varrho_j$ is the sum of a polynomial that is odd in $\Det$ with coefficients $O(u^{-3})$ and a remainder bounded by $C(1+y+\|\Det\|)^mu^{-4}$. It follows that $\{V^{(k)}>v\}=\{y>v(1-\varepsilon)\}$ with
		\[
		\varepsilon=\frac au-\frac{a^2-b}{u^2}+\varrho_3,\qquad a=\frac Uk,\qquad b=\frac{U_2}{2k}+\frac{U^2}{2k^2}-\frac{Nv}{k},
		\]
		where $\varrho_3$ has the same structure (in $b$, $y$ was replaced by $v$; the error is odd at order $u^{-3}$).
		
		\emph{Integration in $y$.} Since $\int_c^\infty y^je^{-y}dy=e^{-c}P_j(c)$ with $P_0=1$, $P_1(c)=c+1$, $P_2(c)=c^2+2c+2$, and $e^{v\varepsilon}=1+v\varepsilon+\frac12v^2\varepsilon^2+\cdots$,
		\[
		\int_0^\infty p_u(y,\Det)\one\{V^{(k)}>v\}\,dy=e^{-v}p_{\Det}(\Det)\Big[1+\frac{va-U}{u}+\frac{\mathcal P(v,\Det)}{u^2}+\varrho_4\Big],
		\]
		\[
		\mathcal P(v,\Det)=-v(a^2-b)+\frac{v^2a^2}2-vaU+N(v+1)+e_2-\frac{v^2+2v+2}2,
		\]
		where $\varrho_4$ is odd in $\Det$ at order $u^{-3}$ and $O((1+\|\Det\|)^mu^{-4})$ otherwise, uniformly in $v\in K$.
		
		\emph{Integration in $\Det$.} Odd moments of the centred Gaussian $\Det$ vanish, so the $u^{-1}$ and $u^{-3}$ terms disappear. Moreover $\E a=0$, $\E a^2=\tau^2/k^2$, $\E aU=\tau^2/k$, $\E b={\upsilon^2}/(2k)+\tau^2/(2k^2)-Nv/k$ and $\E e_2=(\tau^2-{\upsilon^2})/2$. The numerator is therefore $e^{-v}[1+\E \mathcal P(v,\Det)/u^2+O(u^{-4})]$ and the normalizing constant is the same expression at $v=0$. Taking logarithms, $\log\Pu(V^{(k)}>v)=-v+[\E \mathcal P(v,\Det)-\E \mathcal P(0,\Det)]/u^2+O(u^{-4})$, and collecting terms gives \eqref{eq:ck}.
	\end{proof}
	
	\begin{corollary}\label{cor:kolm}
		Under the assumptions of Theorem~\ref{thm:rate}, for $k\in\{N,N+2\}$,
		\[
		\sup_{v\ge0}\big|\Pu(V^{(k)}>v)-e^{-v}\big|=\frac{\sup_{v\ge0}e^{-v}|c_k(v)|}{u^2}+o(u^{-2}).
		\]
	\end{corollary}
	
	\begin{proof}
		The expansion in the proof of Theorem~\ref{thm:rate} holds in the absolute form $\Pu(V^{(k)}>v)=e^{-v}(1+c_k(v)u^{-2})+O((1+v)^me^{-v}u^{-4})$ uniformly for $0\le v\le C\log u$, because $v\varepsilon\to0$ uniformly there. For larger $v$, note that on $\{\|\Det\|\le u/2\}$ we have $\det(I_N+A)\ge2^{-N}$, hence $V^{(k)}\le2^{N/k}y$, while $\Pu(y>w)\le C(1+w)^Ne^{-w}$ and $\Pu(\|\Det\|>u/2)=O(e^{-cu^2})$. Thus $\Pu(V^{(k)}>v)=O(u^{-3})$ for $v\ge C\log u$ with $C$ large, and the same holds for $e^{-v}$.
	\end{proof}
	
	For the Gaussian covariance $r(t)=e^{-\|t\|^2/(4\gamma^2)}$, Corollary~\ref{cor:GOE} gives $\tau^2=2N$ and ${\upsilon^2}=N(N+1)$, so
	\begin{align*}
		c_N(v)&=v^2\Big(\frac1N-\frac32\Big)+v\Big(\frac{3N-5}{2}-\frac1N\Big),\\
		c_{N+2}(v)&=v^2\Big(\frac{N}{(N+2)^2}-\frac{N}{N+2}-\frac12\Big)+v\Big(N-1+\frac{N(N+1)}{2(N+2)}-\frac{2N}{N+2}-\frac{N}{(N+2)^2}\Big).
	\end{align*}
	For extent this is $-\frac12v^2-2v$, $-v^2$ and $-\frac76v^2+\frac53v$ in one, two and three dimensions; for mass it is $-\frac{13}{18}v^2-\frac49v$, $-\frac78v^2+\frac58v$ and $-\frac{49}{50}v^2+\frac{47}{25}v$. Since $c_k(v)<0$ for large $v$, the Kac--Rice laws are lighter-tailed than the limit laws, as observed in Section~\ref{sec:sim}. We checked Theorem~\ref{thm:rate} numerically. In one dimension, with the exact formula \eqref{eq:1Dtail}, $u^2(\log F_u+v)$ equals $-1.128$, $-2.508$, $-6.01$ and $-10.48$ at $u=20$ and $v=0.5,1,2,3$, against $c_1(v)=-1.125$, $-2.5$, $-6$, $-10.5$; the discrepancy decreases by a factor of four from $u=10$ to $u=20$, as the $O(u^{-4})$ remainder implies. In two and three dimensions and for the mass, Monte Carlo evaluation at $u=8$ agrees with $c_k$ to within the Monte Carlo and $O(u^{-2})$ error.
	
	\subsection{The geometric error}\label{sec:geom}
	
	Theorem~\ref{thm:equiv}(ii) bounds the relative difference between the true and osculating statistics by $O_P(u^{-\eta'})$, or $O_P(u^{-1})$ for sample paths of class $C^3$. This bound is not sharp: along a ray in direction $\theta$, the cubic Taylor term $\frac16\nabla^3X(t_0)[\theta,\theta,\theta]$ is odd in $\theta$, so its first-order effect on the volume of the cluster integrates to zero over the sphere. For stationary fields the leading correction comes from the quartic term of the conditional mean of the field near the peak, and its coefficient involves the following averaged fourth spectral moment. Let $\mathrm{Unif}_{N-1}$ be the uniform probability measure on $\mathbb S^{N-1}$ (for $N=1$, on $\{\pm1\}$) and define
	\begin{equation}\label{eq:kappa4}
		\bar\varkappa_4=\int_{\mathbb S^{N-1}}\E\Big[\big(\theta^\top\La^{-1/2}\nabla^2X(t_0)\La^{-1/2}\theta\big)^2\Big]\,\mathrm{Unif}_{N-1}(d\theta).
	\end{equation}
	For a stationary field, $\E[(\theta^\top\La^{-1/2}\nabla^2X\La^{-1/2}\theta)^2]$ is the fourth spectral moment of the whitened field in direction $\theta$, whose second spectral moment in every direction is $1$.
	
	\begin{lemma}\label{lem:kappa4}
		If $X$ is stationary and satisfies Assumptions~\ref{ass:basic} and \ref{ass:smooth}, then $\bar\varkappa_4=(\tau^2+N^2+2{\upsilon^2}+2N)/(N(N+2))$, with $\tau^2=\Var(\tr\Det)$ and ${\upsilon^2}=\E\tr(\Det^2)$ as in Theorem~\ref{thm:rate}. Moreover ${\upsilon^2}=\tau^2+N(N-1)$, so that $\bar\varkappa_4=3(\tau^2+N^2)/(N(N+2))$. In particular $\bar\varkappa_4=3$ for every Gaussian covariance, $\bar\varkappa_4=3/\kappa^2$ for isotropic fields, and $\bar\varkappa_4=\la_2/\la_1^2$ for $N=1$.
	\end{lemma}
	
	\begin{proof}
		For a symmetric matrix $A$, $\int(\theta^\top A\theta)^2\,\mathrm{Unif}_{N-1}(d\theta)=((\tr A)^2+2\tr(A^2))/(N(N+2))$, because $\int\theta_i\theta_j\theta_k\theta_l\,\mathrm{Unif}_{N-1}(d\theta)=(\delta_{ij}\delta_{kl}+\delta_{ik}\delta_{jl}+\delta_{il}\delta_{jk})/(N(N+2))$. Let $\mathcal H=\La^{-1/2}\nabla^2X(t_0)\La^{-1/2}$. By Lemma~\ref{lem:hessian} and stationarity, $\mathcal H=-X(t_0)I_N+\Det$ with $\Det$ centred and independent of $X(t_0)$, so $\E(\tr\mathcal H)^2=\tau^2+N^2$ and $\E\tr(\mathcal H^2)={\upsilon^2}+N$, which gives the formula. By stationarity, $\E[\mathcal H_{ij}\mathcal H_{kl}]$ is a fourth derivative at the origin of the covariance of the whitened field and is therefore symmetric in $(i,j,k,l)$; hence $\E\tr(\mathcal H^2)=\sum_{i,j}\E\mathcal H_{ij}^2=\sum_{i,j}\E[\mathcal H_{ii}\mathcal H_{jj}]=\E(\tr\mathcal H)^2$, that is, ${\upsilon^2}+N=\tau^2+N^2$. For Gaussian covariances $\tau^2=2N$ and ${\upsilon^2}=N(N+1)$ (Corollary~\ref{cor:GOE}). For isotropic fields, $\Det=(\sqrt2/\kappa)\mathbf M$ with $\mathbf M\sim\GOI(c_\kappa)$ and $c_\kappa=(1-\kappa^2)/2$ (proof of Corollary~\ref{cor:GOE}), so $\tau^2+2{\upsilon^2}=2N(N+2)(1+c_\kappa)/\kappa^2$ and $\bar\varkappa_4=2(1+c_\kappa)/\kappa^2+1=3/\kappa^2$. For $N=1$, $\tau^2={\upsilon^2}=\sigma^2/\la_1^2=\la_2/\la_1^2-1$.
	\end{proof}
	
	\begin{theorem}\label{thm:geom}
		Let Assumptions~\ref{ass:basic} and \ref{ass:smooth} hold and fix $t_0\in T$, and let $y=u(X(t_0)-u)$. There are events $\mathcal L'_u$ with $\Pu(\mathcal L_u'^c)=O(e^{-cu^{1/2}})$ and random variables $Z_u$ (generic: they may differ between the extent and the mass and between statements) with $\sup_u\Eu[|Z_u|^q\one_{\mathcal L'_u}]<\infty$ for every $q\ge1$ such that, on $\mathcal L'_u$, the following hold.
		\begin{enumerate}[label=(\roman*),leftmargin=2em]
			\item If, in addition, the sample paths of $X$ are of class $C^4$, then
			\[
			\frac{S_u(t_0)}{\St_u(t_0)}=1+\frac{Z_u}{u^2},\qquad\frac{M_u(t_0)}{\Mt_u(t_0)}=1+\frac{Z_u}{u^2}.
			\]
			\item If, in addition, $X$ is stationary with sample paths of class $C^5$, then
			\[
			\frac{S_u(t_0)}{\St_u(t_0)}=1+\frac{N\bar\varkappa_4}{12}\,\frac{y}{u^2}+\frac{Z_u}{u^3},\qquad
			\frac{M_u(t_0)}{\Mt_u(t_0)}=1+\frac{N(N+2)\bar\varkappa_4}{12(N+4)}\,\frac{y}{u^2}+\frac{Z_u}{u^3}.
			\]
		\end{enumerate}
	\end{theorem}
	
	\begin{proof}
		\emph{Setting and good event.} Work in whitened coordinates $\tilde t=\La^{1/2}(t-t_0)$ and let $\widetilde X(\tilde t)=X(t_0+\La^{-1/2}\tilde t)$, $x=X(t_0)$ and $h=x-u=y/u$, so that $\nabla^2\widetilde X(0)=-(xI_N-\Det)$. Since $S_u$, $\St_u$, $M_u$ and $\Mt_u$ all scale by $|\La|^{-1/2}$, it suffices to work with $\widetilde X$. By \eqref{eq:slepdec}, on a ball $\|\tilde t\|\le{R_2}$,
		\begin{equation}\label{eq:slepwhite}
			\widetilde X(\tilde t)=x\,\tilde r(\tilde t)+\widetilde{\mathbf B}(\tilde t)[\Det]+\widetilde X^\circ(\tilde t),\qquad\tilde r(\tilde t)=r(t_0+\La^{-1/2}\tilde t,\,t_0),
		\end{equation}
		with $\widetilde X^\circ$ independent of $(x,\Det)$ under $\Pu$. Let $\Theta_j=\sup_{\|\tilde t\|\le{R_2}}\|\nabla^j\widetilde X^\circ(\tilde t)\|$ for the orders $j$ available, and let $\mathcal L'_u=\mathcal L_u\cap\{y\le u^{1/2},\ \|\Det\|\le u^{1/4},\ \Theta_j\le u^{1/4}\ \text{for all }k\}$, with $\mathcal L_u$ from Theorem~\ref{thm:local}. Under $\Pu$ the density of $y$ is bounded by $C(1+y)^Ne^{-y}$ (proof of Theorem~\ref{thm:equiv}(i)), $\Det$ has Gaussian tails, and the $\Theta_j$ have Gaussian tails by the Borell--TIS inequality; hence $\Pu(\mathcal L_u'^c)=O(e^{-cu^{1/2}})$. Below, $Z$ denotes a generic random variable bounded on $\mathcal L'_u$ by a polynomial in $1+y+\|\Det\|+\sum_j\Theta_j$; all such variables have bounded moments under $\Pu$.
		
		\emph{Ray expansion.} By Theorem~\ref{thm:local}, on $\mathcal L'_u$ the cluster is star-shaped about $0$ and meets each ray $\{r\theta:r\ge0\}$ in a segment $[0,R(\theta)]$. Let $\varpi(\theta)=x-\theta^\top\Det\theta$, so that the osculating ellipsoid has squared radius $\varsigma(\theta)=2h/\varpi(\theta)$ in direction $\theta$, and write $R(\theta)^2=\varsigma(\theta)(1+\varepsilon(\theta))$. On $\mathcal L'_u$ we have $\varpi\ge x/2$ and $\varsigma\le4y/u^2$, and the sandwich argument in the proof of Theorem~\ref{thm:equiv}(ii) gives $|\varepsilon|\le\frac12$ for large $u$. Let $X^{(j)}_\theta=\nabla^j\widetilde X(0)[\theta,\dots,\theta]$ and let $\overline\Theta_j=\sup_{\|\tilde t\|\le{R_2}}\|\nabla^j\widetilde X(\tilde t)\|$; by \eqref{eq:slepwhite}, $\overline\Theta_j\le C(x+\|\Det\|)+\Theta_j$. Taylor's formula along the ray and the identity $\frac12\varpi\varsigma=h$ turn $\widetilde X(R(\theta)\theta)=u$ into
		\begin{equation}\label{eq:epsexp}
			\varepsilon=\frac{X^{(3)}_\theta\varsigma^{1/2}}{3\varpi}(1+\varepsilon)^{3/2}+\frac{X^{(4)}_\theta\varsigma}{12\varpi}(1+\varepsilon)^2+\varepsilon_{\rm rem},\qquad|\varepsilon_{\rm rem}|\le C\,\frac{\overline\Theta_5\varsigma^{3/2}}{\varpi},
		\end{equation}
		when $X$ has $C^5$ paths. When only $C^4$ paths are available, the same identity holds without the $X^{(4)}_\theta$ term and with $|\varepsilon_{\rm rem}|\le C\overline\Theta_4\varsigma/\varpi$. Since $\overline\Theta_j\le Z u$, $\varsigma\le Zu^{-2}$ and $\varpi\ge u/2$, we have $\overline\Theta_5\varsigma^{3/2}/\varpi\le Zu^{-3}$ and $\overline\Theta_4\varsigma/\varpi\le Zu^{-2}$.
		
		The extent and mass are given in polar coordinates by
		\[
		S=\frac1N\int_{\mathbb S^{N-1}}R(\theta)^N\,d\theta,\qquad
		M=\int_{\mathbb S^{N-1}}\int_0^{R(\theta)}\big(\widetilde X(r\theta)-u\big)r^{N-1}\,dr\,d\theta,
		\]
		and $\St$, $\Mt$ by the same formulas for the osculating paraboloid $x-\frac12\varpi(\theta)r^2$, whose radius is $\varsigma(\theta)^{1/2}$. Note that $\varpi(-\theta)=\varpi(\theta)$, so $\varsigma$ is even, while $X^{(3)}_{-\theta}=-X^{(3)}_\theta$.
		
		\emph{Part (i).} By \eqref{eq:slepwhite}, $|X^{(3)}_\theta|\le C(x+\|\Det\|)+\Theta_3\le Zu$, so $\varepsilon_3:=X^{(3)}_\theta\varsigma^{1/2}/(3\varpi)$ satisfies $|\varepsilon_3|\le Zu^{-1}$, and \eqref{eq:epsexp} gives $\varepsilon=\varepsilon_3+Zu^{-2}$. Hence $(1+\varepsilon)^{N/2}=1+\frac N2\varepsilon_3+Zu^{-2}$. Since $\varepsilon_3$ is odd and $\varsigma^{N/2}$ is even, $\int\varsigma^{N/2}\varepsilon_3\,d\theta=0$, and therefore $S/\St=1+Zu^{-2}$. For the mass, substitute $r^2=\varsigma(\theta)w$ along each ray: then $r^{N-1}dr=\frac12\varsigma^{N/2}w^{N/2-1}dw$ and $\widetilde X-u=h(1-w+\varepsilon_3w^{3/2})+hZu^{-2}$ on $[0,1+\varepsilon]$. Because the leading integrand $(1-w)w^{N/2-1}$ vanishes at $w=1$, the change of the upper limit from $1$ to $1+\varepsilon$ contributes $O(\varepsilon^2)=Zu^{-2}$, and the $\varepsilon_3$-term is odd in $\theta$ and integrates to zero. Hence $M/\Mt=1+Zu^{-2}$.
		
		\emph{Part (ii).} Let $X$ be stationary. Then $\tilde r$ is even, so $\nabla^3\tilde r(0)=0$. Moreover $\widetilde{\mathbf B}(\tilde t)$ is built from the covariances of $\widetilde X(\tilde t)$ with $\widetilde X(0)$ and with $\Det=\nabla^2\widetilde X(0)+\widetilde X(0)I_N$, which are even in $\tilde t$, so $\nabla^3\widetilde{\mathbf B}(0)=0$. Hence $X^{(3)}_\theta=\nabla^3\widetilde X^\circ(0)[\theta^{\otimes3}]$ and $|\varepsilon_3|\le Zu^{-2}$. Similarly
		\[
		X^{(4)}_\theta=x\,\varkappa_4(\theta)+L_4(\theta),\qquad\varkappa_4(\theta)=\nabla^4\tilde r(0)[\theta^{\otimes4}]=\E\big[(\theta^\top\nabla^2\widetilde X(0)\theta)^2\big],\qquad|L_4|\le Z,
		\]
		where we used $\partial_{ijkl}\tilde r(0)=\E[\widetilde X_{ij}(0)\widetilde X_{kl}(0)]$. Iterating \eqref{eq:epsexp} once gives $\varepsilon=\varepsilon_3+\varepsilon_4+Zu^{-3}$ with $\varepsilon_4=X^{(4)}_\theta\varsigma/(12\varpi)$, because $\varepsilon_3^2$, $\varepsilon_3\varepsilon_4$ and $\varepsilon_4^2$ are $O(Zu^{-4})$. Since $x\varsigma/(12\varpi)=xh/(6\varpi^2)$, $\varpi=x(1+O(\|\Det\|/u))$ and $h/x=y/u^2+Zu^{-4}$, we get
		\[
		\varepsilon_4(\theta)=\varkappa_4(\theta)\,\frac{y}{6u^2}+\frac{Z}{u^3}.
		\]
		For the extent, $(1+\varepsilon)^{N/2}=1+\frac N2(\varepsilon_3+\varepsilon_4)+Zu^{-3}$, the odd term $\varepsilon_3$ integrates to zero, and the weights $\varsigma(\theta)^{N/2}=(2h/x)^{N/2}(1+O(\|\Det\|/u))$ are uniform up to a relative error $Zu^{-1}$. Therefore
		\[
		\frac S\St=1+\frac N2\cdot\frac{y}{6u^2}\int\varkappa_4\,d\mathrm{Unif}_{N-1}+\frac Z{u^3}=1+\frac{N\bar\varkappa_4}{12}\frac{y}{u^2}+\frac Z{u^3},
		\]
		by \eqref{eq:kappa4}. For the mass, along each ray $\widetilde X-u=h(1-w+\varepsilon_3w^{3/2}+\varepsilon_4w^2)+hZu^{-3}$ on $[0,1+\varepsilon]$; the change of the upper limit contributes $O(\varepsilon^2)=Zu^{-4}$, the $\varepsilon_3$-term integrates to zero, and
		\[
		\frac{\int_0^1w^{N/2+1}dw}{\int_0^1(1-w)w^{N/2-1}dw}=\frac{2/(N+4)}{4/(N(N+2))}=\frac{N(N+2)}{2(N+4)}.
		\]
		Hence $M/\Mt=1+\frac{N(N+2)}{2(N+4)}\cdot\frac{\bar\varkappa_4y}{6u^2}+Zu^{-3}$, which is the claim.
	\end{proof}
	
	For the Gaussian covariance, $\bar\varkappa_4=3$ and the coefficients in (ii) are $\frac N4$ and $\frac{N(N+2)}{4(N+4)}$; Theorem~\ref{thm:slepacc} below shows that the Slepian refinement of Section~\ref{sec:slepian} reproduces them for every stationary field. For the cosine process of Example~\ref{ex:cosine}, $\bar\varkappa_4=\la_2/\la_1^2=1$, a third of the Gaussian value, in agreement with the expansion of its exact law in Corollary~\ref{cor:true} below.
	
	\subsection{Second-order expansion of the true laws}\label{sec:truerate}
	
	We now combine Theorems~\ref{thm:rate} and \ref{thm:geom}. Write $V^{(k)}_{\rm true}$ for the statistics \eqref{eq:Vk} computed from the true extent and mass, and let
	\[
	g_N=\frac{\bar\varkappa_4}{6},\qquad g_{N+2}=\frac{N\bar\varkappa_4}{6(N+4)}.
	\]
	The following lemma transfers relative perturbations of $V^{(k)}$ to its distribution function.
	
	\begin{lemma}\label{lem:perturb}
		Let Assumptions~\ref{ass:basic} and \ref{ass:smooth} hold, let $k\in\{N,N+2\}$, $\alpha>0$ and $g\ge0$, and let $V'=V^{(k)}(1+gy/u^2)$. Suppose that $W$ satisfies $|W-V'|\le Zu^{-\alpha}V^{(k)}$ on events $\mathcal L'_u$ with $\Pu(\mathcal L_u'^c)=O(u^{-q})$ for every $q$, where $\sup_u\Eu[|Z|^q\one_{\mathcal L'_u}]<\infty$ for every $q$. Then for every $\delta>0$,
		\[
		\sup_{v\ge0}\big|\Pu(W>v)-\Pu(V'>v)\big|=O(u^{-\alpha+\delta}).
		\]
	\end{lemma}
	
	\begin{proof}
		On $\mathcal L'_u\cap\{Z\le u^{\delta}\}$ we have $|W-V'|\le2u^{-\alpha+\delta}V'$ for large $u$, so
		\[
		\big|\Pu(W>v)-\Pu(V'>v)\big|\le\Pu(\mathcal L_u'^c)+\Pu\big(\{Z>u^\delta\}\cap \mathcal L'_u\big)+\Pu\big(|V'-v|\le3vu^{-\alpha+\delta}\big).
		\]
		By Markov's inequality the second term is $O(u^{-\alpha})$ once $q\ge\alpha/\delta$. For the third, recall from the proof of Theorem~\ref{thm:rate} that $V^{(k)}=y\det(I_N+A)^{-1/k}$ with $A=(y/u^2)I_N-\Det/u$, and that under $\Pu$ the pair $(y,\Det)$ has a density proportional to $p_u(y,\Det)\le C(1+y+\|\Det\|)^Ne^{-y}p_{\Det}(\Det)$. On $\{\|\Det\|\le u^{1/4},\,y\le u^{1/2}\}$, whose complement has probability $O(u^{-q})$ for every $q$, the map $y\mapsto V'$ is $C^1$ with derivative at least $\frac12$ for large $u$. Hence $V'$ restricted to this event has a density bounded by $C(1+v)^Ne^{-v/2}$, and $\Pu(|V'-v|\le3vu^{-\alpha+\delta})\le Cu^{-\alpha+\delta}\sup_{v\ge0}v(1+v)^Ne^{-v/4}=O(u^{-\alpha+\delta})$, uniformly in $v$.
	\end{proof}
	
	\begin{theorem}\label{thm:true}
		Let Assumptions~\ref{ass:basic} and \ref{ass:smooth} hold, fix $t_0\in T$ and $k\in\{N,N+2\}$.
		\begin{enumerate}[label=(\roman*),leftmargin=2em]
			\item If, in addition, the sample paths of $X$ are of class $C^4$, then for every $\delta>0$,
			\[
			\sup_{v\ge0}\big|\Pu(V^{(k)}_{\rm true}>v)-\Pu(V^{(k)}>v)\big|=O(u^{-2+\delta}),\qquad\sup_{v\ge0}\big|\Pu(V^{(k)}_{\rm true}>v)-e^{-v}\big|=O(u^{-2+\delta}).
			\]
			Equivalently, the Kac--Rice laws $F_u,G_u$ and the Weibull limit laws \eqref{eq:limS}--\eqref{eq:limM} approximate the peak-conditional laws of $S_u(t_0)$ and $M_u(t_0)$ with error $O(u^{-2+\delta})$, uniformly in $s$ and $m$. This gives the rate in Theorem~\ref{thm:asydist}.
			\item If, in addition, $X$ is stationary with sample paths of class $C^5$, then for every compact $K\subset[0,\infty)$ and every $\delta>0$,
			\begin{equation}\label{eq:truerate}
				\sup_{v\in K}\Big|\log\Pu\big(V^{(k)}_{\rm true}>v\big)+v-\frac{c_k(v)+g_kv^2}{u^2}\Big|=O(u^{-3+\delta}).
			\end{equation}
		\end{enumerate}
	\end{theorem}
	
	\begin{proof}
		(i) Raising the identities of Theorem~\ref{thm:geom}(i) to the power $2/k$ gives $V^{(k)}_{\rm true}=V^{(k)}(1+Zu^{-2})$ on $\mathcal L'_u$. Lemma~\ref{lem:perturb} with $g=0$ and $\alpha=2$ gives the first bound, and Corollary~\ref{cor:kolm} gives the second. The statements for $S_u$ and $M_u$ follow because \eqref{eq:Vk} is a strictly increasing transformation.
		
		(ii) By Theorem~\ref{thm:geom}(ii), $V^{(k)}_{\rm true}=V^{(k)}(1+g_ky/u^2)+Zu^{-3}V^{(k)}$ on $\mathcal L'_u$: for the extent, $\frac2N\cdot\frac{N\bar\varkappa_4}{12}=g_N$, and for the mass, $\frac{2}{N+2}\cdot\frac{N(N+2)\bar\varkappa_4}{12(N+4)}=g_{N+2}$; the square of the correction is absorbed into $Zu^{-3}$ because $y^2/u^4\le u^{-3}$ on $\mathcal L'_u$. By Lemma~\ref{lem:perturb} with $\alpha=3$, $\log\Pu(V^{(k)}_{\rm true}>v)=\log\Pu(V'>v)+O(u^{-3+\delta})$ uniformly on $K$, where $V'=V^{(k)}(1+g_ky/u^2)$; here we use that $\Pu(V'>v)$ is bounded away from zero on $K$. It remains to expand $\log\Pu(V'>v)$. In the proof of Theorem~\ref{thm:rate}, the factor $1+g_ky/u^2$ replaces $b$ by $b+g_ky$ in the threshold $\{y>v(1-\varepsilon)\}$, and since $y=v+O(u^{-1})$ at the threshold, it adds $v\cdot g_kv$ to $\E \mathcal P(v,\Det)$ and nothing to $\E \mathcal P(0,\Det)$. Hence $c_k(v)$ is replaced by $c_k(v)+g_kv^2$. The new terms of order $u^{-3}$ need not be odd in $\Det$, so the remainder is $O(u^{-3})$, and \eqref{eq:truerate} follows.
	\end{proof}

	\begin{corollary}\label{cor:true}
		Let Assumptions~\ref{ass:basic} and \ref{ass:smooth} hold, let $X$ be stationary with sample paths of class $C^5$, and let $k\in\{N,N+2\}$.
		\begin{enumerate}[label=(\alph*),leftmargin=2em]
			\item \emph{Second-order error of the Weibull limit laws:}
			\[
			\sup_{v\ge0}\big|\Pu(V^{(k)}_{\rm true}>v)-e^{-v}\big|=\frac{{C^{\rm lim}_k}}{u^2}+o(u^{-2}),\qquad{C^{\rm lim}_k}=\sup_{v\ge0}e^{-v}\big|c_k(v)+g_kv^2\big|.
			\]
			The order $u^{-2}$ is exact when ${C^{\rm lim}_k}>0$, that is, unless $c_k(v)+g_kv^2\equiv0$ (Remark~\ref{rem:cancel}).
			\item \emph{The osculating ellipsoid law has error of order $u^{-2}$:}
			\[
			\sup_{v\ge0}\big|\Pu(V^{(k)}_{\rm true}>v)-\Pu(V^{(k)}>v)\big|=\frac{4g_ke^{-2}}{u^2}+o(u^{-2}).
			\]
			\item \emph{The Slepian refinement is accurate to third order:} $\sup_{v\ge0}|\Pu(V^{(k)}_{\rm true}>v)-\Pu(V^{(k)}_{\rm SL}>v)|=O(u^{-3+\delta})$ for every $\delta>0$, by Theorem~\ref{thm:slepacc} below, which does not require stationarity.
			\item \emph{Second-order closed form:} uniformly for $v$ in compact sets,
			\[
			\Pu\big(V^{(k)}_{\rm true}>v\big)=\exp\Big\{-v+\frac{c_k(v)+g_kv^2}{u^2}\Big\}+O(u^{-3+\delta}).
			\]
		\end{enumerate}
	\end{corollary}
	
	\begin{proof}
		Part (d) is a restatement of \eqref{eq:truerate}. For (a) and (b), let $V'=V^{(k)}(1+g_ky/u^2)$. By the proof of Theorem~\ref{thm:true}(ii) (Lemma~\ref{lem:perturb} with $\alpha=3$), $\sup_{v\ge0}|\Pu(V^{(k)}_{\rm true}>v)-\Pu(V'>v)|=O(u^{-3+\delta})$; this bound is uniform in $v$ and needs no weighting. Next, the expansions in the proofs of Theorem~\ref{thm:rate} and Theorem~\ref{thm:true}(ii) hold in absolute form uniformly for $0\le v\le C\log u$, because $v\varepsilon\to0$ uniformly there:
		\begin{align*}
			\Pu(V^{(k)}>v)&=e^{-v}\Big(1+\frac{c_k(v)}{u^2}\Big)+O\Big(\frac{(1+v)^me^{-v}}{u^4}\Big),\\ \Pu(V'>v)&=e^{-v}\Big(1+\frac{c_k(v)+g_kv^2}{u^2}\Big)+O\Big(\frac{(1+v)^me^{-v}}{u^3}\Big).
		\end{align*}
		For $v\ge C\log u$ with $C$ large, $\Pu(V^{(k)}>v)$, $\Pu(V'>v)$ and $e^{-v}$ are all $O(u^{-3})$, by the tail bound in the proof of Corollary~\ref{cor:kolm} and because $V'\le2V^{(k)}$ on $\{y\le u^2/g_k\}$, whose complement has exponentially small probability. Combining the three estimates, uniformly in $v\ge0$,
		\[
		\Pu(V^{(k)}_{\rm true}>v)=e^{-v}+\frac{e^{-v}(c_k(v)+g_kv^2)}{u^2}+O(u^{-3+\delta}),\qquad\Pu(V^{(k)}>v)=e^{-v}+\frac{e^{-v}c_k(v)}{u^2}+O(u^{-3}).
		\]
		Taking suprema gives (a) and (b), with $\sup_{v\ge0}v^2e^{-v}=4e^{-2}$. Part (c) is \eqref{eq:slepkolm}.
	\end{proof}
	
	\begin{remark}[Explicit coefficients]\label{rem:coef}
		For the Gaussian covariance, $g_N=\frac12$ and $g_{N+2}=\frac{N}{2(N+4)}$, and $c_k(v)+g_kv^2$ equals $-2v$, $-\frac12v^2$ and $\frac53v-\frac23v^2$ for the extent and $-\frac{28}{45}v^2-\frac49v$, $-\frac{17}{24}v^2+\frac58v$ and $-\frac{134}{175}v^2+\frac{47}{25}v$ for the mass in one, two and three dimensions. The resulting constants ${C^{\rm lim}_k}$ and $4g_ke^{-2}$ are listed in Table~\ref{tab:kolm}. In one dimension, the Weibull limit law, which is then the Rayleigh law, therefore has error $0.736/u^2$ for the extent, almost three times that of the osculating law ($0.271/u^2$); in two dimensions the two errors have the same size and opposite signs ($\mp\frac12v^2/u^2$ in the logarithm of the tail); in three dimensions the osculating law is closer. The finite-threshold approximation of Friston et~al.\ (Corollary~\ref{cor:friston}) has constants $0$, $0.231$ and $0.419$: it is second-order exact in one dimension and coincides with the Weibull limit law to second order in three dimensions. For isotropic fields $g_N=1/(2\kappa^2)$, and for stationary processes on the line $g_1=\la_2/(6\la_1^2)$. As a check, for the cosine process of Example~\ref{ex:cosine} ($\tau^2={\upsilon^2}=0$, $\bar\varkappa_4=1$), formally $c_1(v)=-\frac32v^2$ and $g_1=\frac16$, so \eqref{eq:truerate} predicts $-\log\Pu(V^{(1)}_{\rm true}>v)=v+\frac43v^2u^{-2}+O(u^{-3})$, which is exactly the expansion of the explicit law $\exp(-\frac{u^2}2\tan^2\frac\ell2)$ with $v=u^2\ell^2/8$.
	\end{remark}
	
	\begin{table}[t]
		\centering\small
		\caption{Leading constants of the Kolmogorov--Smirnov distances in Corollary~\ref{cor:true} for the Gaussian covariance: the true peak-conditional law versus the Weibull limit law (${C^{\rm lim}_k}$) and versus the Kac--Rice law of the osculating statistics ($4g_ke^{-2}$), and, for the extent, versus the finite-threshold approximation of Friston et~al.\ ($C^{\rm F}_N$, Corollary~\ref{cor:friston}). The Slepian refinement has error $O(u^{-3+\delta})$.}
		\label{tab:kolm}
		\begin{tabular}{lcccccc}
			\toprule
			& \multicolumn{3}{c}{extent ($k=N$)} & \multicolumn{3}{c}{mass ($k=N+2$)}\\
			\cmidrule(lr){2-4}\cmidrule(lr){5-7}
			& $N=1$ & $N=2$ & $N=3$ & $N=1$ & $N=2$ & $N=3$\\
			\midrule
			Weibull limit law, ${C^{\rm lim}_k}$ & 0.736 & 0.271 & 0.419 & 0.467 & 0.235 & 0.469\\
			osculating ellipsoid, $4g_ke^{-2}$ & 0.271 & 0.271 & 0.271 & 0.054 & 0.090 & 0.116\\
			Friston, $C^{\rm F}_N$ & 0.000 & 0.231 & 0.419 & -- & -- & --\\
			\bottomrule
		\end{tabular}
	\end{table}
	
	\begin{remark}[Cancellation of the leading term]\label{rem:cancel}
		For stationary fields, Lemma~\ref{lem:kappa4} gives ${\upsilon^2}=\tau^2+N(N-1)$, so the second-order coefficients depend on the covariance only through $\tau^2$. For the extent,
		\[
		c_N(v)+g_Nv^2=A_N\,v^2+\frac{3N^2(N-1)-(N+1)\tau^2}{2N^2}\,v,\qquad A_N=\frac{(N+1)\tau^2-N^2(N+3)}{N^2(N+2)},
		\]
		and both coefficients vanish only for $N=3$ and $\tau^2=27/2$. For the mass, $c_{N+2}(v)+g_{N+2}v^2\equiv0$ only for $N=4$ and $\tau^2=288/7$. These values are attained by the isotropic covariances $r(h)=\frac13+\frac23e^{-\|h\|^2/2}$ on $\R^3$ and $r(h)=\frac{29}{50}+\frac{21}{50}e^{-\|h\|^2/2}$ on $\R^4$ ($\kappa^2=2/3$ and $21/50$), which satisfy Assumptions~\ref{ass:basic} and \ref{ass:smooth}; the corresponding fields are not ergodic, which our results do not require. In these two cases the Weibull limit law has error $o(u^{-2})$ by Corollary~\ref{cor:true}(a), and $O(u^{-3+\delta})$ on compact sets of $v$ by \eqref{eq:truerate}. In all other cases, in particular for every Gaussian covariance, ${C^{\rm lim}_k}>0$ and the error is of exact order $u^{-2}$.
	\end{remark}
	
	At a finite level, Friston et~al.~\citep{Friston1994} do not use the leading-order scale of Remark~\ref{rem:classical} but choose the scale so that the mean of the Weibull law equals the ratio of the expected excursion volume to the expected number of clusters, the latter approximated by the Euler characteristic density, as in the SPM implementation~\citep{Friston2007,Worsley1996}; the original calibration of Friston et~al.\ is discussed in Remark~\ref{rem:calib}. Their derivation combines the Euler characteristic heuristic with the stationary limit laws, and, to our knowledge, the approximation has had no rigorous justification or error bound. Both follow from our results. Since $\beta_{\rm F}(u)=\beta_0\{1+(3-N)u^{-2}+O(u^{-4})\}$, with $\beta_0$ the leading-order constant of Remark~\ref{rem:classical} (see the proof below), Theorem~\ref{thm:limit} implies that the approximation is asymptotically correct, and the second-order expansion of Theorem~\ref{thm:true}(ii) identifies its error, as follows.
	
	\begin{corollary}[Finite-threshold approximation of Friston et al.]\label{cor:friston}
		Let $X$ be stationary with sample paths of class $C^5$ and satisfy Assumptions~\ref{ass:basic} and \ref{ass:smooth}, let $u$ be larger than the largest root of $He_{N-1}$ (any $u>0$ for $N\le2$), and let
		\[
		F^{\rm F}_u(s)=\exp\big(-\beta_{\rm F}(u)\,s^{2/N}\big),\qquad\beta_{\rm F}(u)=\Big[\frac{\Gamma(\frac N2+1)\,\rho^{\rm EC}_N(u)}{\Psi(u)}\Big]^{2/N},
		\]
		with $\rho^{\rm EC}_N$ as in Remark~\ref{rem:classical}. With $s$ and $v$ related by \eqref{eq:Vk}, uniformly for $v$ in compact sets,
		\[
		\log F^{\rm F}_u(s)=-v+\frac{(N-3)\,v}{u^2}+O(u^{-4}),
		\]
		and, for every compact $K\subset[0,\infty)$ and every $\delta>0$,
		\begin{equation}\label{eq:fristonrate}
			\sup_{v\in K}\Big|\log\Pu\big(S_u(t_0)>s\big)-\log F^{\rm F}_u(s)-\frac{A_N}{u^2}\Big(v^2-\frac{N+2}2\,v\Big)\Big|=O(u^{-3+\delta}),
		\end{equation}
		with $A_N$ as in Remark~\ref{rem:cancel}. Consequently $\sup_{s>0}|\Pu(S_u(t_0)>s)-F^{\rm F}_u(s)|=C^{\rm F}_Nu^{-2}+o(u^{-2})$ with $C^{\rm F}_N=|A_N|\sup_{v\ge0}e^{-v}|v^2-\frac{N+2}2v|$, and the error is $o(u^{-2})$ if and only if $\tau^2=N^2(N+3)/(N+1)$. For the Gaussian covariance $A_N=-(N-1)/N$, so this holds for $N=1$ only, and $C^{\rm F}_N=0$, $0.231$ and $0.419$ for $N=1,2,3$.
	\end{corollary}
	
	\begin{proof}
		For such $u$, $\rho^{\rm EC}_N(u)>0$, so $\beta_{\rm F}(u)$ is well defined. By Mills' ratio, $\phi(u)/\Psi(u)=u+u^{-1}+O(u^{-3})$, and $He_{N-1}(u)=u^{N-1}-\binom{N-1}2u^{N-3}+O(u^{N-5})$. Since $\rho^{\rm EC}_N(u)/\Psi(u)=|\La|^{1/2}(2\pi)^{-N/2}He_{N-1}(u)\phi(u)/\Psi(u)$ and $v=u^2|\La|^{1/N}s^{2/N}/(2\omega_N^{2/N})$,
		\[
		\begin{split}\beta_{\rm F}(u)\,s^{2/N}&=v\Big[\frac{He_{N-1}(u)\,\phi(u)}{u^N\Psi(u)}\Big]^{2/N}=v\Big[1+\Big(1-\tbinom{N-1}2\Big)u^{-2}+O(u^{-4})\Big]^{2/N}\\&=v\big[1+(3-N)u^{-2}+O(u^{-4})\big],\end{split}
		\]
		which is the first expansion. By Theorem~\ref{thm:true}(ii), $\log\Pu(S_u(t_0)>s)=-v+(c_N(v)+g_Nv^2)u^{-2}+O(u^{-3+\delta})$ on compact sets, and by Remark~\ref{rem:cancel} and $g_N=\bar\varkappa_4/6=(\tau^2+N^2)/(2N(N+2))$ a direct computation gives $c_N(v)+g_Nv^2+(3-N)v=A_N(v^2-\frac{N+2}2v)$, which is \eqref{eq:fristonrate}. The statement on the Kolmogorov--Smirnov distance follows as in the proof of Corollary~\ref{cor:true}, since $F^{\rm F}_u$ is explicit, and $C^{\rm F}_N>0$ whenever $A_N\neq0$.
	\end{proof}
	
	The correction in \eqref{eq:fristonrate} has a simple formal interpretation. The polynomial $v^2-\frac{N+2}2v$ integrates to zero against $\frac N2v^{N/2-1}e^{-v}$, so, at the level of the formal second-order expansions, the true law and $F^{\rm F}_u$ have the same mean extent, which is the quantity that the calibration of $\beta_{\rm F}$ matches. A Weibull law with shape $2/N$ can reproduce a linear correction but not a quadratic one, so the approximation is second-order exact precisely when $A_N=0$, that is, when the true correction is linear in $v$. This interpretation concerns the expansions only, not the true peak-conditional means, which can be infinite at every level under our assumptions. For example, let $X=(Z+Y)/\sqrt2$ with $Z$ standard normal and independent of $Y(t)=\sqrt3\sum_{m\ge1}2^{-m}\{A_m\cos(t/m)+B_m\sin(t/m)\}$, $t\in\R$, where the $A_m$ and $B_m$ are independent standard normal variables. This stationary process satisfies Assumptions~\ref{ass:basic} and \ref{ass:smooth}, and its paths are globally bounded, so $X\ge u$ on the whole line with positive peak-conditional probability; hence $\Pu(S_u(t_0)=\infty)>0$ and $\Eu[S_u(t_0)]=\infty$ at every level. Exponential localization (Theorem~\ref{thm:local}) and the distributional results are not affected, since an event of exponentially small probability can still make a mean infinite.
	
	\begin{remark}[Calibration of the expected number of clusters]\label{rem:calib}
		Corollary~\ref{cor:friston} uses the Euler characteristic density $\rho^{\rm EC}_N(u)$, as in the SPM implementation~\citep{Friston2007} of the approximation. Friston et~al.~\citep{Friston1994} (their equation (4)) used instead its leading term $\rho^0_N(u)=|\La|^{1/2}(2\pi)^{-(N+1)/2}u^{N-1}e^{-u^2/2}$. The two calibrations coincide for $N=1,2$. For general $N$, the scale $\beta^0_{\rm F}(u)$ obtained with $\rho^0_N$ satisfies $\beta^0_{\rm F}(u)s^{2/N}=v[\phi(u)/(u\Psi(u))]^{2/N}=v[1+2u^{-2}/N+O(u^{-4})]$, and the proof of Corollary~\ref{cor:friston} gives, uniformly for $v$ in compact sets,
		\[
		\log\Pu\big(S_u(t_0)>s\big)+\beta^0_{\rm F}(u)\,s^{2/N}=\frac{A_N}{u^2}\Big(v^2-\frac{N+2}2\,v\Big)+\frac{(N-1)(N-2)}N\,\frac v{u^2}+O(u^{-3+\delta}).
		\]
		The additional linear term vanishes only for $N\le2$. For the Gaussian covariance in three dimensions, the leading Kolmogorov--Smirnov constant of this calibration is $0.650$, against $0.419$ in Corollary~\ref{cor:friston}. At $u=2.5$, $3$ and $3.5$, the predicted Kolmogorov--Smirnov distances of this calibration are $0.107$, $0.074$ and $0.054$, against $0.071$, $0.049$ and $0.035$ for the calibration of Corollary~\ref{cor:friston}.
	\end{remark}
	
	\begin{remark}[Merged clusters]\label{rem:merge}
		By Theorem~\ref{thm:local}, the probability that $C_u(t_0)$ contains another local maximum is $O(e^{-cu^2})$; this is why merging does not appear in \eqref{eq:truerate} at any polynomial order, and why clusters may be identified with their peaks at high levels. The exact exponential rate is a large-deviation question of the type studied by Adler et~al.~\citep{Adler2014}. For the Gaussian covariance, over the thresholds of Section~\ref{sec:sim}, the proportions of peaks in merged clusters are consistent with a decay like $\exp(-c\,u^2)$ with fitted values $c\approx0.44$, $0.34$ and $0.30$ for $N=1,2,3$. These are finite-threshold fits, not estimates of the asymptotic rate; they indicate why merging, although exponentially rare, affects the tail of the extent at moderate thresholds.
	\end{remark}
	
	\subsection{Third-order accuracy of the Slepian refinement}\label{sec:slepacc}
	
	The geometric error of Theorem~\ref{thm:geom} comes from the conditional mean of the field near the peak, which the Slepian refinement of Section~\ref{sec:slepian} retains exactly. Only the residual $X^\circ$ of \eqref{eq:slepdecomp} remains, and its leading Taylor term at the peak is cubic and odd in the direction, so that its first-order effect on the cluster cancels. The following theorem makes this precise; it does not require stationarity.
	
	\begin{theorem}\label{thm:slepacc}
		Let Assumptions~\ref{ass:basic} and \ref{ass:smooth} hold, fix $t_0\in T$, and suppose that the sample paths of $X$ are of class $C^5$. Then there are events $\mathcal L''_u\subset\mathcal L'_u$ with $\Pu(\mathcal L_u''^c)=O(e^{-cu^{1/2}})$ such that, with random variables $Z_u$ as in Theorem~\ref{thm:geom},
		\[
		\frac{S_u(t_0)}{S_u^{\rm SL}(t_0)}=1+\frac{Z_u}{u^3},\qquad\frac{M_u(t_0)}{M_u^{\rm SL}(t_0)}=1+\frac{Z_u}{u^3}\qquad\text{on }\mathcal L''_u .
		\]
		Consequently, for $k\in\{N,N+2\}$ and every $\delta>0$,
		\begin{equation}\label{eq:slepkolm}
			\sup_{v\ge0}\big|\Pu\big(V^{(k)}_{\rm true}>v\big)-\Pu\big(V^{(k)}_{\rm SL}>v\big)\big|=O(u^{-3+\delta}).
		\end{equation}
		If, in addition, $X$ is stationary, then on $\mathcal L''_u$
		\[
		\frac{S_u^{\rm SL}(t_0)}{\St_u(t_0)}=1+\frac{N\bar\varkappa_4}{12}\,\frac{y}{u^2}+\frac{Z_u}{u^3},\qquad
		\frac{M_u^{\rm SL}(t_0)}{\Mt_u(t_0)}=1+\frac{N(N+2)\bar\varkappa_4}{12(N+4)}\,\frac{y}{u^2}+\frac{Z_u}{u^3},
		\]
		and the laws of $V^{(k)}_{\rm SL}$ satisfy the second-order expansion \eqref{eq:truerate}, with the same coefficients $c_k(v)+g_kv^2$ as the true laws.
	\end{theorem}
	
	\begin{proof}
		We work in the whitened coordinates of the proof of Theorem~\ref{thm:geom} and write $\widetilde X=\widetilde\Xi+\widetilde X^\circ$ for the decomposition \eqref{eq:slepdecomp}, where $\widetilde\Xi(\tilde t)=\Xi(t_0+\La^{-1/2}\tilde t)$ with $\Xi=\Xi_{X(t_0),\nabla^2X(t_0)}$. By Lemma~\ref{lem:slepdec}(i), $\widetilde\Xi$ is of class $C^5$ and its derivatives of order at most five are bounded by $Zu$ on $\{\|\tilde t\|\le R_2\}$, while those of $\widetilde X^\circ$ are bounded by $Z$. Let $\mathcal L''_u$ be the intersection of $\mathcal L'_u$ with the event of Proposition~\ref{prop:sleploc}(i). On $\mathcal L''_u$ both the true and the refined clusters are star-shaped about $0$, and since $\nabla^2\widetilde\Xi(0)=\nabla^2\widetilde X(0)$, both are compared with the same osculating ellipsoid: we write $R(\theta)^2=\varsigma(\theta)(1+\varepsilon(\theta))$ and $R^{\rm SL}(\theta)^2=\varsigma(\theta)(1+\varepsilon^{\rm SL}(\theta))$ for their radii, with $\varsigma$ and $\varpi$ as in the proof of Theorem~\ref{thm:geom}.
		
		\emph{Ray equations.} Write $X^{(j)}_\theta=\Xi^{(j)}_\theta+X^{\circ(j)}_\theta$, $j=3,4$, for the corresponding decomposition of the directional derivatives at $0$. Then $\varepsilon$ satisfies \eqref{eq:epsexp}, and $\varepsilon^{\rm SL}$ satisfies \eqref{eq:epsexp} with $X^{(j)}_\theta$ replaced by $\Xi^{(j)}_\theta$; in both, $|\varepsilon_{\rm rem}|\le Zu^{-3}$. Let
		\[
		a=\frac{\Xi^{(3)}_\theta\varsigma^{1/2}}{3\varpi},\qquad a^\circ=\frac{X^{\circ(3)}_\theta\varsigma^{1/2}}{3\varpi},\qquad b=\frac{\Xi^{(4)}_\theta\varsigma}{12\varpi},\qquad b^\circ=\frac{X^{\circ(4)}_\theta\varsigma}{12\varpi}.
		\]
		Since $|\Xi^{(j)}_\theta|\le Zu$, $|X^{\circ(j)}_\theta|\le Z$, $\varsigma\le Zu^{-2}$ and $\varpi\ge u/2$, we have $|a|+|\varepsilon|+|\varepsilon^{\rm SL}|\le Zu^{-1}$, $|a^\circ|+|b|\le Zu^{-2}$ and $|b^\circ|\le Zu^{-3}$. Subtracting the two ray equations,
		\[
		\varepsilon-\varepsilon^{\rm SL}=a^\circ(1+\varepsilon)^{3/2}+a\big[(1+\varepsilon)^{3/2}-(1+\varepsilon^{\rm SL})^{3/2}\big]+b\big[(1+\varepsilon)^2-(1+\varepsilon^{\rm SL})^2\big]+b^\circ(1+\varepsilon)^2+\frac Z{u^3},
		\]
		so that $|\varepsilon-\varepsilon^{\rm SL}-a^\circ|\le C(|a|+|b|)\,|\varepsilon-\varepsilon^{\rm SL}|+C|a^\circ|\,|\varepsilon|+Zu^{-3}$, and therefore
		\begin{equation}\label{eq:epsdiff}
			\varepsilon-\varepsilon^{\rm SL}=a^\circ+\frac Z{u^3}.
		\end{equation}
		
		\emph{Extent.} In polar coordinates, using \eqref{eq:epsdiff} and $(1+\varepsilon^{\rm SL})^{N/2-1}=1+Zu^{-1}$,
		\[
		S_u-S_u^{\rm SL}=\frac{|\La|^{-1/2}}N\int\varsigma^{N/2}\big[(1+\varepsilon)^{N/2}-(1+\varepsilon^{\rm SL})^{N/2}\big]d\theta=\frac{|\La|^{-1/2}}2\int\varsigma^{N/2}a^\circ\,d\theta+|\La|^{-1/2}\int\varsigma^{N/2}\,\frac Z{u^3}\,d\theta .
		\]
		The function $\varsigma$ is even in $\theta$, and $a^\circ$ is odd because $X^{\circ(3)}_{-\theta}=-X^{\circ(3)}_\theta$, so the first integral vanishes. Since $S_u^{\rm SL}\ge c|\La|^{-1/2}\int\varsigma^{N/2}d\theta$, it follows that $S_u/S_u^{\rm SL}=1+Zu^{-3}$.
		
		\emph{Mass.} Along each ray,
		\[
		\int_0^{R}(\widetilde X-u)r^{N-1}dr-\int_0^{R^{\rm SL}}(\widetilde\Xi-u)r^{N-1}dr=\int_0^{R^{\rm SL}}\widetilde X^\circ(r\theta)\,r^{N-1}dr+\int_{R^{\rm SL}}^{R}(\widetilde X-u)\,r^{N-1}dr .
		\]
		Since $\widetilde X^\circ$ vanishes to second order at $0$, the first integral is $X^{\circ(3)}_\theta(R^{\rm SL})^{N+3}/(6(N+3))+O(Z\varsigma^{N/2+2})$; as $(R^{\rm SL})^{N+3}=\varsigma^{(N+3)/2}(1+Zu^{-1})$, its odd part integrates to zero over $\theta$ up to $O(Zu^{-1}\varsigma^{(N+3)/2})$. Since $\widetilde X-u$ vanishes at $r=R$ with slope $O(Zu R)$, the second integral is $O(Zu\,\varsigma^{N/2+1}|\varepsilon-\varepsilon^{\rm SL}|^2)$. Comparing with $M_u^{\rm SL}\ge c\,h\int\varsigma^{N/2}d\theta$ and $h=\frac12\varpi\varsigma\ge cu\varsigma$ gives $M_u/M_u^{\rm SL}=1+Zu^{-3}$.
		
		\emph{Laws.} On $\mathcal L''_u$ the two identities give $V^{(k)}_{\rm true}=V^{(k)}_{\rm SL}(1+Zu^{-3})$. The proof of Lemma~\ref{lem:perturb}, with $V'$ replaced by $V^{(k)}_{\rm SL}$, then gives \eqref{eq:slepkolm}, provided that, on an event whose complement has probability $O(u^{-q})$ for every $q$, the density of $V^{(k)}_{\rm SL}$ satisfies the envelope $C(1+v)^Ne^{-v/2}$ used in that proof. We verify this on $\mathcal E_u=\{\|\Det\|\le u^{1/4},\ y\le u^{1/2}\}$, whose complement has $\Pu$-probability $O(e^{-cu^{1/2}})$. Fix $\Det$ and regard $y$ as the variable, so that $x=u+y/u$. The refined statistics depend on $(y,\Det)$ only through the deterministic profile $\widetilde\Xi(\tilde t)=\Xi(t_0+\La^{-1/2}\tilde t)=x\,\tilde r(\tilde t)+\widetilde{\mathbf B}(\tilde t)[\Det]$ of Lemma~\ref{lem:slepdec}(iii), with $\tilde r(0)=1$, $\nabla\tilde r(0)=0$, $\nabla^2\tilde r(0)=-I_N$ and coefficients of class $C^3$; no residual is involved. For large $u$, on $\mathcal E_u$ the profile is strictly concave on $B(0,2R_1')$ and below $u$ on the annulus $R_1'\le\|\tilde t\|\le2R_1'$, for some $R_1'>0$ (the argument of Theorem~\ref{thm:local}, in whitened coordinates and with the residual set to zero), so every ray meets the boundary of the refined cluster at a unique radius $R(\theta)$, with $\widetilde\Xi(R\theta)=u$ and $R(\theta)\le C\sqrt y/u\le Cu^{-3/4}$. Along the ray, $\partial_r\widetilde\Xi(r\theta)=-\varpi r+O((x+\|\Det\|)r^2)$ with $\varpi=x-\theta^\top\Det\theta=u(1+O(u^{-3/4}))$, and $\partial_x\widetilde\Xi(r\theta)=\tilde r(r\theta)=1+O(r^2)$. By the implicit function theorem $R(\theta)$ is $C^1$ in $y$, and, uniformly in $\theta$ and in $\Det$ with $\|\Det\|\le u^{1/4}$,
		\[
		\partial_y\big(R(\theta)^2\big)=\frac{2R\,\tilde r(R\theta)}{u\,|\partial_r\widetilde\Xi(R\theta)|}=\frac{2}{u^2}\big(1+O(u^{-3/4})\big),\qquad R(\theta)^2=\frac{2y}{u^2}\big(1+O(u^{-3/4})\big).
		\]
		By \eqref{eq:SLpolar}, $V^{(N)}_{\rm SL}=\frac{u^2}2\big(\langle R^N\rangle\big)^{2/N}$, where $\langle\cdot\rangle$ is the average over $\mathbb S^{N-1}$, so
		\[
		\partial_yV^{(N)}_{\rm SL}=\frac{u^2}2\,\big\langle R^N\big\rangle^{2/N-1}\big\langle R^{N-2}\,\partial_y(R^2)\big\rangle=1+O(u^{-3/4}).
		\]
		For the mass, $\partial_y\int_0^{R}(\widetilde\Xi-u)r^{N-1}dr=u^{-1}\int_0^R\tilde r(r\theta)r^{N-1}dr=R^N(1+O(R^2))/(Nu)$, and the same computation gives $\partial_yV^{(N+2)}_{\rm SL}=1+O(u^{-3/4})$. Hence $\partial_yV^{(k)}_{\rm SL}\ge\frac12$ on $\mathcal E_u$ for large $u$. Moreover $V^{(k)}_{\rm SL}=y(1+O(u^{-3/4}))$ on $\mathcal E_u$, by the expressions for $R(\theta)^2$ above, and under $\Pu$ the pair $(y,\Det)$ has a density bounded by $C(1+y+\|\Det\|)^Ne^{-y}p_{\Det}(\Det)$ (proof of Lemma~\ref{lem:perturb}). Therefore the density of $V^{(k)}_{\rm SL}$, restricted to $\mathcal E_u$, is bounded by $C(1+v)^Ne^{-v/2}$, which is the multiplicative anti-concentration bound used in the proof of Lemma~\ref{lem:perturb}.
		
		\emph{Stationary fields.} If $X$ is stationary, dividing the expansions of Theorem~\ref{thm:geom}(ii) by those just proved gives the expansions of $S_u^{\rm SL}/\St_u$ and $M_u^{\rm SL}/\Mt_u$, and \eqref{eq:slepkolm} together with Theorem~\ref{thm:true}(ii) gives \eqref{eq:truerate} for $V^{(k)}_{\rm SL}$.
	\end{proof}
	
	\begin{remark}[Numerical evidence]\label{rem:slepnum}
		For the Gaussian covariance, $\bar\varkappa_4=3$, so that $S_u^{\rm SL}/\St_u=1+Ny/(4u^2)+O_P(u^{-3})$ and $M_u^{\rm SL}/\Mt_u=1+N(N+2)y/(4(N+4)u^2)+O_P(u^{-3})$. Numerically, at $u=12$ the median of $u^2(S^{\rm SL}_u/\St_u-1)/y$ is $0.248$, $0.494$ and $0.739$ for $N=1,2,3$ (against $N/4$), and that of $u^2(M^{\rm SL}_u/\Mt_u-1)/y$ is $0.148$, $0.329$ and $0.526$ (against $0.150$, $0.333$ and $0.536$). The third-order accuracy does not depend on stationarity. For the nonstationary process $X(t)=Y(t+0.6t^2)$ on $T=(-0.8,\infty)$, where $Y$ is stationary with covariance $e^{-t^2}$, we simulated the residual $X^\circ$ at $t_0=0.3$ given $y=1$ and a fixed Hessian fluctuation. As $u$ doubles from $4$ to $32$, the median of $|S_u/S_u^{\rm SL}-1|$ decreases by the factors $9.7$, $8.7$ and $7.8$, close to the factor $8$ of order $u^{-3}$, whereas that of $|S_u/\St_u-1|$ decreases by $4.6$, $4.2$ and $4.1$, close to the factor $4$ of order $u^{-2}$; for the mass, the factors are $8.7$ and $9.5$ against $4.3$ and $4.2$ as $u$ doubles from $4$ to $16$. These moderate-threshold computations illustrate the predicted orders; they are not a proof of the convergence exponents.
	\end{remark}
	
	\section{Numerical illustration}\label{sec:sim}
	
	We illustrate the results with the stationary isotropic field with covariance $e^{-\norm{t}^2}$, for which $\La=2I_N$, $\kappa=1$, $\tau^2=2N$ and $\bar\varkappa_4=3$, in dimensions $N=1,2,3$. The simulations illustrate the theory at moderate thresholds; they do not by themselves establish the convergence exponents.
	
	\begin{figure}[tbp]
		\centering
		\includegraphics[width=0.96\textwidth]{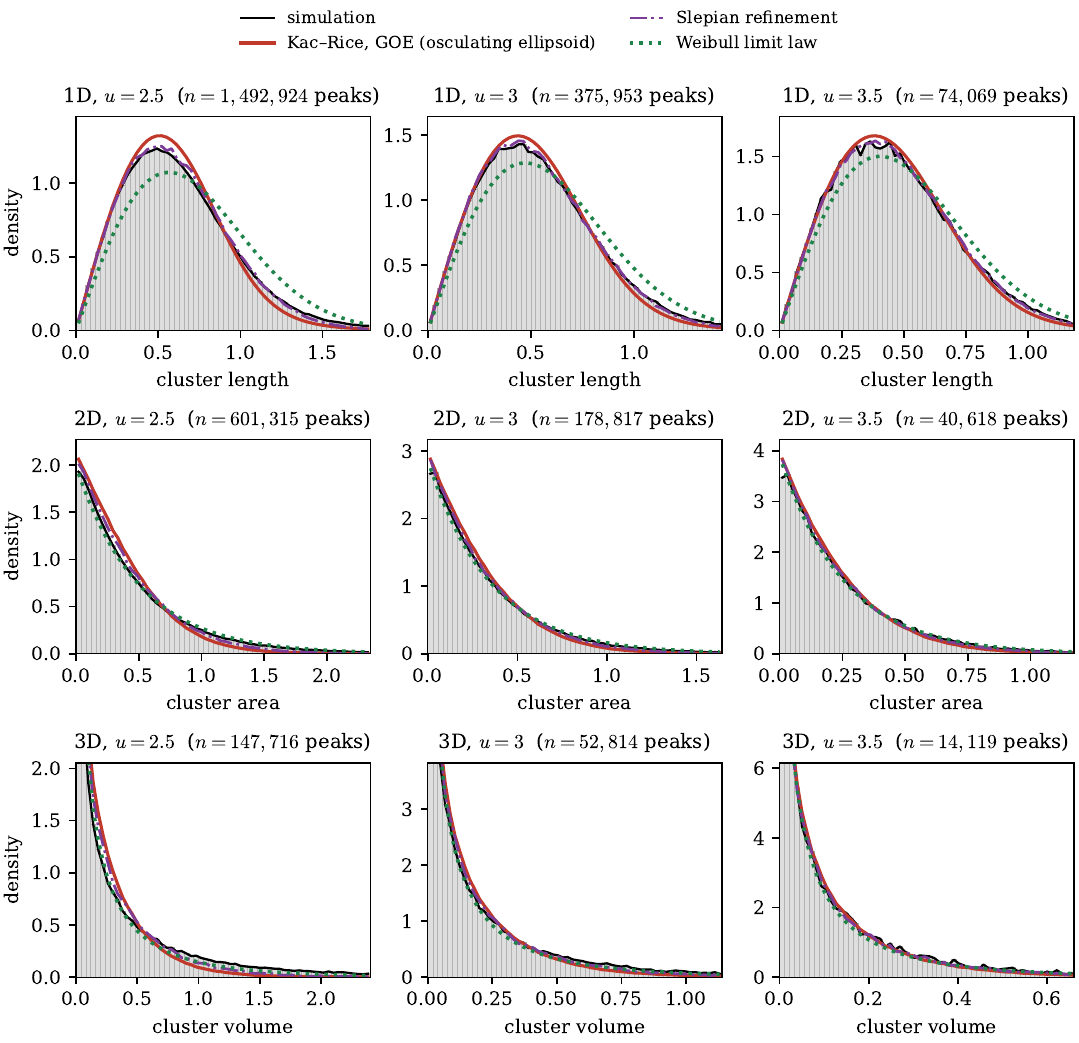}
		\caption{Isotropic Gaussian field with covariance $e^{-\|t\|^2}$ in one, two and three dimensions: peak-conditional densities of the cluster extent (length, area and volume in $t$-units) for $u=2.5,3,3.5$. Grey bars and black curve: simulation (numbers of peaks indicated; in 2D and 3D the bins are aligned with whole pixels and voxels). Red: Kac--Rice law with GOE Hessian (osculating ellipsoid); purple: Slepian refinement (Section~\ref{sec:slepian}); green: Weibull limit law. In 3D the density diverges at the origin and the first bins are clipped.}
		\label{fig:gauss123}
	\end{figure}
	
	\emph{Simulation design.} The field was generated by convolving Gaussian white noise on a periodic grid with a Gaussian kernel by the fast Fourier transform: in one dimension on segments of $2^{22}$ points with spacing $0.01$ (total length about $1.5\times10^8$); in two dimensions on independent periodic $2048\times2048$ grids with spacing $1/16$ (side $128$; about $2.5\times10^3$ fields); and in three dimensions on independent periodic $256^3$ grids with spacing $1/10$ (side $25.6$; about $5\times10^2$ fields). Lattice maxima are strict maxima over the $3^N$ neighbourhood. Clusters are the connected components of the grid excursion set, with $8$- and $26$-connectivity in two and three dimensions and merged across the periodic boundaries; extents and masses are pixel and voxel counts and sums of $X-u$, and in one dimension the excursion endpoints are located by linear interpolation. For every lattice maximum above $u$ we record the extent and mass of its cluster and the number of lattice maxima in the cluster, so that the empirical distributions estimate the peak-conditional laws (Proposition~\ref{prop:palmcluster}); at $u=3$ they are based on $3.8\times10^5$, $1.8\times10^5$ and $5.3\times10^4$ peaks. The Kac--Rice laws are computed in closed form for $N=1$ (Propositions~\ref{prop:1Dext}--\ref{prop:1Dmass}) and by Algorithm~\ref{alg:KR} with $1.5\times10^6$ draws otherwise; the Slepian laws are computed by Algorithm~\ref{alg:SL} with the closed form of Proposition~\ref{prop:slepian}, using $3\times10^5$ draws for $N=1,2$ and $1.2\times10^5$ for $N=3$. Quadrupling the number of directions changes the refined statistics by less than $10^{-7}$ in relative terms in two dimensions, and by about $10^{-4}$ for the median draw (at most $1.3\%$) in three dimensions. On one processor core, Algorithm~\ref{alg:SL} costs about $1.4\times10^{-4}$ and $2.9\times10^{-4}$ seconds per draw in two and three dimensions, about $140$ and $280$ times as much as Algorithm~\ref{alg:KR}. Since peaks in different fields are independent, we estimate the sampling variability of the observed Kolmogorov--Smirnov distances by a bootstrap over $50$ blocks of whole fields (contiguous segments in one dimension); the standard deviations are at most $0.0015$, $0.0019$ and $0.0044$ in one, two and three dimensions. This bootstrap is conditional on the computed theoretical curves. The Monte Carlo standard errors of these curves, computed from the self-normalized importance weights, are at most $0.0007$ for Algorithm~\ref{alg:KR} and $0.0010$, $0.0011$ and $0.0021$ for Algorithm~\ref{alg:SL} in one, two and three dimensions, pointwise in $s$; the combined standard uncertainties of the observed distances are therefore at most about $0.002$, $0.002$ and $0.005$, and differences between approximations below these values are not resolved. The simulation and integration code is provided as supplementary material.
	
	\begin{table}[htbp]
		\centering\footnotesize
		\setlength{\tabcolsep}{3.2pt}
		\caption{Kolmogorov--Smirnov distances to the simulated peak-conditional distributions
			(isotropic Gaussian field with covariance $e^{-\|t\|^2}$). ``pred.'': distance
			between the exponentiated second-order expansions of the logarithmic tails of the true law (Corollary~\ref{cor:true}(d))
			and of the approximation (Theorem~\ref{thm:rate} for the Kac--Rice law, $e^{-v}$
			for the Weibull limit law); ``obs.'': distance between the
			approximation and the empirical distribution of all peaks above $u$, including those in merged clusters (distances restricted to single-peak clusters are given in Table~\ref{tab:friston}). The table also gives the observed
			distance of the Slepian refinement and the percentage of peaks in merged clusters. Block bootstrap standard deviations of the observed distances are at most $0.0015$, $0.0019$ and $0.0044$ in one, two and three dimensions.}
		\label{tab:rates}
		\begin{tabular}{llc ccccc ccccc}
			\toprule
			& & & \multicolumn{5}{c}{extent} & \multicolumn{5}{c}{mass}\\
			\cmidrule(lr){4-8}\cmidrule(lr){9-13}
			& & merged & \multicolumn{2}{c}{Kac--Rice} & \multicolumn{2}{c}{Weibull limit} & SL & \multicolumn{2}{c}{Kac--Rice} & \multicolumn{2}{c}{Weibull limit} & SL\\
			Model & $u$ & (\%) & pred. & obs. & pred. & obs. & obs. & pred. & obs. & pred. & obs. & obs.\\
			\midrule
			\multirow{3}{*}{1D} & 2.5 & 1.0 & 0.023 & 0.047 & 0.102 & 0.098 & 0.020 & 0.006 & 0.012 & 0.063 & 0.061 & 0.007 \\
			& 3 & 0.3 & 0.019 & 0.032 & 0.074 & 0.072 & 0.012 & 0.004 & 0.008 & 0.046 & 0.045 & 0.007 \\
			& 3.5 & 0.1 & 0.015 & 0.022 & 0.056 & 0.058 & 0.006 & 0.003 & 0.006 & 0.035 & 0.036 & 0.004 \\
			\midrule
			\multirow{3}{*}{2D} & 2.5 & 5.8 & 0.031 & 0.081 & 0.038 & 0.027 & 0.049 & 0.012 & 0.037 & 0.031 & 0.027 & 0.026 \\
			& 3 & 2.2 & 0.023 & 0.049 & 0.027 & 0.024 & 0.026 & 0.009 & 0.020 & 0.023 & 0.022 & 0.013 \\
			& 3.5 & 0.8 & 0.018 & 0.038 & 0.021 & 0.016 & 0.020 & 0.006 & 0.018 & 0.017 & 0.016 & 0.013 \\
			\midrule
			\multirow{3}{*}{3D} & 2.5 & 20.1 & 0.044 & 0.147 & 0.071 & 0.085 & 0.106 & 0.020 & 0.093 & 0.081 & 0.095 & 0.074 \\
			& 3 & 8.8 & 0.030 & 0.079 & 0.049 & 0.057 & 0.052 & 0.014 & 0.046 & 0.055 & 0.066 & 0.036 \\
			& 3.5 & 3.2 & 0.022 & 0.049 & 0.035 & 0.048 & 0.032 & 0.010 & 0.029 & 0.040 & 0.052 & 0.023 \\
			\bottomrule
		\end{tabular}
	\end{table}
	
	\begin{table}[htbp]
		\centering\footnotesize
		\setlength{\tabcolsep}{4pt}
		\caption{Kolmogorov--Smirnov distances to the simulated peak-conditional distributions, restricted to peaks whose cluster contains no other lattice maximum (isotropic Gaussian field with covariance $e^{-\|t\|^2}$). Unlike Table~\ref{tab:rates}, which uses all peaks above $u$, this table excludes peaks in merged clusters; it is the more direct comparison with the four approximations, which all describe the law given a single peak. Friston: the finite-threshold approximation of Friston et~al.\ (Corollary~\ref{cor:friston}). Block bootstrap standard deviations are at most $0.0015$, $0.0019$ and $0.0044$ in one, two and three dimensions.}
		\label{tab:friston}
		\begin{tabular}{ll cccc ccc}
			\toprule
			& & \multicolumn{4}{c}{extent} & \multicolumn{3}{c}{mass}\\
			\cmidrule(lr){3-6}\cmidrule(lr){7-9}
			Model & $u$ & Kac--Rice & Weibull limit & Friston & SL & Kac--Rice & Weibull limit & SL\\
			\midrule
			\multirow{3}{*}{1D} & 2.5 & 0.039 & 0.104 & 0.016 & 0.011 & 0.008 & 0.066 & 0.002 \\
			& 3 & 0.029 & 0.074 & 0.008 & 0.008 & 0.006 & 0.047 & 0.005 \\
			& 3.5 & 0.021 & 0.059 & 0.008 & 0.005 & 0.005 & 0.036 & 0.004 \\
			\midrule
			\multirow{3}{*}{2D} & 2.5 & 0.045 & 0.063 & 0.020 & 0.014 & 0.013 & 0.045 & 0.008 \\
			& 3 & 0.036 & 0.037 & 0.013 & 0.013 & 0.012 & 0.028 & 0.006 \\
			& 3.5 & 0.033 & 0.021 & 0.021 & 0.015 & 0.015 & 0.018 & 0.010 \\
			\midrule
			\multirow{3}{*}{3D} & 2.5 & 0.037 & 0.035 & 0.046 & 0.033 & 0.029 & 0.031 & 0.035 \\
			& 3 & 0.036 & 0.029 & 0.024 & 0.010 & 0.014 & 0.038 & 0.006 \\
			& 3.5 & 0.033 & 0.038 & 0.037 & 0.029 & 0.016 & 0.043 & 0.011 \\
			\bottomrule
		\end{tabular}
	\end{table}
	
	\emph{The exact peak-conditional law.} The osculating extent $\St_u(t_0)$, computed from the height and the finite difference Hessian at the lattice maximum refined by one Newton step, has an empirical distribution close to the Kac--Rice law of Theorem~\ref{thm:KR}. In two dimensions at $u=3$, the Kolmogorov--Smirnov distance is $0.009$ for $21{,}023$ peaks on the grid with spacing $1/16$ and $0.011$ for $19{,}670$ peaks on a grid with spacing $1/32$, with block bootstrap standard deviations $0.002$ and $0.003$; for comparison, the $5\%$ critical value for independent observations is about $0.010$. At $u=2$ ($36{,}421$ peaks) the distance is $0.005$. Similar checks give $0.011$ for a stationary anisotropic planar field and $0.008$--$0.014$ for the nonstationary field of Example~\ref{ex:nsmix}, where peaks are pooled over locations and the theoretical law is the mixture over locations of the laws of Theorem~\ref{thm:KR}, weighted by the intensity of local maxima above $u$.
	
	\emph{First- and second-order approximations.} Figure~\ref{fig:gauss123} compares the simulated extent densities with the Kac--Rice law, the Slepian refinement and the Weibull limit law. Table~\ref{tab:rates} compares the Kolmogorov--Smirnov distances predicted by the second-order expansions (Theorem~\ref{thm:rate} for the Kac--Rice law and Corollary~\ref{cor:true}(d) for the true law) with the observed ones, and Table~\ref{tab:friston} gives the observed distances, together with those of the approximation of Friston et~al., for the subsample of peaks whose cluster contains no other lattice maximum. The two tables differ in the sampled population, and this matters for their interpretation: Table~\ref{tab:rates} uses all peaks above $u$, including those in merged clusters, whereas Table~\ref{tab:friston} excludes merged clusters. All four approximations describe the law given a single peak, so Table~\ref{tab:friston} is the more direct comparison, while the distances in Table~\ref{tab:rates} also contain the effect of merging. The restriction to single-peak clusters is itself a selection; it agrees with the peak-conditional law only up to the exponentially small probability of merging (Theorem~\ref{thm:local}), so the gap between the two tables shrinks as $u$ increases.
	
	In one dimension the second-order theory is quantitatively accurate. The predicted distances of the Weibull limit laws agree with the observed ones to within $0.004$. The Slepian refinement, whose error is $O(u^{-3+\delta})$ by Theorem~\ref{thm:slepacc}, is essentially exact (distance $0.006$ at $u=3.5$). The approximation of Friston et~al., which is second-order exact here (Corollary~\ref{cor:friston}), has single-peak distances $0.016$, $0.008$ and $0.008$ (Table~\ref{tab:friston}), close to those of the Slepian refinement.
	
	In two and three dimensions the observed distances of the Kac--Rice law exceed the predicted ones, most at low thresholds, where the proportion of peaks in merged clusters is largest ($5.8\%$, $2.2\%$ and $0.8\%$ in two dimensions at $u=2.5$, $3$ and $3.5$; $20.1\%$, $8.8\%$ and $3.2\%$ in three). Restricting the sample to peaks whose cluster contains no other lattice maximum, which changes the sampled population, reduces the distances substantially at $u=2.5$ but much less at $u=3.5$ (Table~\ref{tab:friston}). Merged clusters can change an empirical distribution function by at most their proportion of peaks, so at $u=3.5$ they account for at most $0.008$ of the planar extent distance of the Slepian refinement; there, higher-order terms, discretization and Monte Carlo error contribute comparably. Doubling the planar resolution in additional runs, independent of the main samples (grid spacing $1/32$, $u=3$, about $2\times10^4$ peaks at each resolution), changes the observed extent distances by at most $0.009$: Kac--Rice $0.048\to0.054$, Slepian $0.024\to0.030$ and Weibull $0.028\to0.019$. These are changes of two to three bootstrap standard deviations, so differences of this size between approximations should not be overinterpreted. Even at $u=2.5$, more than $94\%$ of the planar peaks lie in single-peak clusters. In two dimensions the Weibull limit law fits the extent better than the Kac--Rice law at moderate thresholds: its leading error has the same size as that of the Kac--Rice law but the opposite sign (Remark~\ref{rem:coef}).
	
	The Slepian refinement roughly halves the Kolmogorov--Smirnov distance of the Kac--Rice law in two and three dimensions; for the extent at $u=3$ it is $0.026$ against $0.049$ in two dimensions and $0.052$ against $0.079$ in three. Among peaks in single-peak clusters, the Slepian refinement has the smallest extent distance in every case of Table~\ref{tab:friston}, with ties at $u=3$ in one and two dimensions, and the Friston approximation is close behind in one and two dimensions; at the finer planar resolution these two are within $0.001$ of each other, well within the combined uncertainty. For the mass, the Slepian refinement has the smallest distance except in three dimensions at $u=2.5$, where the Kac--Rice law is slightly closer.

	\FloatBarrier
	\section{Conclusion}\label{sec:disc}
	
	We have developed a peak-based theory of the extent and mass of high excursion clusters of smooth Gaussian random fields. It rests on the correspondence between clusters and peaks: every cluster whose closure is a compact subset of $T$ contains a local maximum, and at high levels the cluster of a peak contains no other local maximum except on an event of probability $O(e^{-cu^2})$ (Theorem~\ref{thm:local}), so that a cluster can be selected through its peak and its law is a peak-conditional (Palm) law, as for homogeneous fields in Nosko~\citep{Nosko1987}. It is local: all results concern a fixed location $t_0$ and require neither stationarity nor ergodicity, the Weibull limit laws depending only on the local roughness $\La(t_0)$. It is exact at the level of the osculating statistics, whose peak-conditional laws are given by the Kac--Rice representation for every field and every level and are, by Theorem~\ref{thm:asydist}, the asymptotic distributions of the true extent and mass. And it is quantitative: these asymptotic distributions and the Weibull limit laws hold with error $O(u^{-2+\delta})$ for fields with $C^4$ sample paths, and for stationary fields with $C^5$ sample paths the true peak-conditional laws admit second-order expansions with remainder $O(u^{-3+\delta})$, whose coefficients depend on the covariance only through $\La$ and $\tau^2$ (Lemma~\ref{lem:kappa4}).
	
	\begin{table}[htbp]
		\centering\footnotesize
		\caption{The four principal approximations of the peak-conditional laws of the extent and mass. Errors are Kolmogorov--Smirnov distances to the true laws; $k=N$ for the extent and $k=N+2$ for the mass.}
		\label{tab:summary}
		\begin{tabular}{>{\raggedright\arraybackslash}p{2.8cm}>{\raggedright\arraybackslash}p{3.1cm}>{\raggedright\arraybackslash}p{3.0cm}>{\raggedright\arraybackslash}p{5.6cm}}
			\toprule
			Approximation & Field near the peak & Status at finite $u$ & Error\\
			\midrule
			Weibull limit law (Theorem~\ref{thm:limit}) & quadratic, curvature $u\La(t_0)$ & asymptotic & $O(u^{-2+\delta})$ for $C^4$ paths; $C^{\rm lim}_ku^{-2}+o(u^{-2})$ for stationary $C^5$ fields\\
			\midrule
			Friston (Corollary~\ref{cor:friston}) & Weibull law, scale calibrated by expected volume and number of clusters & derived heuristically, rate obtained here as a corollary; extent of stationary fields & $C^{\rm F}_Nu^{-2}+o(u^{-2})$ for stationary $C^5$ fields\\
			\midrule
			Kac--Rice law, osculating ellipsoid (Theorems~\ref{thm:KR}, \ref{thm:asydist}) & second-order Taylor polynomial & exact law of $\St_u$, $\Mt_u$ & $O(u^{-2+\delta})$ for $C^4$ paths; $4g_ke^{-2}u^{-2}+o(u^{-2})$ for stationary $C^5$ fields\\
			\midrule
			Slepian refinement (Theorems~\ref{thm:slepKR}, \ref{thm:slepacc}) & conditional mean given height and Hessian & exact law of $S^{\rm SL}_u$, $M^{\rm SL}_u$ & $O(u^{-3+\delta})$ for $C^5$ paths\\
			\bottomrule
		\end{tabular}
	\end{table}
	
	The second-order theory places the existing approximations in perspective (Table~\ref{tab:summary}). The Weibull limit laws, which include those of Rice~\citep{Rice1958}, Nosko~\citep{Nosko1969,Nosko1987} and Adler~\citep{Adler1981}, and the osculating ellipsoid law, which retains the exact law of the overshoot and of the Hessian fluctuations but ignores the shape of the peak, have errors of order $u^{-2}$ with explicit leading terms; that of the osculating ellipsoid law never vanishes, and that of the Weibull limit laws vanishes only in two exceptional cases (Remark~\ref{rem:cancel}). The finite-threshold approximation of Friston et~al.~\citep{Friston1994}, which had been justified only heuristically, is shown rigorously, as a corollary of the second-order theory, to approximate the peak-conditional law of the extent with error $C^{\rm F}_Nu^{-2}+o(u^{-2})$; its leading term vanishes exactly when the true correction is linear in $v$, as for processes on the line with Gaussian covariance (Corollary~\ref{cor:friston}), and in our simulations it is close to the Slepian refinement for the extent of single-peak clusters in one and two dimensions. The Slepian refinement, which retains the whole conditional mean of the field near the peak, improves the order for every field with $C^5$ sample paths, nonstationary fields included, and applies to the mass as well; its error is $O(u^{-3+\delta})$, at the cost of $J$ directional root searches and radial integrals per Monte Carlo draw (about $15$ and $30$ seconds for $10^5$ draws in two and three dimensions on one core). For the extent of stationary fields, the approximation of Friston et~al.\ is therefore a simple and accurate alternative; for the mass, for nonstationary fields and when higher accuracy is needed, we recommend the Slepian refinement. The expansions concern fixed values of the standardized argument $v$. Heuristically, when $c_k(v)+g_kv^2$ has a nonzero quadratic term, relative errors of tail probabilities $p$ grow like $\log^2(1/p)/u^2$; we have not proved a moderate-deviation result, so tail probabilities of the cluster extent at moderate thresholds should be interpreted with care. Finally, the osculating ellipsoid law has smaller error constants for the mass than for the extent (Table~\ref{tab:kolm}), whereas for the Weibull limit law this holds in one and two dimensions but not in three.

	\FloatBarrier
	\section*{Acknowledgments}
	The first author was supported by NSF Grant DMS-2220523 and by the Simons Foundation Collaboration Grants for Mathematicians (Award ID: 854127).

\end{document}